\documentclass[12pt,reqno]{amsart}
\usepackage[a4paper,margin=26mm]{geometry}
\usepackage[T1]{fontenc}
\usepackage{lmodern}
\usepackage{amsmath,amssymb,amsthm,mathtools}
\usepackage{microtype,needspace}
\usepackage{placeins}
\usepackage{graphicx,tikz}
\usetikzlibrary{arrows.meta,positioning,matrix,fit}
\usetikzlibrary{decorations.pathreplacing}
\definecolor{lenA}{RGB}{0,90,181}    
\definecolor{lenB}{RGB}{220,50,32}   
\definecolor{lenC}{RGB}{0,140,70}    
\definecolor{lenD}{RGB}{140,60,170}  
\definecolor{cA}{rgb}{0.12,0.47,0.71}
\definecolor{cB}{rgb}{0.84,0.15,0.16}
\usepackage[caption=false,labelfont=up,font=footnotesize]{subfig}
\usepackage{capt-of}
\usepackage[numbers,sort&compress]{natbib}
\usepackage{algorithm}
\usepackage{algpseudocode}
\usepackage[colorlinks=true,linkcolor=blue,citecolor=blue,urlcolor=blue]{hyperref}
\algrenewcommand\algorithmicrequire{\textbf{Input:}}
\algrenewcommand\algorithmicensure{\textbf{Output:}}
\numberwithin{equation}{section}
\newtheorem{theorem}{Theorem}[section]
\newtheorem{proposition}[theorem]{Proposition}
\newtheorem{lemma}[theorem]{Lemma}
\theoremstyle{remark}
\newtheorem{remark}[theorem]{Remark}
\allowdisplaybreaks[2]
\title{A fast algorithm for inverse scattering}
\author{Shari Moskow}
\address{Department of Mathematics, Drexel University, Philadelphia, PA, USA}
\email{moskow@math.drexel.edu}
\author{John C. Schotland}
\address{Department of Mathematics and Department of Physics, Yale University, New Haven, CT, USA}
\email{john.schotland@yale.edu}
\author{Jenn-Nan Wang}
\address{Institute of Applied Mathematical Sciences, National Taiwan University, Taipei 106, Taiwan}
\email{jnwang@math.ntu.edu.tw}
\date{}

\begin{document}

\begin{abstract}
We describe a fast implementation of the inverse Born series (IBS) approach to inverse scattering. The IBS expresses the solution of the inverse
scattering problem as a series in powers of the scattering data, where the coefficient of degree $j\geq 2$ contains $2^{j-1}-1$ terms. We show that for  data obtained from an integral equation of Lippmann--Schwinger type, the coefficient of degree $j$ can be computed at a cost that grows only linearly in $j$, which makes the IBS considerably more practical for large-scale problems. The exponential reduction in cost is possible because all terms of a given order share the same multiple-scattering paths, which are computed once and reused. This observation has 
 combinatorial and algebraic origins, whose physical interpretation is elucidated.
Our results are illustrated by numerical simulations of far-field inverse scattering for scalar waves.
\end{abstract}

\maketitle


\section{Introduction}
\label{sec:intro}


In an inverse scattering problem (ISP) a medium is probed with waves and
its structure is deduced from measurements of the scattered waves.
Problems of this kind arise in nearly all branches of physics, as well as
in numerous applied fields, including medical imaging and seismology,
among others. For definiteness, we consider the following problem,
although our ideas apply more generally. Let $u$ be a scalar field that
satisfies
\begin{equation}
 \Delta u+k^2\left(1+\eta(x)\right)u =0 \quad \text{in} \quad \mathbb R^d ,
 \label{eq:PDE}
\end{equation}
where the scattering potential $\eta$ is assumed to have compact support
and $d\ge 2$. We decompose the field into its incident and scattered parts
according to
\begin{equation}
 u(x)=u_0(x)+u_s(x),
 \quad u_0(x)=e^{ik\hat\theta\cdot x} ,
\end{equation}
where $u_0$ is a plane wave with direction $\hat\theta \in \mathbb S^{d-1}$.
The scattered field obeys
\begin{equation}
\Delta u_s+k^2u_s= -k^2 \eta(x)u
\end{equation}
and satisfies the Sommerfeld radiation condition
\begin{equation}
 \lim_{r\to\infty}r^{(d-1)/2}
 \left(\frac{\partial u_s}{\partial r}-iku_s\right)=0,
 \quad r=|x|,
 \label{eq:radiation}
\end{equation}
uniformly in $\hat x=x/|x|\in\mathbb S^{d-1}$. The ISP is to recover
the potential $\eta$ from measurements of the scattered field $u_s$. See
\cite{ColtonKress2019} for an overview of inverse scattering theory.

Standard computational approaches to the {ISP} can be described as
follows. Optimization methods iteratively minimize the distance between
the data and the solution to the PDE using Newton-type or gradient methods
\cite{ColtonKress2019}. Each iteration requires the solution of the PDE with an updated coefficient.
Although such techniques are extremely flexible, their slow convergence, the
presence of local minima, and the computational cost of solving the PDE
limit their feasibility. Qualitative methods bypass the need for a PDE solver,
but with the limitation of only being able to recover the support of the
scattering potential \cite{cakoni2014qualitative}. Direct reconstruction methods provide a solution to the ISP explicitly in terms of the data, principally in
{one dimension}, although higher-dimensional approaches are also known
\cite{ChadanSabatier1989,Newton1989,Nachman1988,Nachman1996,Novikov1988,SiltanenMuellerIsaacson2000}. The principal computational advantage of such methods is that a numerical PDE solver for the forward problem is generally not required.

The inverse Born series (IBS) is a direct reconstruction method of the above
kind. It is constructed from the Born series, which expresses the {scattering data}
as a power series in the potential $\eta$. The term of order $j$ is
$j$-linear in $\eta$ and accounts for $j$th order multiple scattering. The IBS inverts this series. It expresses $\eta$ as a power series in the data,
in which the term of order $j$ is obtained by applying a $j$-linear operator
to the data. The first term is the solution of the linearized ISP, obtained by inverting the Born approximation. The higher-order terms provide corrections
for multiple scattering, and are needed when the scatterer is not weak.
The IBS has its origins in quantum inverse scattering theory
\cite{JostKohn1952,Moses1956,Prosser1969} and has been reviewed in \cite{MoskowSchotland2019}. It has been applied to the inverse problems
of optical tomography, electrical impedance tomography and acoustic
imaging, among others \cite{MarkelOSullivanSchotland2003,MoskowSchotland2009,KilgoreMoskowSchotland2012,PanasyukEtAl2006,ZhangMachida2026,ArridgeMoskowSchotland2012,BardsleyGuevaraVasquez2014,ChungGilbertHoskinsSchotland2017,DeFilippisMoskowSchotland2023,DeFilippisMoskowSchotland2024,GardeHyvonen2022,GardeHyvonenKuutela2023,Louis1996,MachidaSchotland2015,Machida2022,MahankaliYang2023,Snieder1990,Snieder1998,WegleinEtAl1997,DevaneyWolf1982}. The convergence and stability of the IBS
have been analyzed in \cite{MoskowSchotland2008,HoskinsSchotland2022}.

The main obstruction to the practical use of the IBS is computational
cost.  The number of terms of order $j$ in the series grows exponentially with $j$.
Thus direct evaluation of the IBS is limited to a small number of terms, and consequently to weak scatterers. The reduced inverse Born series (RIBS) is a subseries of the IBS that is much less expensive to compute \cite{MarkelSchotland2022,SchotlandWangRIBS}. However, the
limits of the IBS and RIBS do not coincide and the  error can be
relatively large \cite{SchotlandWangRIBS}.

In this paper, we show that the exponential cost of the IBS can be \emph{eliminated}.
Our main result is that each new order of the IBS can be computed at the
cost of a single new term, rather than exponentially many, thereby
achieving an exponential speedup in comparison to direct evaluation of the
series.
We emphasize that the computation is exact: it yields the same result as
direct evaluation of the series, which
makes the IBS practical for large-scale problems. To give a sense of
scale, direct evaluation of the term of order sixty for an ISP with {$64\times 64$ source-detector pairs on a $256\times256$ grid} would require $O(10^{19})$ operations (convolutions with the Green's function) for each incident direction.
In contrast, the fast algorithm can be applied in approximately 20 seconds on a 2-core 2.3 GHz Intel Xeon processor.

The observation that motivates the fast algorithm is the following. 
The term of order $j$ of the IBS is obtained by applying a $j$-linear operator to the
data. This operator can be applied directly, or by reusing certain terms of order less than $j$. The terms can therefore be computed once, stored, and reused at higher orders. Thus each new order of the IBS requires the computation of only one new term, and the exponential cost is eliminated. See the discussion following Theorem~\ref{thm:propagation}.
This observation reflects an underlying combinatorial structure that also arises in the composition of power series. The IBS is the inverse of the Born series under composition of power series and that its terms are indexed by plane trees.  Algebraically, the combinatorics is described by the Fa\`a di Bruno Hopf algebra, which also appears in quantum field theory for related reasons~\cite{ConnesKreimer1998,ConnesKreimer2001}. We note that this structure is not needed to implement the algorithm or to prove its correctness. It is nonetheless crucial for understanding why the reduction is possible and its physical meaing.

The remainder of this paper is organized as follows. In
Section~\ref{sec:main} we state our main results. These consist of
Theorems 2.1 and 2.2 on the convergence and error of the IBS, which improve
on the results of \cite{MoskowSchotland2008,HoskinsSchotland2022}. We then
introduce in Theorem 2.3 the fast algorithm for computing the IBS. The
proofs of Theorems 2.1 and 2.2 are presented in
Section~\ref{sec:ibs-convergence}. The proof of Theorem 2.3 is given in Section
\ref{sec:propagation}. The algebraic and combinatorial structure underlying the fast algorithm are discussed in Section \ref{sec:structures}.
In Section~\ref{sec:scattering} we apply our results to the ISP for
\eqref{eq:PDE} {in dimension $d\geq2$}. Numerical algorithms and simulations are
presented in Sections~\ref{sec:algorithms} and \ref{sec:numerics}, respectively.
Our conclusions are discussed in Section~\ref{sec:discussion}. The
appendices contain further material on the combinatorial and
algebraic structure of the IBS and on the forward
solver.

\section{Main results}
\label{sec:main}

We begin by recalling the construction of the IBS. Let $X$ and $Y$ be Banach spaces and  $K_j : X^j \to Y$ be $j$-linear, where $X^j$ denotes the $j$-fold Cartesian product of $X$. The norm of a bounded $j$-linear operator $M:X^j\to Y$ is defined as
$$\|M\|=\sup\{\|M(u_1,\ldots,u_j)\|_Y:\|u_1\|_X,\ldots,\|u_j\|_X\leq1\}.$$
 We consider the series
\begin{equation}
 \phi=K_1\eta+K_2(\eta,\eta)+K_3(\eta,\eta,\eta)+\cdots,
 \label{eq:forward}
\end{equation}
where $\eta\in X$ and $\phi\in Y$. We assume throughout that $K_j$ is a bounded operator with
\begin{equation}
 \|K_j \|\leq\nu\mu^{j-1},
 \label{eq:born-bound}
\end{equation}
for {positive} constants $\mu$ and $\nu$. We will refer to $K_j $ as forward operators and \eqref{eq:forward} as the Born series. The series \eqref{eq:forward} defines the forward map $\eta \mapsto \phi$. We note that the Born series converges in norm provided that $\|\eta\|_X < 1/\mu$.

The inverse problem is to determine $\eta$ from measurements of $\phi$. Accordingly, we seek a map $ \phi\mapsto\eta$  defined by the series
\begin{equation}
 \widetilde\eta=L_1\phi+L_2(\phi,\phi)
                    +L_3(\phi,\phi,\phi)+\cdots ,
 \label{eq:ibs-sum}
\end{equation}
where $L_1:Y\to X$ is a bounded linear operator and the inverse {operator} $L_j:Y^j\to X$ is a bounded $j$-linear operator. We will refer to \eqref{eq:ibs-sum} as the IBS.
The inverse operators  are determined by substituting \eqref{eq:ibs-sum} into \eqref{eq:forward} and collecting terms with the same power of $\phi$ \cite{HoskinsSchotland2022}. We thus obtain 
\begin{equation}
 L_j(\phi,\ldots,\phi)
 =-\sum_{n=2}^{j}
 \sum_{\substack{i_1+\cdots+i_n=j}}
 L_1K_n\bigl(L_{i_1}(\phi,\ldots,\phi),\ldots,
 L_{i_n}(\phi,\ldots,\phi)\bigr),
 \quad j\geq2 
 \label{eq:ibs-rec}
\end{equation}
 We note that the operator $K_1$ generally does not have a bounded inverse. We then take $L_1$ to be a bounded regularized inverse of $K_1$ and retain \eqref{eq:ibs-rec} as the definition of the operators $L_j$. All nonlinear corrections are thus computed from the forward operators and the  linear operator $L_1$. 
We note that  $L_{j}$ has $j$ arguments. The inner sum runs over the compositions of $j$ into $n$ positive
parts. Thus the coefficient of degree $j$ contains
$$\sum_{n=2}^{j}\binom{j-1}{n-1}=2^{j-1}-1$$ compositions.

The convergence and error of the IBS have been analyzed in \cite{MoskowSchotland2008,HoskinsSchotland2022}. Here we improve upon these results as follows.

\begin{theorem}[Convergence of the IBS]
\label{thm:ibs}
Suppose \eqref{eq:born-bound} holds. If
\begin{equation}
 \|L_1\phi\|_X<
 \frac{\bigl(\sqrt{1+\nu\|L_1\|}
             -\sqrt{\nu\|L_1\|}\bigr)^2}{\mu},
 \label{eq:majorant-radius}
\end{equation}
then the inverse Born series converges. 
\end{theorem}

Theorem~\ref{thm:ibs} gives a strictly larger radius than the bound of \cite{HoskinsSchotland2022}. Moreover, the proof is elementary in comparison to the methods of complex analytic geometric function theory in Banach spaces employed in \cite{HoskinsSchotland2022}. Furthermore, it does not require a separate bound on $\|L_1\|$, unlike the analysis of \cite{MoskowSchotland2008}.

\begin{theorem}[Reconstruction error of the IBS]
\label{thm:ibs-error}
Suppose the hypotheses of Theorem~\ref{thm:ibs} hold, that $\phi$ is given by \eqref{eq:forward}, and that
\begin{equation}
 \mu\|\eta\|_X<
 1-\sqrt{\frac{\nu\|L_1\|}{1+\nu\|L_1\|}}.
 \label{eq:ibs-error-condition}
\end{equation}
For $N\geq1$ and any $\rho$ strictly between
$\|L_1\phi\|_X$ and the right-hand side of
\eqref{eq:majorant-radius},
\begin{align}
 \left\|\eta-\sum_{j=1}^{N}L_j(\phi,\ldots,\phi)\right\|_X
 \leq{}&
 \frac{(1-\mu\|\eta\|_X)\,\|(I-L_1K_1)\eta\|_X}
 {(1+\nu\|L_1\|)(1-\mu\|\eta\|_X)
  -\sqrt{\nu\|L_1\|(1+\nu\|L_1\|)}}
 \nonumber\\
 &+\tau(\rho)
 \left(\frac{\|L_1\phi\|_X}{\rho}\right)^{N+1} ,
 \label{eq:ibs-error}
\end{align}
where
\begin{equation}
 \tau(t)=
 \frac{1+\mu t-\sqrt{(1-\mu t)^2-4\mu\nu\|L_1\|t}}
 {2\mu(1+\nu\|L_1\|)}.
 \label{eq:tau}
\end{equation}
\end{theorem}

We now consider the class of forward operators that arise in the ISP. The development is made explicit in Section~\ref{sec:scattering}, where we will 
indicate the relation to the Lippmann-Schwinger equation in scattering theory. Let $Z$ be a Banach space and 
$V:Z\to Z$ and $A:Z\to Y$ be bounded linear operators. Suppose that the forward map is defined by 
\begin{equation}
 u=u_0+V(\eta u), \quad \phi=A(\eta u) ,
 \label{eq:ls-structure}
\end{equation}
where $u_0\in Z$ and $\eta\in X$.
Iterating the above gives 
\begin{equation}
\phi= A(\eta u_0) + A(\eta V \eta u_0) + A(\eta V \eta V \eta u_0) + \cdots ,
\end{equation}
which is of the form \eqref{eq:forward} with the forward operators
\begin{equation}
 K_j(\eta_1,\ldots,\eta_j)
 =A\bigl(\eta_1V\bigl(\eta_2V(\cdots V(\eta_j u_0)\bigr)\bigr),
 \quad j\geq1.
 \label{eq:ls-born}
\end{equation}
When $\|\eta u\|_Z\leq\|\eta\|_X\|u\|_Z$, the $K_j$  satisfy
\eqref{eq:born-bound} with $\mu=\|V\|$ and $\nu=\|A\|\,\|u_0\|_Z$.
 
The following result provides a fast algorithm for evaluating  the inverse operators $L_j$. This leads to an exponential improvement in cost  in comparison to a direct implementation of \eqref{eq:ibs-rec}.
In particular, for the first $N$ terms of the IBS it reduces the number of
applications of $V$ from $(N-2)2^{N-1}+1$ to $N-1$
(Proposition~\ref{prop:cost}), such that the total operation count is quadratic.

\begin{remark}
The fastest known algorithm for solving the forward problem considered in this paper
reduces the cost from quadratic to linear at a precision specified in advance \cite{GreengardRokhlin1987}. In contrast, the fast algorithm for the IBS is not approximate: it computes the same coefficients as direct evaluation of \eqref{eq:ibs-rec}, but with an exponential speed up.
\end{remark} 

\begin{theorem}[Fast algorithm]
\label{thm:propagation}
Suppose the operators $K_j$ are given by \eqref{eq:ls-born} and
$\phi\in Y$. Let
\begin{equation}
 \eta_1=L_1\phi,
 \label{eq:propagation-start}
\end{equation}
and compute $u_1,\eta_2,u_2,\eta_3,\ldots$  from
\begin{equation}
 u_j=V\Bigl(\sum_{\ell=1}^{j}\eta_\ell\,u_{j-\ell}\Bigr),\quad
 j\geq1,
 \quad
 \eta_j=-L_1A\Bigl(\sum_{\ell=1}^{j-1}\eta_\ell\,u_{j-\ell}\Bigr),\quad
 j\geq2 .
 \label{eq:propagation}
\end{equation}
Then $\eta_j=L_j(\phi,\ldots,\phi)$ for every $j\geq1$.
\end{theorem}

The idea underlying Theorem~\ref{thm:propagation} can be expressed in elementary terms. Let $$y=f(x)=x+f_1x^2+f_2x^3+\cdots .$$ The inverse of $f$ 
is the series $$x=g(y)= g_1y + g_2y^2 + g_3 y^3 +\cdots ,$$
defined by $f(g(y))=y$.
Its coefficients are polynomials in the $f_j$. Here the series for $f$ and $g$ play the roles of the Born series  and inverse Born series, respectively.

Next, consider the multiplicative inverse of $1-u(y)$, where
$u(y)=\sum_{k\geq1}u_ky^k$. We define it to be the series
$v(y)=\sum_{k\geq0}v_ky^k$, which is given by
\begin{equation*}
 v_0=1,\quad v_k=\sum_{\ell=1}^{k}u_\ell v_{k-\ell} .
\end{equation*}
Now suppose that $f$ is
itself constructed from a multiplicative inverse,
\begin{equation*}
 f(x)=x+ax\bigl[(1-bx)^{-1}-1\bigr],
\end{equation*}
so that $f_n=ab^n$. Let $v(y)=(1-bg(y))^{-1}$. Equating powers of $y$
in $f(g(y))=y$ and in $(1-bg(y))v(y)=1$ gives $g_1=1$, $v_0=1$ and
\begin{equation*}
 g_j=-a\sum_{\ell=1}^{j-1}g_\ell v_{j-\ell},\quad j\geq2,\quad
 v_k=b\sum_{\ell=1}^{k}g_\ell v_{k-\ell},\quad k\geq1.
\end{equation*}
Thus $g_j$ and $v_j$ can be computed alternately, one order at a
time, and the inverse of $f$ is thereby obtained. In contrast with the direct use of $f(g(y))=y$, which involves the
powers $g(y)^n$ for all $n$, the recursion requires only the product
of two series at each order.

The above construction carries over to the Born and inverse Born
series.
What changes is the cost of computing the $g_j$ directly. Because the
operators that define the series do not commute, terms of the $g_j$
that would combine in the commutative case remain distinct, and their
number grows exponentially with $j$. The recursion avoids this cost.
See Section \ref{sec:algebra} for further details.

\section{Convergence and error of the inverse Born series}
\label{sec:ibs-convergence}

We prove Theorems~\ref{thm:ibs} and \ref{thm:ibs-error} by bounding the
norms of $L_j(\phi,\dots, \phi)$ by the coefficients of a power series with nonnegative coefficients. This is then used to prove the 
convergence of the IBS and bound its truncation error.

\subsection{Convergence}

\begin{proof}[Proof of Theorem~\ref{thm:ibs}]
Assume that $L_1\neq0$ and define $c_1=1$ and, for $j\geq2$,
\begin{equation}
 c_j=\nu\|L_1\|\sum_{n=2}^{j}\mu^{n-1}
 \sum_{\substack{i_1+\cdots+i_n=j}}
 c_{i_1}\cdots c_{i_n}.
 \label{eq:majorant-coefficients}
\end{equation}
We claim that
\begin{equation}
 \|L_j(\phi,\ldots,\phi)\|_X
 \leq c_j\|L_1\phi\|_X^j,
 \quad j\geq1 {.}
 \label{eq:full-coefficient-bound}
\end{equation}
The proof of the claim follows by induction and the fact that $c_j$ is nonnegative.
To see this, taking norms in \eqref{eq:ibs-rec} and using
\eqref{eq:born-bound},  we obtain
\begin{align*}
 \|L_j(\phi,\ldots,\phi)\|_X
 &\leq\sum_{n=2}^{j}\sum_{i_1+\cdots+i_n=j}
 \|L_1\|\,\|K_n\|
 \prod_{k=1}^{n}\|L_{i_k}(\phi,\ldots,\phi)\|_X\\
 &\leq\nu\|L_1\|\sum_{n=2}^{j}\mu^{n-1}
 \sum_{i_1+\cdots+i_n=j}
 c_{i_1}\cdots c_{i_n}\,\|L_1\phi\|_X^{i_1+\cdots+i_n}
 =c_j\|L_1\phi\|_X^j .
\end{align*}
The theorem is thus reduced to proving the
convergence of the scalar series $\sum_jc_jt^j$ at
$t=\|L_1\phi\|_X$.

The formal power series $$\tau(t)=\sum_{j=1}^{\infty}c_jt^j$$
satisfies
\begin{equation}
 \tau(t)=t+\nu\|L_1\|\sum_{n=2}^{\infty}
                   \mu^{n-1}\tau(t)^n
 =t+\frac{\mu\nu\|L_1\|\tau(t)^2}{1-\mu\tau(t)} .
 \label{eq:tau-equation}
\end{equation}
Indeed, the coefficient of $t^j$ in $\tau(t)^n$ is
$\sum_{i_1+\cdots+i_n=j}c_{i_1}\cdots c_{i_n}$, so
\eqref{eq:tau-equation} follows from multiplying
\eqref{eq:majorant-coefficients} by $t^j$ and summing over $j$.
Multiplying \eqref{eq:tau-equation} by $1-\mu\tau$, we see that
$\tau$ obeys the quadratic equation
\begin{equation}
 \mu(1+\nu\|L_1\|)\tau^2-(1+\mu t)\tau+t=0 ,
 \label{eq:tau-quadratic}
\end{equation}
whose discriminant is
\begin{equation}
 D(t)=(1-\mu t)^2-4\mu\nu\|L_1\|t=\mu^2(t-t_-)(t-t_+),
 \label{eq:discriminant}
\end{equation}
where the zeros of $D$ are
\begin{equation*}
 t_\pm=\frac{\bigl(\sqrt{1+\nu\|L_1\|}\pm\sqrt{\nu\|L_1\|}\bigr)^2}{\mu}.
\end{equation*}
Since $\nu\|L_1\|>0$, we have $0<t_-<t_+$, and $t_-$ is the
right-hand side of \eqref{eq:majorant-radius}.

We now show that the series $\tau(t)$ converges for $|t|<t_-$ and
that its sum is the root of \eqref{eq:tau-quadratic} that vanishes at
$t=0$. We denote this root by $\tau_*(t)$; it is given by
\eqref{eq:tau}, with the branch of the square root that equals $1$ at
$t=0$. Since $D$ has no zeros in the disk $|t|<t_-$ and $D(0)=1$,
$\tau_*$ is analytic in this disk and vanishes at $t=0$. Thus its
Taylor series $\sum_jb_jt^j$ converges there. It remains to show
that $b_j=c_j$. We write \eqref{eq:tau-quadratic} as
\begin{equation*}
 \tau=t-\mu t\,\tau+\mu(1+\nu\|L_1\|)\,\tau^2 .
\end{equation*}
The function $\tau_*$ satisfies this equation.
Equating the coefficients of $t^j$ and using $b_0=0$, we obtain
$b_1=1$ and
\begin{equation*}
 b_j=\mu(1+\nu\|L_1\|)\sum_{i=1}^{j-1}b_ib_{j-i}-\mu b_{j-1},
 \quad j\geq2 .
\end{equation*}
This recurrence determines each $b_j$ from $b_1,\ldots,b_{j-1}$.
By \eqref{eq:tau-equation}, the series $\sum_jc_jt^j$ also satisfies
\eqref{eq:tau-quadratic}, so its coefficients obey the same
recurrence with $c_1=1$. By induction, $c_j=b_j$ for every $j$.
Thus $\tau(t)$ converges for $|t|<t_-$, and its sum is $\tau_*(t)$.
Note that for $0\leq t<t_-$, the series $\tau(t)$ agrees with the
function $\tau$ defined by \eqref{eq:tau} in
Theorem~\ref{thm:ibs-error}.

Suppose now that \eqref{eq:majorant-radius} holds, that is,
$\|L_1\phi\|_X<t_-$. By \eqref{eq:full-coefficient-bound},
\begin{equation}
 \sum_{j=1}^{\infty}\|L_j(\phi,\ldots,\phi)\|_X
 \leq\sum_{j=1}^{\infty}c_j\|L_1\phi\|_X^j
 =\tau(\|L_1\phi\|_X)<\infty .
 \label{eq:majorant-bound}
\end{equation}
The IBS therefore converges and its sum $\widetilde\eta$ satisfies
$\|\widetilde\eta\|_X\leq\tau(\|L_1\phi\|_X)$.
\end{proof}

\subsubsection{Relation to previous work}
\label{sec:prior-convergence}

The radius of convergence of the IBS 
given in \cite[Theorem 2.2]{HoskinsSchotland2022} is
\begin{equation}
 \frac{\sqrt{16M^{2}+1}
       -4M}{2\mu} ,
 \label{eq:known-radius}
\end{equation}
where $M=\max\{2,\nu\|L_1\|\}$.
The radius in \eqref{eq:majorant-radius} is strictly larger.
For large $\nu\|L_1\|$, the radius in Theorem \ref{thm:ibs} is asymptotically 
$1/(4\mu\nu\|L_1\|)$, while
\eqref{eq:known-radius} is asymptotically
$1/(16\mu\nu\|L_1\|)$. The radius of convergence in Theorem \ref{thm:ibs} is thus improved by a factor approaching four.

\subsection{Error estimate}
\label{sec:full-error}
The idea of the proof of Theorem \ref{thm:ibs-error} is as follows.  Applying $L_1$ to the Born
series \eqref{eq:forward} shows that the true $\eta$
satisfies
\begin{equation*}
 L_1K_1\eta+\sum_{m=2}^{\infty}L_1K_m(\eta,\ldots,\eta)=L_1\phi .
\end{equation*}
We show below that the sum $\widetilde\eta$ of the IBS satisfies
\begin{equation*}
 \widetilde\eta+\sum_{m=2}^{\infty}
 L_1K_m(\widetilde\eta,\ldots,\widetilde\eta)=L_1\phi .
\end{equation*}
The above equations have the same form except in the linear term, and
they coincide if $L_1K_1=I$. Therefore the difference
between $\eta$ and $\widetilde\eta$ is controlled by
$(I-L_1K_1)\eta$. The nonlinear terms, which arise from the Born
series, increase this difference by at most a bounded factor, provided that
$\|\eta\|_X$ and $\|\widetilde\eta\|_X$ are sufficiently
small. 

\begin{proof}[Proof of Theorem~\ref{thm:ibs-error}]
We 
assume that $L_1\neq0$ and write
\begin{equation*}
 R=1-\sqrt{\frac{\nu\|L_1\|}{1+\nu\|L_1\|}},
 \quad
 Q(u)=\sum_{m=2}^{\infty}L_1K_m(u,\ldots,u),
\end{equation*}
so that \eqref{eq:ibs-error-condition} becomes $\mu\|\eta\|_X<R$. By
\eqref{eq:born-bound}, the series for $Q(u)$ converges 
when $\mu\|u\|_X<1$. The proof proceeds in steps.

\emph{Step 1. } We require bounds on $\eta$ and $\widetilde\eta$. The bound on
$\eta$ is $\mu\|\eta\|_X<R$. By the proof of Theorem~\ref{thm:ibs},
the function $\tau$ defined by \eqref{eq:tau} is the sum of the series
$\sum_jc_jt^j$ for $0\leq t<t_-$. For $\widetilde\eta$,
we evaluate $\tau$ at $t_-$. There the discriminant
\eqref{eq:discriminant} vanishes, and since
$$1+\mu t_-=2(1+\nu\|L_1\|)-2\sqrt{\nu\|L_1\|(1+\nu\|L_1\|)},$$
\eqref{eq:tau} gives
\begin{equation*}
 \mu\tau(t_-)=\frac{1+\mu t_-}{2(1+\nu\|L_1\|)}=R .
\end{equation*}
Since $c_1=1$ and $c_j\geq0$, $\tau$ is strictly increasing on
$[0,t_-)$, and by \eqref{eq:tau} it is continuous at $t_-$.
Therefore,
\begin{equation}
 \mu\tau(t)<R,
 \quad 0\leq t<t_- ,
 \label{eq:tau-endpoint}
\end{equation}
and by \eqref{eq:majorant-bound},
\begin{equation}
 \mu\|\widetilde\eta\|_X\leq
 \mu\sum_{j=1}^{\infty}\|L_j(\phi,\ldots,\phi)\|_X
 \leq\mu\tau(\|L_1\phi\|_X)<R .
 \label{eq:ibs-uniform-sum-bound}
\end{equation}
In particular,
\begin{equation}
 \mu\sum_{j=1}^{\infty}
 \|L_j(\phi,\ldots,\phi)\|_X<1.
 \label{eq:regroup}
\end{equation}

\emph{Step 2.} We now derive the equations obeyed by $\eta$ and $\widetilde\eta$.
Since $\mu\|\eta\|_X<1$, the forward series \eqref{eq:forward}
converges and applying $L_1$ to it gives
\begin{equation}
 L_1K_1\eta+Q(\eta)=L_1\phi .
 \label{eq:transformed-forward}
\end{equation}
The sum of the IBS satisfies 
\begin{equation}
 \widetilde\eta+Q(\widetilde\eta)=L_1\phi .
 \label{eq:full-equation}
\end{equation}
To see this, substitute $\widetilde\eta=\sum_jL_j(\phi,\ldots,\phi)$
into $Q$. By multilinearity, $Q(\widetilde\eta)$ is the sum of the
terms
$L_1K_m\bigl(L_{i_1}(\phi,\ldots,\phi),\ldots,L_{i_m}(\phi,\ldots,\phi)\bigr)$
over all $m\geq2$ and $i_1,\ldots,i_m\geq1$. By \eqref{eq:born-bound},
the sum of the norms of these terms is at most
$\sum_{m\geq2}\nu\|L_1\|\mu^{m-1}
(\sum_j\|L_j(\phi,\ldots,\phi)\|_X)^m$, a geometric series that
converges by \eqref{eq:regroup}. The sum therefore converges
absolutely, and we may collect its terms by total degree
$j=i_1+\cdots+i_m$. By \eqref{eq:ibs-rec}, the terms of
degree $j\geq2$ sum to $-L_j(\phi,\ldots,\phi)$, so
\[
 Q(\widetilde\eta)=-\sum_{j\geq2}L_j(\phi,\ldots,\phi)
 =L_1\phi-\widetilde\eta .
\]

\emph{Step 3.} We now determine the error. Subtracting
\eqref{eq:full-equation} from \eqref{eq:transformed-forward} gives
\begin{equation}
 \eta-\widetilde\eta
 =(I-L_1K_1)\eta-\bigl(Q(\eta)-Q(\widetilde\eta)\bigr).
 \label{eq:ibs-error-identity}
\end{equation}
The first term on right hand side above is the regularization error. To bound the second,
let $\mu\|u\|_X<1$ and $\mu\|v\|_X<1$. By multilinearity,
$L_1K_m(u,\ldots,u)-L_1K_m(v,\ldots,v)$ is the sum over
$\ell=0,\ldots,m-1$ of $L_1K_m$ applied to $m-1-\ell$ copies of $u$,
then $u-v$, then $\ell$ copies of $v$. Using
\eqref{eq:born-bound}, we obtain
\begin{align}
 \|Q(u)-Q(v)\|_X
 &\leq\nu\|L_1\|\sum_{m=2}^{\infty}\mu^{m-1}
 \sum_{\ell=0}^{m-1}\|u\|_X^{m-1-\ell}\|v\|_X^{\ell}\,
 \|u-v\|_X
 \nonumber\\
 &=\nu\|L_1\|
 \left[\frac{1}{(1-\mu\|u\|_X)(1-\mu\|v\|_X)}-1\right]
 \|u-v\|_X ,
 \label{eq:two-norm-bound}
\end{align}
where the equality follows by summing the two geometric series.

\emph{Step 4.} We apply \eqref{eq:two-norm-bound} with
$u=\eta$ and $v=\widetilde\eta$. By \eqref{eq:ibs-uniform-sum-bound},
\[
 1/(1-\mu\|\widetilde\eta\|_X)<1/(1-R)
 =\sqrt{(1+\nu\|L_1\|)/(\nu\|L_1\|)} ,
\]
so the coefficient in
\eqref{eq:two-norm-bound} satisfies
\begin{equation}
 \nu\|L_1\|
 \left[
 \frac{1}
 {(1-\mu\|\eta\|_X)(1-\mu\|\widetilde\eta\|_X)}-1
 \right]
 \leq
 \frac{\sqrt{\nu\|L_1\|(1+\nu\|L_1\|)}}
 {1-\mu\|\eta\|_X}
 -\nu\|L_1\|<1,
 \label{eq:ibs-uniform-absorption}
\end{equation}
where the last inequality is equivalent to $\mu\|\eta\|_X<R$.
Taking norms in \eqref{eq:ibs-error-identity} and rearranging,
we obtain
\begin{equation}
 \|\eta-\widetilde\eta\|_X
 \leq
 \frac{(1-\mu\|\eta\|_X)\,\|(I-L_1K_1)\eta\|_X}
 {(1+\nu\|L_1\|)(1-\mu\|\eta\|_X)
  -\sqrt{\nu\|L_1\|(1+\nu\|L_1\|)}} .
 \label{eq:ibs-limit-error}
\end{equation}

\emph{Step 5.} To estimate the truncation error, we note that
$\|L_1\phi\|_X<\rho<t_-$ and $c_j\geq0$. The triangle inequality and
\eqref{eq:full-coefficient-bound} then give
\begin{align}
 \left\|\widetilde\eta-
 \sum_{j=1}^{N}L_j(\phi,\ldots,\phi)\right\|_X
 &\leq\sum_{j=N+1}^{\infty}c_j\|L_1\phi\|_X^j
 \leq
 \left(\frac{\|L_1\phi\|_X}{\rho}\right)^{N+1}
 \sum_{j=N+1}^{\infty}c_j\rho^j
 \nonumber\\
 &\leq\tau(\rho)
 \left(\frac{\|L_1\phi\|_X}{\rho}\right)^{N+1}.
 \label{eq:full-tail}
\end{align}
Finally, the triangle inequality
\begin{equation*}
 \left\|\eta-\sum_{j=1}^{N}L_j(\phi,\ldots,\phi)\right\|_X
 \leq\|\eta-\widetilde\eta\|_X+
 \left\|\widetilde\eta-
       \sum_{j=1}^{N}L_j(\phi,\ldots,\phi)\right\|_X ,
\end{equation*}
together with \eqref{eq:ibs-limit-error} and \eqref{eq:full-tail},
proves \eqref{eq:ibs-error}.
\end{proof}


\section{Fast algorithm}
\label{sec:propagation}

In this section we prove Theorem~\ref{thm:propagation}. The idea is as follows.
 By \eqref{eq:ibs-rec} and
\eqref{eq:ls-born}, evaluating $L_j(\phi,\ldots,\phi)$ involves a
sum of terms of the form
\begin{equation*}
 A\bigl(\eta_{i_1}V\bigl(\eta_{i_2}V(\cdots V(\eta_{i_n}u_0))\bigr)\bigr),
 \quad i_1+\cdots+i_n=j,\quad n\geq2,
\end{equation*}
one for each way of writing $j$ as an ordered sum of at least two
positive integers. Here $\eta_i=L_i(\phi,\ldots,\phi)$ for $i<j$.
Each term describes a multiple-scattering path: the
incident field $u_0$ scatters from $\eta_{i_n}$, propagates by $V$,
scatters from $\eta_{i_{n-1}}$, and so on, until it scatters from
$\eta_{i_1}$ and is mapped to the data by $A$. There are $2^{j-1}-1$
such paths, and evaluating them one at a time requires exponentially
many applications of $V$. Many paths, however, share their initial
segments. The field $u_k$ is the sum of all segments
$V(\eta_{i_1}V(\cdots V(\eta_{i_m}u_0)))$ of order
$k=i_1+\cdots+i_m$, and it
is obtained from the fields of lower order by one further scattering
and a single application of $V$. This corresponds to the Lippmann--Schwinger equation expanded order by order. Every path of order $j$ ends with
a scattering from some $\eta_\ell$, preceded by a segment of order
$j-\ell$. The sum of all paths of order $j$ is therefore
$A\bigl(\sum_{\ell=1}^{j-1}\eta_\ell u_{j-\ell}\bigr)$, and each
path is counted exactly once. Each order thus costs one application of $V$ instead of the $(j-1)2^{j-2}$ needed to evaluate its paths separately, and the
first $N$ terms cost $N-1$ applications of $V$ instead of
$(N-2)2^{N-1}+1$.

\begin{lemma}\label{lem:field}
Let $\eta_1,\eta_2,\ldots\in X$ be given, and let $u_1,u_2,\ldots$ be
defined by the first equation in \eqref{eq:propagation}. Then, for
$k\geq1$,
\begin{equation}
 u_k=\sum_{m=1}^{k}\sum_{i_1+\cdots+i_m=k}
 V\bigl(\eta_{i_1}V\bigl(\eta_{i_2}V(\cdots
 V(\eta_{i_m}u_0)\cdots)\bigr)\bigr),
 \label{eq:field-compositions}
\end{equation}
that is, $u_k$ is the sum of all segments of order $k$.
\end{lemma}

\begin{proof}
For $k=1$, both sides equal $V(\eta_1u_0)$. Let $k\geq2$ and suppose
the assertion holds for all orders below $k$. By
\eqref{eq:propagation},
\begin{equation*}
 u_k=V(\eta_ku_0)+\sum_{\ell=1}^{k-1}V(\eta_\ell u_{k-\ell}).
\end{equation*}
The first term is the segment with the single factor $\eta_k$. By
the induction hypothesis and linearity, $V(\eta_\ell u_{k-\ell})$ is
the sum of the segments of order $k$ whose last factor is
$\eta_\ell$, that is, those with $i_1=\ell$. Every segment with at
least two factors has exactly one last factor $\eta_\ell$ with
$1\leq\ell\leq k-1$, so each segment of order $k$ appears exactly
once.
\end{proof}

\subsection{Proof of Theorem~\ref{thm:propagation}}
\begin{proof}
We argue by induction on $j$. Since $\eta_1=L_1\phi$, the assertion
holds for $j=1$. Let $j\geq2$ and suppose that
$\eta_i=L_i(\phi,\ldots,\phi)$ for $i<j$. By \eqref{eq:ibs-rec} and
the induction hypothesis,
\begin{equation*}
 L_j(\phi,\ldots,\phi)=-\sum_{n=2}^{j}\sum_{i_1+\cdots+i_n=j}
 L_1K_n(\eta_{i_1},\ldots,\eta_{i_n}).
\end{equation*}
By \eqref{eq:ls-born},
\begin{equation*}
 K_n(\eta_{i_1},\ldots,\eta_{i_n})=A(\eta_{i_1}s),
 \quad
 s=V\bigl(\eta_{i_2}V(\cdots V(\eta_{i_n}u_0))\bigr),
\end{equation*}
where $s$ is a segment of order $j-i_1$. Conversely, for each $\ell$
with $1\leq\ell\leq j-1$, every segment of order $j-\ell$ arises in
this way from exactly one term with $i_1=\ell$. Grouping the terms by
$\ell=i_1$ and using Lemma~\ref{lem:field} and linearity, we obtain
\begin{equation*}
 \sum_{n=2}^{j}\sum_{i_1+\cdots+i_n=j}K_n(\eta_{i_1},\ldots,\eta_{i_n})
 =A\Bigl(\sum_{\ell=1}^{j-1}\eta_\ell u_{j-\ell}\Bigr).
\end{equation*}
Applying $-L_1$ to both sides, we obtain $L_j(\phi,\ldots,\phi)$ on
the left, by the expression for $L_j(\phi,\ldots,\phi)$ above, and
$\eta_j$ on the right, by the second equation in
\eqref{eq:propagation}. Thus $\eta_j=L_j(\phi,\ldots,\phi)$.
\end{proof}

\subsection{Cost and storage}

We measure the cost of computing $\eta_j=L_j(\phi,\ldots,\phi)$ by the
number of applications of $V$, $A$ and $L_1$ and the number of
products $\eta_\ell u$ that are required. In the scattering problem of
Section~\ref{sec:scattering}, $V$ is applied once for every incident
direction, and its cost dominates that of a product. The cost depends
on what is stored.

\emph{\bf Evaluation tree by tree.} If each $L_{i_k}(\phi,\ldots,\phi)$ in
\eqref{eq:ibs-rec} is expanded in turn, $\eta_j$ becomes the sum over
trees of Section~\ref{sec:combinatorics}, and each tree can be
evaluated separately. An internal vertex with $n$ children
costs $n-1$ applications of $V$ and one each for $A$ and $L_1$. A tree
with $j$ leaves and $I$ internal vertices has $I+j-1$ edges, so the
sum of $n-1$ over its internal vertices is $j-1$. Every tree
therefore costs exactly $j-1$ applications of $V$, and $\eta_j$ costs
$(j-1)r_j$, which grows asymptotically as
$(j-1)r_j\sim C\,j^{-1/2}(3+2\sqrt2)^j$, with $C$ as in
Section~\ref{sec:combinatorics}. Recursive evaluation without
storage, in which each call returns the sum over its subtrees, costs
less, but its cost also grows exponentially.

\emph{\bf Evaluation with the coefficients stored.} If
$\eta_1,\ldots,\eta_{j-1}$ are stored, \eqref{eq:ibs-rec} requires one
chain for each composition of $j$. There are
$\binom{j-1}{n-1}$ compositions with $n$ parts, and each costs $n-1$
applications of $V$. Since $A$ and $L_1$ are linear, they can be
applied once to the sum of the chains, so the order $j$ costs
$$\sum_{n=2}^{j}(n-1)\binom{j-1}{n-1}=(j-1)2^{j-2}$$ applications of
$V$ and one each of $A$ and $L_1$. Since $\eta_j$ requires all the
lower coefficients, the first $N$ coefficients cost
\begin{equation}
 \sum_{j=2}^{N}\sum_{n=2}^{j}(n-1)\binom{j-1}{n-1}
 =\sum_{j=2}^{N}(j-1)2^{j-2}
 =(N-2)2^{N-1}+1
 \label{eq:direct-count}
\end{equation}
applications of $V$. The growth is still exponential.

\emph{\bf Evaluation with the coefficients and fields stored.} If the
fields $u_1,\ldots,u_{j-1}$ are stored as well, the order $j$ costs
the $j$ products $\eta_\ell u_{j-\ell}$, $1\leq\ell\leq j$. The first
$j-1$ of them, followed by one application each of $A$ and $L_1$,
give $\eta_j$, and all $j$, followed by one application of $V$, give
$u_j$. This is the fast algorithm of Theorem~\ref{thm:propagation}.
The total costs of the last two methods are as follows.

\begin{proposition}[Cost of the fast algorithm]
\label{prop:cost}
Suppose the operators $K_j$ are given by \eqref{eq:ls-born}, let
$N\geq2$, and let $C_V$, $C_A$, $C_L$ and $C_P$ be the costs of one
application of $V$, $A$ and $L_1$ and of one product $\eta_\ell u$.
\begin{enumerate}
\item[(a)] Computing $\eta_1,\ldots,\eta_N$ by
Theorem~\ref{thm:propagation} requires $N-1$ applications of $V$,
$N-1$ applications of $A$, $N$ applications of $L_1$ and
$(N-1)(N+2)/2$ products, at the total cost
\begin{equation}
 (N-1)(C_V+C_A)+NC_L+\tfrac12(N-1)(N+2)\,C_P .
 \label{eq:cost-fast}
\end{equation}
It stores the fields $u_0,\ldots,u_{N-1}$ and the coefficients
$\eta_1,\ldots,\eta_N$.
\item[(b)] Computing $\eta_1,\ldots,\eta_N$ from \eqref{eq:ibs-rec},
with $\eta_1,\ldots,\eta_{N-1}$ stored and every composition
evaluated separately by \eqref{eq:ls-born}, requires
$(N-2)2^{N-1}+1$ applications of $V$, $N-1$ applications of $A$,
$N$ applications of $L_1$ and $N(2^{N-1}-1)$ products, at the total
cost
\begin{equation}
 \bigl((N-2)2^{N-1}+1\bigr)C_V+(N-1)C_A+NC_L
 +N\bigl(2^{N-1}-1\bigr)C_P .
 \label{eq:cost-direct}
\end{equation}
\end{enumerate}
\end{proposition}

\begin{proof}
(a) The fields $u_1,\ldots,u_{N-1}$ require one application of $V$
each, and $u_N$ is not needed. The coefficient $\eta_1$ requires one
application of $L_1$, and $\eta_2,\ldots,\eta_N$ require one
application each of $A$ and $L_1$. For $1\leq j\leq N-1$, the sum
for $u_j$ in \eqref{eq:propagation} has $j$ products, and its first
$j-1$ terms form the sum for $\eta_j$; the sum for $\eta_N$ has
$N-1$ products. The total is
$\sum_{j=1}^{N-1}j+(N-1)=(N-1)(N+2)/2$.

(b) The number of applications of $V$ is \eqref{eq:direct-count}.
Since $A$ and $L_1$ are linear, they are applied once at each
order, to the sum of the paths of that order. A composition with
$n$ parts requires $n$ products, so the order $j$ requires
$\sum_{n=2}^{j}n\binom{j-1}{n-1}=(j+1)2^{j-2}-1$ products, and the
sum of these numbers over $j=2,\ldots,N$ is $N(2^{N-1}-1)$.
\end{proof}

Table~\ref{tab:counts} gives the number of applications of $V$
required by each method. The fast algorithm reduces this number by a
factor of about $2^{N-1}$ for large $N$ compared to the direct method. That is, the fast algorithm is exponentially faster: for $N=60$ it requires $59$
applications of $V$, compared with $3.3\times10^{19}$ for direct
evaluation. The same holds for the total cost, since the number of
products grows as $N^2$ for the fast algorithm and as $N2^{N-1}$ for
the direct method, while the numbers of applications of $A$ and $L_1$
are the same. The price is storage: the fast algorithm keeps the
fields $u_0,\ldots,u_{N-1}$ in addition to the coefficients, so the
memory grows linearly in $N$, while the time saved grows
exponentially.

 \begin{table}[htbp]
\centering
\begin{tabular}{rrr}
\hline
$N$ & Direct evaluation & Fast algorithm\\
\hline
$5$ & $49$ & $4$\\
$10$ & $4\,097$ & $9$\\
$20$ & $9\,437\,185$ & $19$\\
$60$ & $3.3\times10^{19}$ & $59$\\
\hline
\end{tabular}
\bigskip
\caption{Applications of $V$ needed for the first $N$ coefficients by
direct evaluation and by the fast algorithm of
Theorem~\ref{thm:propagation} (Proposition~\ref{prop:cost}).}
\label{tab:counts}
\end{table}

In the scattering problem of Section~\ref{sec:scattering}, with $n_s$
incident directions, an $n\times n$ spatial grid and $|\mathcal I_a|$
points in the support of $\eta$, an application of $V$ costs
$O(n_sn^2\log n)$ operations by the FFT, and a product $\eta_\ell u$
costs $O(n_s|\mathcal I_a|)$. By \eqref{eq:cost-fast}, the first $N$
terms of the IBS therefore cost
\begin{equation*}
 (N-1)(C_V+C_A)+NC_L+O\bigl(N^2n_s|\mathcal I_a|\bigr).
\end{equation*}

\begin{remark}
The setting described by \eqref{eq:ls-structure} arises in many of the
problems to which the IBS has been applied. For the scalar wave  equation, $V$ corresponds to the volume potential and $A$ the far-field map
 \cite{ColtonKress2019}. For near-field data, $A$ is the restriction of the Green's function to the detectors. Similar considerations apply to the diffusion equation in optical tomography and the Schr\"odinger equation.
\end{remark}

\section{Combinatorial and algebraic structure}
\label{sec:structures}
We now discuss the combinatorial and algebraic structures underlying Theorem~\ref{thm:propagation}. 
Although the results of this section are not necessary to implement the fast algorithm, they are useful for understanding its mathematical structure.
Throughout, we will refer to the $\eta_j$ as coefficients, $u_j$ as fields, and application of $V$ as propagation.

\subsection{Combinatorial structure}
\label{sec:combinatorics}
\begin{figure}[htbp]
\centering
\begin{tikzpicture}[
  x=1.55cm, y=0.82cm,
  src/.style={circle, draw, fill=white, inner sep=0pt, minimum size=5pt},
  prop/.style={circle, draw, fill=black, inner sep=0pt, minimum size=5pt},
  far/.style={rectangle, draw, fill=black, inner sep=0pt, minimum size=5pt},
  arc/.style={-{Stealth[length=3pt]}, thin, shorten <=1.5pt, shorten >=1.5pt},
  every label/.style={font=\footnotesize}]
  \node[font=\small] at (-0.75,1.2) {(a)};
  \foreach \d in {0,...,4} \node[font=\footnotesize] at (\d,1.2) {$\d$};
  \node[font=\footnotesize, anchor=west] at (4.35,1.2) {term in \eqref{eq:ibs-rec}};
  \foreach \row/\sums/\lab in {
      0/{0,1,2,3,4}/{K_4(\eta_1,\eta_1,\eta_1,\eta_1)},
      1/{0,1,2,4}/{K_3(\eta_2,\eta_1,\eta_1)},
      2/{0,1,3,4}/{K_3(\eta_1,\eta_2,\eta_1)},
      3/{0,2,3,4}/{K_3(\eta_1,\eta_1,\eta_2)},
      4/{0,1,4}/{K_2(\eta_3,\eta_1)},
      5/{0,3,4}/{K_2(\eta_1,\eta_3)},
      6/{0,2,4}/{K_2(\eta_2,\eta_2)}} {
    \pgfmathsetmacro{\y}{-\row}
    \foreach \s [count=\i, remember=\s as \prev (initially -1)] in \sums {
      \ifnum\s=0
        \node[src] (r\row-\s) at (\s,\y) {};
      \else\ifnum\s=4
        \node[far] (r\row-\s) at (\s,\y) {};
      \else
        \node[prop] (r\row-\s) at (\s,\y) {};
      \fi\fi
      \ifnum\prev>-1
        \draw[arc] (r\row-\prev) to[bend left=28] (r\row-\s);
      \fi
    }
    \node[anchor=west, font=\footnotesize] at (4.35,\y) {$\lab$};
  }
  \begin{scope}[yshift=-8.6cm]
    \node[font=\small] at (-0.75,2.9) {(b)};
    \node[src]  (n0) at (0,0) {};
    \node[prop] (n1) at (1,0) {};
    \node[prop] (n2) at (2,0) {};
    \node[prop] (n3) at (3,0) {};
    \node[far]  (n4) at (4,0) {};
    \foreach \k/\l in {0/1,1/2,2/3, 0/2,1/3, 0/3}
      \draw[arc, gray] (n\k) to[out=72,in=108] (n\l);
    \foreach \k in {1,2,3}
      \draw[arc, very thick] (n\k) to[out=72,in=108] (n4);
    \draw[arc, dashed] (n0) to[out=72,in=108] (n4);
    \node[below=3pt of n0, font=\footnotesize] {$u_0$};
    \node[below=3pt of n1, font=\footnotesize] {$u_1$};
    \node[below=3pt of n2, font=\footnotesize] {$u_2$};
    \node[below=3pt of n3, font=\footnotesize] {$u_3$};
    \node[below=3pt of n4, font=\footnotesize] {$-L_1A$};
  \end{scope}
  \begin{scope}[yshift=-11.3cm]
    \node[font=\small] at (-0.75,0.9) {(c)};
    \node[src]  (c0) at (0,0) {};
    \node[prop] (c1) at (1,0) {};
    \node[prop] (c2) at (2,0) {};
    \node[far]  (c4) at (4,0) {};
    \draw[arc] (c0) to[bend left=28] node[above, font=\footnotesize] {$\eta_1$} (c1);
    \draw[arc] (c1) to[bend left=28] node[above, font=\footnotesize] {$\eta_1$} (c2);
    \draw[arc, very thick] (c2) to[bend left=28] coordinate[pos=0.5] (m2)
      node[above, font=\footnotesize] {$\eta_2$} (c4);
    \node[below=2pt of c0, font=\footnotesize] {$u_0$};
    \node[below=2pt of c4, font=\footnotesize] {$-L_1A$};
    \node[src]  (d0) at (2,-1.9) {};
    \node[prop] (d1) at (3,-1.9) {};
    \node[far]  (d2) at (4,-1.9) {};
    \draw[arc] (d0) to[bend left=28] node[above, font=\footnotesize] {$\eta_1$} (d1);
    \draw[arc] (d1) to[bend left=28] node[above, font=\footnotesize] {$\eta_1$} (d2);
    \node[below=2pt of d0, font=\footnotesize] {$u_0$};
    \node[below=2pt of d2, font=\footnotesize] {$-L_1A$};
    \draw[densely dotted] (m2) -- (m2 |- 0,-1.45);
    \begin{scope}[x=1cm, y=1cm,
        vtx/.style={draw, rounded corners=1pt, inner sep=2.5pt, font=\footnotesize},
        leaf/.style={inner sep=1.5pt, font=\footnotesize},
        level distance=1.15cm, edge from parent/.style={draw, thin},
        level 1/.style={sibling distance=1.2cm}, level 2/.style={sibling distance=0.85cm}]
      \node[vtx] at (9.25,0.72) {$-L_1K_3$}
        child {node[vtx] {$-L_1K_2$}
          child {node[leaf] {$\eta_1$}}
          child {node[leaf] {$\eta_1$}}}
        child {node[leaf] {$\eta_1$}}
        child {node[leaf] {$\eta_1$}};
    \end{scope}
  \end{scope}
\end{tikzpicture}
\caption{Illustrating the combinatorics of terms of degree four. The horizontal position of a node
is its degree. (a) Direct evaluation of \eqref{eq:ibs-rec}: one
chain for each composition of $4$ with at least two parts. An arc of
length $\ell$ multiplies by $\eta_\ell$; each intermediate node
($\bullet$) is an application of $V$ and the last node
($\blacksquare$) an application of $A$. The chains start at the
incident field $u_0$ ($\circ$) and require $12$ applications of $V$
in all. (b) The nodes of equal degree in (a)
are merged into the $u_k$ of \eqref{eq:propagation}, each
obtained by one application of $V$, and an arc from $u_k$ to degree
$k+\ell$ carries $\eta_\ell$. The chains in (a) are the paths from
$u_0$ to the last node that avoid the dashed arc. The thick arcs form
the sum $\eta_3u_1+\eta_2u_2+\eta_1u_3$, to which $-L_1A$ is applied
to give $\eta_4$; the dashed arc $\eta_4u_0$ enters $u_4$ but not
this sum.
(c) The term $-L_1K_3(\eta_2,\eta_1,\eta_1)$ of degree four, with
$\eta_2=-L_1K_2(\eta_1,\eta_1)$, as a tree diagram (right) and as a
chain (left). Each vertex of the tree is a chain; the arc $\eta_2$ is
itself the chain drawn below it (dotted line), which
\eqref{eq:ibs-rec} computes once and reuses.}
\label{fig:compositions}
\end{figure}
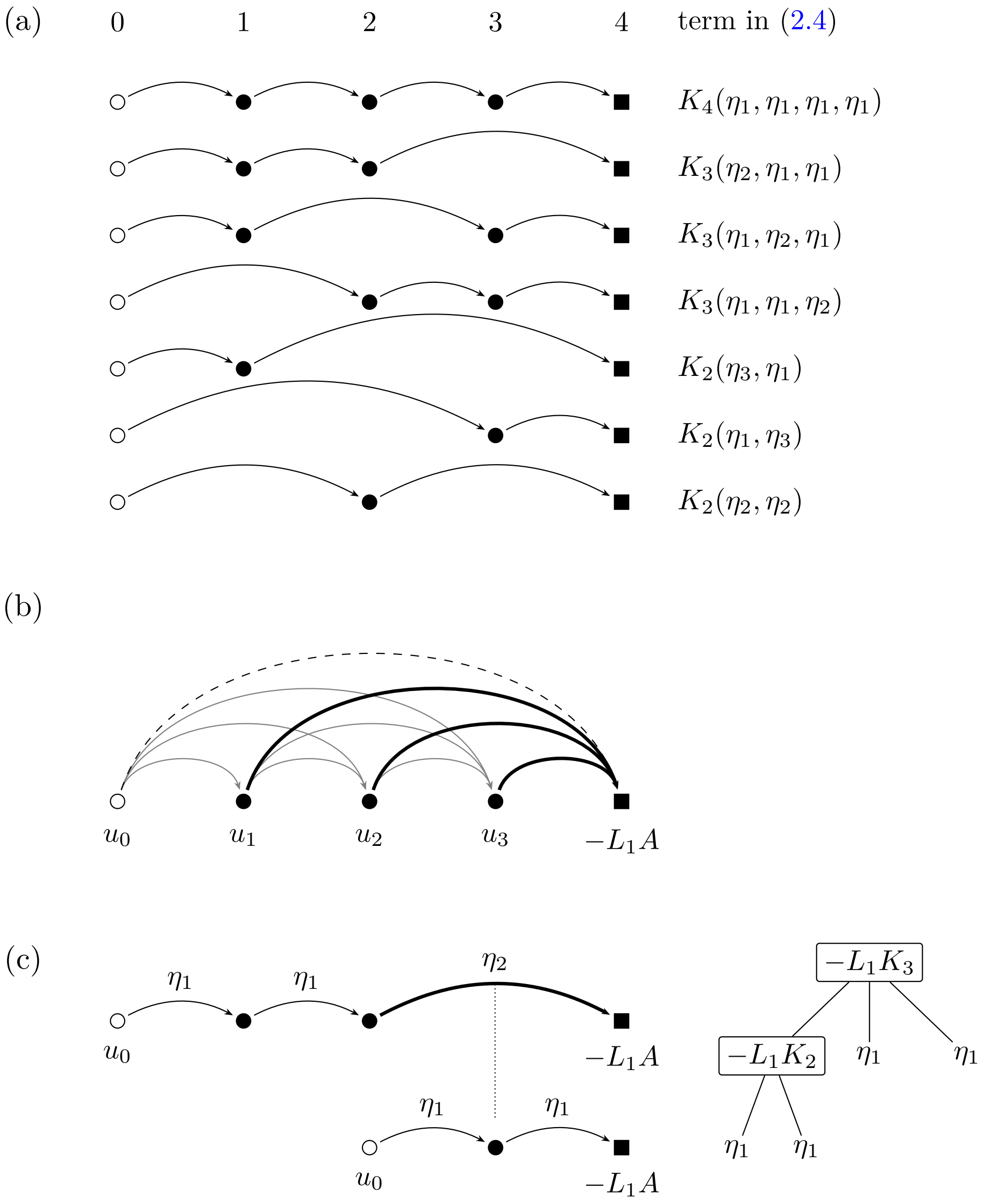

As explained in Section \ref{sec:propagation},  by \eqref{eq:ls-born}
each term $K_n(\eta_{i_1},\ldots,\eta_{i_n})$ in \eqref{eq:ibs-rec}
is evaluated as a chain: starting from $u_0$, one
multiplies by $\eta_{i_n}$, applies $V$, multiplies by
$\eta_{i_{n-1}}$, and so on, until the last multiplication, by
$\eta_{i_1}$, is followed by application of $A$ (Figure~\ref{fig:compositions}(a)).
We call the \emph{order} of a chain or segment the sum of the indices
of its factors.
Evaluated separately, the $2^{j-1}-1$ chains of order $j$ repeat
most of this, since many chains begin with the same factors.
We therefore group the chains by their initial segments. We note that
$u_k$ in \eqref{eq:propagation} is the sum of all segments of order
$k$ that begin at $u_0$ and end with an application of $V$
(Lemma~\ref{lem:field}). A chain of order $j$ whose last factor is
$\eta_\ell$, with $1\leq\ell\leq j-1$, consists of a segment of
order $j-\ell$ followed by multiplication by $\eta_\ell$ and an
application of $A$. Hence the sum of all the chains of order $j$ is
$A\bigl(\sum_{\ell=1}^{j-1}\eta_\ell
u_{j-\ell}\bigr)$, and a single application of $-L_1$ gives
$\eta_j$. The value $\ell=j$ is excluded, since it would give the
linear term $K_1\eta_j$, which does not appear in
\eqref{eq:ibs-rec}. The segments of order $j$ are formed in the
same way, with $V$ in place of $A$ and with $\ell=j$ allowed, which
gives $u_j=V\bigl(\sum_{\ell=1}^{j}\eta_\ell u_{j-\ell}\bigr)$. Since
the sum for $\eta_j$ involves only coefficients and fields of order
less than $j$, $\eta_j$ and $u_j$ can be computed alternately, one
order at a time. In the arc
diagram of Figure~\ref{fig:compositions}(b), the chains of order
$j$ are the paths from $u_0$ to the last node, and the fields $u_k$
are the nodes at which these paths are merged.

The structure of the recurrence \eqref{eq:ibs-rec}  becomes visible when it is expanded. If each $L_{i_k}(\phi,\ldots,\phi)$ on the right-hand side
of \eqref{eq:ibs-rec} is expanded in turn, $\eta_j$ becomes a sum
over plane trees with $j$ leaves, 
in which every internal vertex has at least two ordered children. 
Each leaf corresponds to $\eta_1=L_1\phi$, and
each internal vertex with $n\geq2$ children corresponds to the operator
$-L_1K_n$ applied to its children, taken in order. The number of
such trees $r_j$ satisfies the recurrence $$j\,r_j = 3(2j-3)\,r_{j-1}-(j-3)\,r_{j-2}.$$
Here 
$r_1,\ldots,r_6=1,1,3,11,45,197$, which grows asymptotically as
$$r_j \sim C\,j^{-3/2}(3+2\sqrt2)^j, \quad C=\frac{2^{1/4}(\sqrt2-1)}{4\sqrt\pi}\approx0.0695 .
$$
See Appendix \ref{app:trees}. By
\eqref{eq:ls-born}, each internal vertex is itself a chain, which ends with
$-L_1A$ (Figure~\ref{fig:compositions}(c)). Two kinds of repetition
therefore occur. First, the sum of all subtrees with $i$ leaves is
$\eta_i$, which \eqref{eq:ibs-rec} evaluates once. This collapses
the trees with $j$ leaves into $2^{j-1}-1$ chains, one for each
composition of $j$ with at least two parts. Second, chains that
begin with the same factors share their initial segments, which are
summed in the  $u_k$. This collapses the chains of order $j$
into one application each of $A$ and $L_1$, and the propagation of
the segments into one application of $V$ per order.

\subsection{Algebraic structure}
\label{sec:algebra}

The fields $u_k$, which by Section~\ref{sec:combinatorics} are sums
of segments, solve a triangular system of linear equations. Let $M_\eta$ denote
multiplication by $\eta$ and set $T_\ell=VM_{\eta_\ell}$, the operator
that multiplies by $\eta_\ell$ and then applies $V$. By
\eqref{eq:propagation},
\begin{equation}
 u_k=\sum_{\ell=1}^{k}T_\ell u_{k-\ell},\quad k\geq1.
 \label{eq:field-triangular}
\end{equation}
For the fields $u_0,\ldots,u_N$, this is the block lower triangular
system
\begin{equation}
 \begin{pmatrix}u_0\\u_1\\\vdots\\u_N\end{pmatrix}
 =\begin{pmatrix}u_0\\0\\\vdots\\0\end{pmatrix}
 +W\begin{pmatrix}u_0\\u_1\\\vdots\\u_N\end{pmatrix},
 \quad
 W_{km}=\begin{cases}T_{k-m},&k>m,\\0,&k\leq m,\end{cases}
 \label{eq:triangular-system}
\end{equation}
which is shown in Figure~\ref{fig:algebra} for $N=4$.

The  system \eqref{eq:triangular-system} is associated with a  graph, which is constructed as follows. Draw a node for each order $0,\ldots,N$ and
an arc of weight $T_{k-m}$ from $m$ to $k$ for each nonzero block
$W_{km}$. A path from $0$ to $k$ passes through orders
$0=d_0<d_1<\cdots<d_n=k$, and the lengths of its arcs,
$d_1-d_0,\ldots,d_n-d_{n-1}$, form a composition of $k$. The product
of the weights along the path, in the order in which the arcs are
traversed, applied to $u_0$, is a segment of
order $k$, and every segment arises from exactly one path. Since $W$
is strictly lower triangular, it is nilpotent,
$(I-W)^{-1}=\sum_{n=0}^{N}W^n$, and the block $(k,0)$ of $W^n$ is the
sum of the weights of the paths from $0$ to $k$ with $n$ arcs. Hence
$u_k$, the block $(k,0)$ of $(I-W)^{-1}$ applied to $u_0$, is the sum
of all the segments of order $k$, in agreement with
Lemma~\ref{lem:field}.
The $2^{k-1}$ compositions of $k$ are the terms of this geometric
series.

Forward substitution computes $u_1,\ldots,u_N$ one row at a time,
without enumerating the paths. Row $k$ uses each of the blocks
$W_{k0},\ldots,W_{k,k-1}$ once, so the work is proportional to the
number of blocks rather than to the number of paths. Moreover, every
block in row $k$ has the form $VM_{\eta_\ell}$, so that by linearity
$\sum_\ell T_\ell u_{k-\ell}=V\bigl(\sum_\ell\eta_\ell u_{k-\ell}\bigr)$,
and each row costs $k$ products and a single application of $V$. In
the terms of Section~\ref{sec:combinatorics}, row $k$ groups the
segments of order $k$ by the factor applied last. The coefficients
are obtained from the same rows. The chains of order $j$ are the
paths from $0$ to $j$ with at least two
arcs, followed by $A$. They are therefore given by row $j$ with $V$
replaced by $A$ and with the block $W_{j0}$ omitted, since the path
with a single arc would give the linear term $K_1\eta_j$. 
This gives $A\bigl(\sum_{\ell=1}^{j-1}\eta_\ell u_{j-\ell}\bigr)$,
and applying $-L_1$ yields $\eta_j$.

Replacing $\phi$ by $t\phi$ multiplies the term $L_j(\phi,\ldots,\phi)$
of the IBS by $t^j$. The IBS for the scaled data $t\phi$ and the
corresponding fields are therefore
\begin{equation}
 \eta(t)=\sum_{j=1}^{\infty}t^j\eta_j,\quad
 u(t)=\sum_{k=0}^{\infty}t^ku_k .
 \label{eq:generating}
\end{equation}
We treat them as formal power series in $t$: each power of $t$
receives contributions from finitely many terms. When the IBS converges, $\eta(1)$ is its sum.

The blocks of $W$ depend only on $k-m$, so $W$ is a block Toeplitz
matrix. 
The block lower triangular Toeplitz matrices of size $N+1$
form an algebra isomorphic to $R[t]/(t^{N+1})$, the polynomials of degree at most $N$ in $t$ with coefficients in $R$, multiplied as power series with the terms of degree above $N$ discarded, where $R$ is the
algebra of bounded operators on $Z$. The matrix $W$ corresponds to
$T(t)=\sum_{\ell=1}^{N}t^\ell T_\ell$, the column $(u_0,\ldots,u_N)$
to the truncation of $u(t)$ at order $N$, and matrix multiplication to
discrete convolution. Eq.
\eqref{eq:triangular-system} thus becomes
\begin{equation*}
 u(t)=\bigl(I-T(t)\bigr)^{-1}u_0
 =u_0+V\bigl(\eta(t)u(t)\bigr)
 \quad\bmod t^{N+1} ,
\end{equation*}
which is \eqref{eq:ls-structure} with
$\eta$ replaced by the formal series $\eta(t)$. Thus $u(t)$
is the field generated by $\eta(t)$, and the expansion of
$(I-T(t))^{-1}$  is the Born series.
In
terms of formal power series, the coefficients and the fields
solve the system
\begin{equation}
 u(t)=u_0+V\bigl(\eta(t)u(t)\bigr),\quad
 \eta(t)=tL_1\phi-L_1A\bigl(\eta(t)\,(u(t)-u_0)\bigr)
 \label{eq:generating-system}
\end{equation}
order by order in $t$. The second equation is the recurrence
\eqref{eq:ibs-rec} written with the internal field. Since $u(t)-u_0$
has no constant term, the coefficient of $t^j$ on its right-hand side
involves the fields only up to order $j-1$, which makes the system
triangular. At $t=1$ the second equation is, formally, the equation
\eqref{eq:full-equation} satisfied by the sum of the IBS.

The construction uses only the factorization \eqref{eq:ls-born}, in
which the forward operators are built from the single
operator $VM_\eta$, together with $A$ and $u_0$. This factorization  turns the sum over compositions into a sum over paths with one
weight on each arc. For general multilinear operators $K_n$ there is
no such factorization, and the compositions in \eqref{eq:ibs-rec}
in general can only be evaluated separately.

Two different kinds of inverse are involved. The first is the inverse
of a map under composition. Let
\begin{equation*}
 \Phi(\eta)=\eta+\sum_{m\geq2}L_1K_m(\eta,\ldots,\eta).
\end{equation*}
The recurrence \eqref{eq:ibs-rec} states that the IBS for the data
$t\phi$ satisfies $\Phi(\eta(t))=tL_1\phi$, that is,
$\eta(t)=\Phi^{-1}(tL_1\phi)$. Since $\Phi$ is the identity plus
terms of order two and higher, its inverse exists as a formal power
series, and its coefficients can be computed one order at a time.
Expanding them gives the sum over trees of
Section~\ref{sec:combinatorics}, whose number of terms grows
exponentially.

The second is the inverse of an operator under multiplication. By
\eqref{eq:field-triangular}, the field satisfies
$(I-T(t))\,u(t)=u_0$, so that $u(t)=(I-T(t))^{-1}u_0$. Since $T(t)$
has no constant term, $I-T(t)$ is invertible as a formal power series
in $t$ whose coefficients are operators, and its inverse is the
geometric series $\sum_{n\geq0}T(t)^n$, which is the Born series of
the field. Its coefficients are computed by the triangular recursion
\eqref{eq:field-triangular}, with one application of $V$ at each
order. Theorem~\ref{thm:propagation} computes the first inverse by means of
the second. At each order, $\eta_j$ is obtained from the fields
$u_1,\ldots,u_{j-1}$, and $u_j$ is then obtained by one step of the
triangular recursion.

\begin{figure}[t]
\centering
\begin{tikzpicture}[
  vec/.style={matrix of math nodes, left delimiter=(, right delimiter=),
    nodes={minimum height=1.8em, minimum width=1.6em, anchor=center, inner sep=1pt},
    row sep=2pt, nodes in empty cells},
  mat/.style={matrix of math nodes, left delimiter=(, right delimiter=),
    nodes={minimum height=1.8em, minimum width=2.1em, anchor=center, inner sep=1pt},
    row sep=2pt, column sep=1pt, nodes in empty cells},
  src/.style={circle, draw, fill=white, inner sep=0pt, minimum size=5pt},
  prop/.style={circle, draw, fill=black, inner sep=0pt, minimum size=5pt},
  arc/.style={-{Stealth[length=3pt]}, shorten <=2pt, shorten >=2pt,
    out=180, in=180, looseness=1.1}]
  \matrix (U) [vec] {u_0\\ u_1\\ u_2\\ u_3\\ u_4\\};
  \node[right=9pt of U] (eq) {$=$};
  \matrix (B) [vec, right=9pt of eq] {u_0\\ 0\\ 0\\ 0\\ 0\\};
  \node[right=9pt of B] (plus) {$+$};
  \matrix (W) [mat, right=9pt of plus] {
    0 & & & & \\
    |[text=lenA]| T_1 & 0 & & & \\
    |[text=lenB]| T_2 & |[text=lenA]| T_1 & 0 & & \\
    |[text=lenC]| T_3 & |[text=lenB]| T_2 & |[text=lenA]| T_1 & 0 & \\
    |[text=lenD]| T_4 & |[text=lenC]| T_3 & |[text=lenB]| T_2 & |[text=lenA]| T_1 & 0 \\};
  \matrix (U2) [vec, right=22pt of W] {u_0\\ u_1\\ u_2\\ u_3\\ u_4\\};
  \node[draw, rounded corners=2pt, inner sep=0pt, fit=(W-5-1)(W-5-5)] {};
  \node[draw, rounded corners=2pt, inner sep=0pt, fit=(U-5-1)] {};
  \foreach \k in {0,...,4} {
    \pgfmathtruncatemacro{\kk}{\k+1}
    \coordinate (r\k) at ([xshift=-24pt]U-\kk-1.west);
  }
  \node[src] at (r0) {};
  \foreach \k in {1,2,3,4} \node[prop] at (r\k) {};
  \foreach \m/\k/\c in {0/1/lenA, 1/2/lenA, 2/3/lenA, 0/2/lenB, 1/3/lenB, 0/3/lenC}
    \draw[arc, \c, thin] (r\m) to (r\k);
  \foreach \m/\c in {1/lenC, 2/lenB, 3/lenA}
    \draw[arc, \c, very thick] (r\m) to (r4);
  \draw[arc, lenD, thick, dashed] (r0) to (r4);
  \node[anchor=north west, align=left, font=\small] at ([yshift=-20pt]r4) {%
    $\eta_4=-L_1A\bigl({\color{lenC}\eta_3}u_1+{\color{lenB}\eta_2}u_2
     +{\color{lenA}\eta_1}u_3\bigr)$\\[3pt]
    $u_4=V\bigl({\color{lenC}\eta_3}u_1+{\color{lenB}\eta_2}u_2
     +{\color{lenA}\eta_1}u_3+{\color{lenD}\eta_4}u_0\bigr)$\\[5pt]
    $W\;\longleftrightarrow\;T(t)=\sum_{\ell=1}^{4}t^\ell\,T_\ell$\\[3pt]
    $u=(I-W)^{-1}(u_0,0,\dots,0)^{\mathsf T}
     \;\longleftrightarrow\;u(t)=\bigl(I-T(t)\bigr)^{-1}u_0 \bmod t^5$};
\end{tikzpicture}
\caption{The triangular system \eqref{eq:triangular-system} at order
four, with $T_\ell=VM_{\eta_\ell}$. On the left, the node in row $k$
stands for $u_k$, and an arc from row $m$ to row $k$ is the block
$(k,m)$ of $W$. Its length is $\ell=k-m$, and its weight $T_\ell$
depends only on $\ell$, so that $W$ is a block Toeplitz matrix. The
paths from $u_0$ to $u_k$ are the compositions of $k$, and their sum
is the block $(k,0)$ of $(I-W)^{-1}=\sum_nW^n$. Forward substitution
computes it row by row instead: the arcs entering $u_4$ form row $4$
(boxed), which costs one application of $V$. The thick arcs form the
sum from which $\eta_4$ is computed; the dashed arc $\eta_4u_0$
enters $u_4$ but not this sum, since it would give the term
$K_1\eta_4$. The weight $T_j$ first appears in row $j$, after
$\eta_j$ has been found from the rows $0,\ldots,j-1$. The last two
lines give
the isomorphism between block lower triangular Toeplitz matrices and
truncated power series.}
\label{fig:algebra}
\end{figure}

\section{{I}nverse scattering problem}
\label{sec:scattering}

We recall the ISP introduced in Section \ref{sec:intro} in slightly different notation.
\subsection{Forward problem}
Let $B_a\subset\mathbb R^d$ be the ball of radius $a$ centered
at the origin with $d\ge 2$. For $k>0$ and an incident direction
$\hat\theta\in\mathbb S^{d-1}$, the field satisfies
\begin{equation}
 \Delta u(x,\hat\theta)+k^2\left(1+\eta(x)\right)u(x,\hat\theta)=0 \quad \text{in} \quad \mathbb R^{{d}} .
 \label{eq:helmholtz}
\end{equation}
Here the scattering potential $\eta\in L^\infty(B_a)$ is compactly supported in $B_a$.
We decompose the field into its incident and scattered parts according to
\begin{equation}
 u(x,\hat\theta)=u_0(x,\hat\theta)+u_s(x,\hat\theta),
 \quad u_0(x,\hat\theta)=e^{ik\hat\theta\cdot x}.
 \label{eq:incident-field}
\end{equation}
The scattered field obeys
\begin{equation}
\Delta u_s(x,\hat\theta)+k^2u_s(x,\hat\theta)= -k^2 \eta(x)u(x{,\hat\theta})
\end{equation}
and
satisfies the Sommerfeld radiation condition
\begin{equation}
 \lim_{r\to\infty}r^{(d-1)/2}
 \left(\frac{\partial u_s}{\partial r}-iku_s\right)=0,
 \quad r=|x|,
\end{equation}
uniformly in $\hat x=x/|x|\in\mathbb S^{d-1}$.

The field satisfies the Lippmann--Schwinger equation
\begin{equation}
 u(x,\hat\theta)=e^{ik\hat\theta\cdot x}
 +k^2\int_{B_a}G(x-y)\eta(y)u(y,\hat\theta)\,dy.
 \label{eq:scattering-integral}
\end{equation}
The outgoing Green's function $G$ is given by
\begin{equation}
 G(x)=\frac{i}{4}
 \left(\frac{k}{2\pi|x|}\right)^{(d-2)/2}
 H^{(1)}_{(d-2)/2}(k|x|) ,
 \label{eq:helmholtz-green}
\end{equation}
where $H^{(1)}_{(d-2)/2}$ is the Hankel function of the first kind.
The large-argument expansion of the Hankel function
is 
\begin{align}
 G(x-y)
 &=\frac{e^{ik|x|}}{|x|^{(d-1)/2}}
 \left[\gamma_d(k)e^{-ik\hat x\cdot y}
       +O(|x|^{-1})\right],
 \label{eq:green-far-field}\\
 \gamma_d(k)
 &=\frac{e^{i\pi(3-d)/4}k^{(d-3)/2}}
 {2(2\pi)^{(d-1)/2}}.
 \label{eq:far-field-constant}
\end{align}
{The remainder in \eqref{eq:green-far-field} is uniform in $y\in B_a$ and
$\hat x\in\mathbb S^{d-1}$.}
In particular, $\gamma_2(k)=e^{i\pi/4}/\sqrt{8\pi k}$ and
$\gamma_3(k)=1/(4\pi)$.

The scattering amplitude $\phi$ is defined by
\begin{equation}
 u_s(x,\hat\theta)=\frac{e^{ik|x|}}{|x|^{(d-1)/2}}
 \left[\phi(\hat x,\hat\theta)+O(|x|^{-1})\right],
 \quad |x|\to\infty ,
 \label{eq:amplitude-definition}
\end{equation}
where the remainder is uniform in {$\hat x\in\mathbb S^{d-1}$}. Using \eqref{eq:scattering-integral}
yields
\begin{equation}
 \phi(\hat x,\hat\theta)
 =\gamma_d(k)k^2\int_{B_a}
 e^{-ik\hat x\cdot y}\eta(y)u(y,\hat\theta)\,dy.
 \label{eq:scattering-amplitude}
\end{equation}

Inserting \eqref{eq:scattering-integral} in
\eqref{eq:scattering-amplitude} and iterating gives the Born series
\eqref{eq:forward}, with the forward operators for {$m\ge 1$},
\begin{align}
 &K_m(\eta_1,\ldots,\eta_m)(\hat x,\hat\theta)
 \nonumber\\
 &\quad=\gamma_d(k)k^{2m}
 \int_{B_a^m}e^{-ik\hat x\cdot y_1+ ik\hat\theta\cdot y_m}
\prod_{j=1}^{m-1}G(y_j-y_{j+1})
 \prod_{j=1}^{m}\eta_j(y_j)
 \,dy_1\cdots dy_m . 
 \label{eq:scattering-born}
\end{align}
The product of Green's functions is defined to be one when $m=1$. 
We take
\begin{equation}
 X=L^\infty(B_a;\mathbb C),\quad
 Y=C(\mathbb S^{d-1}\times\mathbb S^{d-1};\mathbb C),  \quad Z=L^\infty(B_a\times\mathbb S^{d-1};\mathbb C) ,
 \label{eq:scattering-spaces}
\end{equation}
equipped with the supremum norms. 
Here  $\|\eta u\|_Z\leq\|\eta\|_X\|u\|_Z$, $\|u_0\|_Z=1$, $\|V\|=\mu$ and $\|A\|\,\|u_0\|_Z=\nu$, in agreement with Proposition~\ref{prop:scattering}.

\begin{proposition}\label{prop:scattering}
The operators \eqref{eq:scattering-born} satisfy
\eqref{eq:born-bound} with
\begin{equation}
 \mu=k^2\sup_{x\in B_a}\int_{B_a}|G(x-y)|\,dy,
 \quad
 \nu=|\gamma_d(k)|k^2|B_a|.
 \label{eq:scattering-constants}
\end{equation}
For every $d\geq2$, the first constant is given explicitly by
\begin{equation}
 \mu=\frac{\pi}{2^{d/2}\Gamma(d/2)}
 \int_0^{ka}t^{d/2}
 \left|H^{(1)}_{(d-2)/2}(t)\right|\,dt.
 \label{eq:scattering-mu}
\end{equation}
If $\mu\|\eta\|_{L^\infty}<1$, the Born series converges 
in $Y$ to the scattering amplitude \eqref{eq:scattering-amplitude}.
\end{proposition}

\begin{proof}
The singularity of $G$ at the origin is logarithmic for $d=2$
and of order $|x|^{2-d}$ for $d\geq3$, and thus $\mu$ 
is finite. Integrating the 
absolute values of the interior kernels of \eqref{eq:scattering-born} successively, gives
\begin{align}
 \|K_m(\eta_1,\ldots,\eta_m)\|_Y
 &\leq |\gamma_d(k)|k^{2m}|B_a|
 \left(\frac{\mu}{k^2}\right)^{m-1}
 \prod_{j=1}^{m}\|\eta_j\|_{L^\infty}
 \nonumber\\
 &=\nu\mu^{m-1}\prod_{j=1}^{m}\|\eta_j\|_{L^\infty}.
 \label{eq:scattering-operator-bound}
\end{align}
For $m=1$ we have $\|K_1\|=\nu$.

The integral operator in
\eqref{eq:scattering-integral}, restricted to $B_a$, has norm at
most $\mu\|\eta\|_{L^\infty}$. When this quantity is less than
one, the Born series defines the outgoing solution and
converges uniformly with respect to the incident direction.
\end{proof}

For $d=2$, the constants are
\begin{equation}
 \mu=\frac{\pi}{2}\int_0^{ka}t|H_0^{(1)}(t)|\,dt,
 \quad
 \nu=\frac{\pi k^2a^2}{\sqrt{8\pi k}} ,
 \label{eq:scattering-2d}
\end{equation}
and for $d=3$, 
\begin{equation}
 \mu=\frac{k^2a^2}{2},\quad
 \nu=\frac{k^2a^3}{3}.
 \label{eq:scattering-3d}
\end{equation}

{The formula \eqref{eq:scattering-mu} for $\mu$ uses the fact that
$|G|$ is radial and decreasing, so that the supremum is attained
at the center of $B_a$.} 

Collecting the above results together, we see that the forward problem corresponds to the setting of \eqref{eq:ls-structure} and that Proposition~\ref{prop:scattering} applies. Here, 
\begin{equation}
 u=u_0+V(\eta u), \quad \phi=A(\eta u) ,
\end{equation}
where
\begin{align}
 (Vf)(x,\hat\theta)&=k^2\int_{B_a}G(x-y)f(y,\hat\theta)\,dy,
 \nonumber\\
 (Af)(\hat x,\hat\theta)&=\gamma_d(k)k^2\int_{B_a}
 e^{-ik\hat x\cdot y}f(y,\hat\theta)\,dy .
 \label{eq:scattering-VA}
\end{align}

\subsection{The inverse problem}
The inverse problem is to determine $\eta$ from the scattering
amplitude $\phi(\hat x,\hat\theta)$ for all
$\hat x,\hat\theta\in\mathbb S^{d-1}$ at a fixed wavenumber
$k$. We see that Theorem~\ref{thm:propagation}
applies with the operators $V$ and $A$ defined by \eqref{eq:scattering-VA}.
To determine $\eta_1$, we note that the forward operator $K_1$ is given by
\begin{equation}
 (K_1\eta)(\hat x,\hat\theta)
 =\gamma_d(k)k^2\widehat\eta\bigl(k(\hat x-\hat\theta)\bigr),
 \quad
 \widehat\eta(\xi)=\int_{B_a}e^{-i\xi\cdot y}\eta(y)\,dy.
 \label{eq:scattering-linear}
\end{equation}
We observe that $K_1$ is a compact operator and since $X$ is infinite dimensional, no bounded operator
$L_1:Y\to X$ can satisfy $L_1K_1=I$ on all of $X$. We therefore
choose a bounded regularized inverse for $L_1$ and construct the inverse operators accordingly.

\subsection{An explicit regularized inverse}
\label{sec:explicit-inverse}
We now construct the $L_1$ operator explicitly.
{By \eqref{eq:scattering-linear},} $K_1\eta$ depends on the directions only through
$\xi=k(\hat x-\hat\theta)$, which belongs to the closed ball
$\overline B_{2k}$. We show that, when the data are
measured in a suitably weighted $L^2$ norm, the singular value
decomposition of $K_1$ is given in terms of the generalized prolate spheroidal
functions \cite{Slepian1964}. Keeping the first $N$ terms
of this decomposition gives a regularized inverse $L_1$ for which
$L_1K_1$ is an orthogonal projection, and for which the constant
$\nu\|L_1\|$ of Theorems~\ref{thm:ibs} and \ref{thm:ibs-error} is
bounded explicitly. 

We first determine how the map $(\hat x,\hat\theta)\mapsto
k(\hat x-\hat\theta)$ transforms the surface measure on the sphere.

\begin{lemma}\label{lem:measurement-map}
For every nonnegative  function $g$ on $B_{2k}$,
\begin{equation}
 \int_{\mathbb S^{d-1}}\int_{\mathbb S^{d-1}}
 g\bigl(k(\hat x-\hat\theta)\bigr)\,d\sigma(\hat x)\,d\sigma(\hat\theta)
 =\int_{B_{2k}}g(\xi)\,\rho(|\xi|)\,d\xi,
 \label{eq:measurement-map}
\end{equation}
where
\begin{equation}
 \rho(s)=\frac{|\mathbb S^{d-2}|}{k^{d-1}s}
 \Bigl(1-\frac{s^2}{4k^2}\Bigr)^{(d-3)/2},
 \quad 0<s<2k,
 \label{eq:rho}
\end{equation}
and $|\mathbb S^{0}|=2$. In particular, $\rho(s)=4/(s\sqrt{4k^2-s^2})$
for $d=2$ and $\rho(s)=2\pi/(k^2s)$ for $d=3$.
\end{lemma}

\begin{proof}
Both sides of \eqref{eq:measurement-map} are invariant under rotations. 
Therefore it suffices to take $g=g(|\xi|)$. For fixed $\hat\theta$,
let $\omega$ be the angle between $\hat x$ and $\hat\theta$. Then
$k|\hat x-\hat\theta|=2k\sin(\omega/2)$, and
\begin{equation*}
 \int_{\mathbb S^{d-1}}g\bigl(k|\hat x-\hat\theta|\bigr)\,
 d\sigma(\hat x)
 =|\mathbb S^{d-2}|\int_0^\pi g\bigl(2k\sin(\omega/2)\bigr)
 \sin^{d-2}\omega\,d\omega .
\end{equation*}
The substitution $s=2k\sin(\omega/2)$ gives
$\sin^{d-2}\omega\,d\omega=k^{1-d}s^{d-2}(1-s^2/4k^2)^{(d-3)/2}\,ds$.
Integrating over $\hat\theta$, and writing the right-hand side of
\eqref{eq:measurement-map} in polar coordinates, we find that both
sides equal
$$|\mathbb S^{d-1}||\mathbb S^{d-2}|k^{1-d}\int_0^{2k}g(s)s^{d-2}
(1-s^2/4k^2)^{(d-3)/2}\,ds .$$
\end{proof}

We measure the data in the weighted norm
\begin{equation}
 \|\phi\|_\rho^2=\int_{\mathbb S^{d-1}}\int_{\mathbb S^{d-1}}
 |\phi(\hat x,\hat\theta)|^2\,w(\hat x,\hat\theta)\,
 d\sigma(\hat x)\,d\sigma(\hat\theta),
 \quad
 w(\hat x,\hat\theta)=\frac{1}{\rho(k|\hat x-\hat\theta|)},
 \label{eq:Yrho}
\end{equation}
and denote by $Y_\rho$ the corresponding Hilbert space, with inner
product $\langle\cdot,\cdot\rangle_\rho$. The weight vanishes in the
forward direction $\hat x=\hat\theta$. By \eqref{eq:measurement-map}
with ${g}=1/\rho$, the integral of $w$ is $|B_{2k}|$. Hence
$\|\phi\|_\rho\leq|B_{2k}|^{1/2}\|\phi\|_\infty$ for
$\phi\in C(\mathbb S^{d-1}\times\mathbb S^{d-1})$, and by
Proposition~\ref{prop:scattering} the bound \eqref{eq:born-bound}
holds with $X=L^\infty(B_a)$, $Y=Y_\rho$, $\mu$ as in
\eqref{eq:scattering-constants} and
\begin{equation}
 \nu_\rho=|B_{2k}|^{1/2}\,|\gamma_d(k)|k^2|B_a| .
 \label{eq:nu-rho}
\end{equation}
We use these spaces and constants for the rest of this section and in
Section~\ref{sec:ibs-resolution}.

{We now factor $K_1$.} Let $T:L^2(B_a)\to L^2(B_{2k})$ be the restriction
$Tf=\widehat f|_{B_{2k}}$ of the Fourier transform, and let
$U:L^2(B_{2k})\to Y_\rho$ be defined by
$(Ug)(\hat x,\hat\theta)=g(k(\hat x-\hat\theta))$. By
\eqref{eq:measurement-map}, $\|Ug\|_\rho=\|g\|_{L^2(B_{2k})}$. Thus $U$
is an isometry, and by \eqref{eq:scattering-linear}, $K_1=\gamma_d(k)k^2\,UT$.
Since $$(T^*g)(x)=\int_{B_{2k}}e^{i\xi\cdot x}g(\xi)\,d\xi , \quad x\in B_a , $$  
we obtain
\begin{equation}
 K_1^*K_1=(2\pi)^d|\gamma_d(k)|^2k^4\,\mathcal Q,
 \quad
 (\mathcal Qf)(x)=\int_{B_a}q(x-y)f(y)\,dy .
 \label{eq:Q}
\end{equation}
Here
\begin{equation}
 q(z)=\frac{1}{(2\pi)^d}\int_{B_{2k}}e^{i\xi\cdot z}\,d\xi
 =\Bigl(\frac{k}{\pi|z|}\Bigr)^{d/2}J_{d/2}(2k|z|).
 \label{eq:q}
\end{equation}
The function $q$ is real and radial, its Fourier transform is the
indicator function of $B_{2k}$, and its integral over $\mathbb R^d$ is
$1$. By Plancherel's theorem,
$\langle\mathcal Qf,f\rangle=(2\pi)^{-d}\int_{B_{2k}}|\widehat
f(\xi)|^2\,d\xi$, which lies strictly between $0$ and $\|f\|^2$ for
$f\neq0$, since $\widehat f$ is an entire function. The operator
$\mathcal Q$ is the space- and band-limiting operator \cite{Slepian1964}, with bandwidth parameter $c=2ka$. We use
the following facts. 
\begin{enumerate}
\item[(i)] $\mathcal Q$ is compact and self-adjoint, and thus $L^2(B_a)$ has
an orthonormal basis of eigenfunctions $\psi_n$,
$\mathcal Q\psi_n=\lambda_n\psi_n$, with
$1>\lambda_1\geq\lambda_2\geq\cdots>0$ and $\lambda_n\to0$. These are
the generalized prolate spheroidal functions. Since $\mathcal Q$
commutes with rotations, they can be chosen of the form
$\psi(x)=R(|x|)Y(\hat x)$, where $Y$ is a spherical harmonic of
degree $\ell$ and $R$ is real. The radial
factor then satisfies
\begin{equation}
 \lambda R(r)=\int_0^a k_\ell(r,r')R(r')\,r'^{\,d-1}\,dr',
 \label{eq:radial-prolate}
\end{equation}
where
\begin{equation*}
 k_\ell(r,r')=(rr')^{1-d/2}\int_0^{2k}
 J_{\ell+d/2-1}(tr)\,J_{\ell+d/2-1}(tr')\,t\,dt,
\end{equation*}
and the eigenvalue is the same for all spherical harmonics of degree
$\ell$.
\item[(ii)] Since $q$ is continuous and $\mathcal Q$ is positive,
the spectral theorem gives
$q(x-y)=\sum_n\lambda_n\psi_n(x)\overline{\psi_n(y)}$, uniformly for
$x,y\in\overline B_a$. In particular,
\begin{equation}
 \sum_n\lambda_n|\psi_n(x)|^2=q(0)=\frac{|B_{2k}|}{(2\pi)^d},
 \quad x\in\overline B_a,
 \quad
 \sum_n\lambda_n=N_c:=\frac{|B_a||B_{2k}|}{(2\pi)^d}.
 \label{eq:mercer}
\end{equation}
The number $N_c$ equals $(ka)^2$ for $d=2$ and $16(ka)^3/(9\pi)$ for
$d=3$.
\item[(iii)] The functions $\psi_n$ of (i) are eigenfunctions of the
Fourier transform restricted to the ball \cite{Slepian1964}:
\begin{equation}
 \widehat{\psi}_n(\xi)=a^d\mu_n\,\psi_n\Bigl(\frac{a\xi}{2k}\Bigr),
 \quad |\xi|\leq2k,
 \quad
 |\mu_n|^2=\Bigl(\frac{2\pi}{c}\Bigr)^d\lambda_n .
 \label{eq:prolate-fourier}
\end{equation}
The second relation follows from the first, since
$\|T\psi_n\|^2=\langle T^*T\psi_n,\psi_n\rangle=(2\pi)^d\lambda_n$.
\end{enumerate}

By \eqref{eq:Q}, the singular values of $K_1:L^2(B_a)\to Y_\rho$ are
\begin{equation}
 \sigma_n=(2\pi)^{d/2}|\gamma_d(k)|k^2\lambda_n^{1/2},
 \label{eq:K1-singular}
\end{equation}
with right singular functions $\psi_n$ and left singular functions
$\varphi_n=K_1\psi_n/\sigma_n$. By \eqref{eq:scattering-linear} and
\eqref{eq:prolate-fourier},
$\varphi_n(\hat x,\hat\theta)=\gamma_d(k)k^2a^d\mu_n \sigma_n^{-1}\,
\psi_n\bigl(a(\hat x-\hat\theta)/2\bigr)$.

We now keep the first $N$ terms of the singular value decomposition.
We choose $N$ with $\lambda_N>\lambda_{N+1}$, so that
$V_N=\operatorname{span}\{\psi_1,\ldots,\psi_N\}$ is a sum of
eigenspaces of $\mathcal Q$. In particular, $V_N$ is invariant under
rotations. We denote by $P_N$ the orthogonal projection of $L^2(B_a)$
onto $V_N$, and define
\begin{align}
 L_1\phi&=\sum_{n=1}^N\frac{\langle\phi,\varphi_n\rangle_\rho}{\sigma_n}\,\psi_n
 \nonumber\\
 &=\frac{1}{\gamma_d(k)k^2(2k)^d}\sum_{n=1}^N\frac{\psi_n}{\mu_n}
 \int_{\mathbb S^{d-1}}\int_{\mathbb S^{d-1}}
 \phi(\hat x,\hat\theta)\,
 \overline{\psi_n\bigl(\tfrac a2(\hat x-\hat\theta)\bigr)}\,
 w(\hat x,\hat\theta)\,d\sigma(\hat x)\,d\sigma(\hat\theta).
 \label{eq:prolate-L1}
\end{align}
The second form follows from the first by the formula for $\varphi_n$, since
$\sigma_n^2=c^d|\gamma_d(k)|^2k^4|\mu_n|^2$ by \eqref{eq:K1-singular} and
\eqref{eq:prolate-fourier}.

\begin{proposition}\label{prop:prolate-L1}
The operator $L_1$ defined by \eqref{eq:prolate-L1} has the following
properties.
\begin{enumerate}
\item[(a)] $L_1K_1=P_N$ and $L_1K_1L_1=L_1$.
\item[(b)] $\|L_1\|_{Y_\rho\to L^2(B_a)}
=\bigl((2\pi)^{d/2}|\gamma_d(k)|k^2\lambda_N^{1/2}\bigr)^{-1}$.
\item[(c)] $\|L_1\|_{Y_\rho\to L^\infty(B_a)}
=\sup_{x\in B_a}\Bigl(\sum_{n=1}^N\sigma_n^{-2}|\psi_n(x)|^2\Bigr)^{1/2}
\leq\dfrac{|B_{2k}|^{1/2}}{(2\pi)^d|\gamma_d(k)|k^2\lambda_N}$.
\item[(d)] $\nu_\rho\|L_1\|_{Y_\rho\to L^\infty(B_a)}\leq N_c/\lambda_N$.
\end{enumerate}
\end{proposition}

\begin{proof}
(a) Since $\langle K_1\psi_m,\varphi_n\rangle_\rho={\sigma_m}\langle
v_m,\varphi_n\rangle_\rho={\sigma_m}\delta_{mn}$, we have $L_1K_1\psi_m=\psi_m$ for
$m\leq N$ and $L_1K_1\psi_m=0$ otherwise. Thus $L_1K_1=P_N$, and
$L_1K_1L_1=P_NL_1=L_1$.

(b) This follows from the orthonormality of the $\varphi_n$ and the
$\psi_n$, since $\sigma_n$ is smallest when $n=N$.

(c) For $x\in B_a$,
$(L_1\phi)(x)=\langle\phi,\chi_x\rangle_\rho$ with
$\chi_x=\sum_{n=1}^N\sigma_n^{-1}\overline{\psi_n(x)}\,\varphi_n$. Since the
$\varphi_n$ are orthonormal, $\|\chi_x\|_\rho^2=\sum_{n=1}^N
\sigma_n^{-2}|\psi_n(x)|^2$, and the $\psi_n$ are continuous; this gives
the formula for the norm. For $n\leq N$, \eqref{eq:K1-singular} gives
$\sigma_n^{-2}=\lambda_n\bigl((2\pi)^d|\gamma_d(k)|^2k^4\lambda_n^2\bigr)^{-1}
\leq\lambda_n\bigl((2\pi)^d|\gamma_d(k)|^2k^4\lambda_N^2\bigr)^{-1}$, and
$\sum_{n=1}^N\lambda_n|\psi_n(x)|^2\leq(2\pi)^{-d}|B_{2k}|$ by
\eqref{eq:mercer}. This gives the bound.

(d) Multiply the bound in (c) by \eqref{eq:nu-rho}.
\end{proof}

With this choice of $L_1$, the quantities in
Theorems~\ref{thm:ibs} and \ref{thm:ibs-error} are explicit. Since
the right-hand side of \eqref{eq:majorant-radius} decreases as
$\nu\|L_1\|$ increases, part (d) shows that the IBS converges if
\begin{equation}
 \|L_1\phi\|_{L^\infty} <\frac{1}{\mu}
 \left(\sqrt{1+\frac{N_c}{\lambda_N}}-\sqrt{\frac{N_c}{\lambda_N}}\right)^2 .
 \label{eq:prolate-radius}
\end{equation}
By part (a), the regularization error in \eqref{eq:ibs-error} is
$(I-L_1K_1)\eta=\eta-P_N\eta$, the part of $\eta$ that does not lie in
$V_N$. In particular, if $\eta\in V_N$, then $L_1K_1\eta=\eta$, and
the error of the IBS is the truncation error alone.

\subsection{Resolution of reconstructed images}
\label{sec:ibs-resolution}

We now consider the resolution of images reconstructed using the IBS.
If $L_1$ is approximated by its first $N$ terms, we show
that the IBS reconstructs the projection $P_N\eta$ of $\eta$ onto the
first $N$ prolate spheroidal functions, up to an error proportional
to the part of $\eta$ that does not lie in $V_N$. The resolution of
the IBS is therefore that of $P_N$, which we now describe. Throughout
this section, $X=L^\infty(B_a)$, $Y=Y_\rho$, $\nu=\nu_\rho$, and $L_1$
is given by \eqref{eq:prolate-L1}.

\begin{proposition}
\label{prop:ibs-resolution}
\begin{enumerate}
\item[(a)] Every term $L_j(\phi,\ldots,\phi)$ of the IBS lies in
$V_N$.
\item[(b)] Under the hypotheses of Theorem~\ref{thm:ibs-error}, the
sum $\widetilde\eta$ of the IBS lies in $V_N$ and satisfies
\begin{equation}
 \widetilde\eta=P_N\eta+\sum_{m=2}^\infty
 L_1\bigl[K_m(\eta,\ldots,\eta)
 -K_m(\widetilde\eta,\ldots,\widetilde\eta)\bigr]
 \label{eq:ibs-leakage}
\end{equation}
and
\begin{equation}
 \|\widetilde\eta-P_N\eta\|_X\leq\kappa\,C\,\|\eta-P_N\eta\|_X ,
 \label{eq:ibs-resolution}
\end{equation}
where $C$ is the prefactor of the first term in \eqref{eq:ibs-error}
and
\begin{equation*}
 \kappa=\nu\|L_1\|\left[\frac{1}
 {(1-\mu\|\eta\|_X)\bigl(1-\mu\tau(\|L_1\phi\|_X)\bigr)}-1\right]
 \leq1-\frac1C .
\end{equation*}
Moreover,
\begin{equation}
 \|\eta-\widetilde\eta\|_{L^2(B_a)}^2
 =\|\eta-P_N\eta\|_{L^2(B_a)}^2+\|P_N\eta-\widetilde\eta\|_{L^2(B_a)}^2 .
 \label{eq:ibs-pythagoras}
\end{equation}
\end{enumerate}
\end{proposition}

\begin{proof}
(a) By \eqref{eq:ibs-rec}, every $L_j$ has $L_1$ as its outermost
factor, and the range of $L_1$ is $V_N$.

(b) The partial sums of the IBS lie in $V_N$ by (a), and $V_N$ is
closed since it is finite-dimensional, so $\widetilde\eta\in V_N$. By
Proposition~\ref{prop:prolate-L1}(a), $L_1K_1=P_N$, thus the error
identity \eqref{eq:ibs-error-identity} becomes
\eqref{eq:ibs-leakage}. By \eqref{eq:two-norm-bound} with $u=\eta$ and
$v=\widetilde\eta$, and the bound
$\|\widetilde\eta\|_X\leq\tau(\|L_1\phi\|_X)$ of
\eqref{eq:ibs-uniform-sum-bound}, the sum in \eqref{eq:ibs-leakage}
has norm at most $\kappa\|\eta-\widetilde\eta\|_X$, and
\eqref{eq:ibs-limit-error} gives
$\|\eta-\widetilde\eta\|_X\leq C\|\eta-P_N\eta\|_X$. Since
$\mu\tau(\|L_1\phi\|_X)<R$, $\kappa$ is at most the {middle expression in}
\eqref{eq:ibs-uniform-absorption}, which equals $1-1/C$. Finally,
\eqref{eq:ibs-pythagoras} holds because $\eta-P_N\eta$ is orthogonal
to $V_N$ and $P_N\eta-\widetilde\eta$ lies in $V_N$.
\end{proof}

To characterize the point-spread function of the reconstruction, we note that the projection $P_N$ acts by $(P_N\eta)(x)=\int_{B_a}P_N(x,y)\eta(y)\,dy$, with kernel
$P_N(x,y)=\sum_{n=1}^N\psi_n(x)\overline{\psi_n(y)}$. 
The kernel $P_N(x,y)$ is the point-spread function
of the IBS. To write the
kernel explicitly, we use the form of the $\psi_n$ given above. For
each degree $\ell\geq0$, we denote the eigenvalues of the radial
equation \eqref{eq:radial-prolate} by
$\lambda_{\ell1}\geq\lambda_{\ell2}\geq\cdots$ and the corresponding
real eigenfunctions by $R_{\ell1},R_{\ell2},\ldots$, normalized by
$\int_0^aR_{\ell p}(r)^2\,r^{d-1}\,dr=1$. We also let
$Y_{\ell1},Y_{\ell2},\ldots$ be an orthonormal basis of the spherical
harmonics of degree $\ell$. The prolate spheroidal functions are then
the products $R_{\ell p}(|x|)Y_{\ell m}(\hat x)$, and the eigenvalue
of each product is $\lambda_{\ell p}$, independent of $m$. Since $V_N$
is a sum of eigenspaces, $\psi_1,\ldots,\psi_N$ are the products with
$\lambda_{\ell p}\geq\lambda_N$, for all $m$. Hence
\begin{equation}
 P_N(x,y)=\sum_{\lambda_{\ell p}\geq\lambda_N}
 R_{\ell p}(|x|)\,R_{\ell p}(|y|)
 \sum_mY_{\ell m}(\hat x)\overline{Y_{\ell m}(\widehat y)} .
 \label{eq:psf}
\end{equation}
By the addition theorem for spherical harmonics, the inner sum depends
only on the angle $\vartheta$ between $\hat x$ and $\widehat y$.
In two dimensions it equals $1/(2\pi)$ for $\ell=0$ and
$(\cos\ell\vartheta)/\pi$ for $\ell\geq1$. In three dimensions it
equals $(2\ell+1)\mathrm P_\ell(\cos\vartheta)/(4\pi)$, where
$\mathrm P_\ell$ is the Legendre polynomial of degree $\ell$.

 By Proposition~\ref{prop:ibs-resolution},
the resolution of the IBS is set by the number $N$ of terms retained in
$L_1$. Keeping more terms enlarges $V_N$, but by
Proposition~\ref{prop:prolate-L1} it also increases $\|L_1\|$, which
amplifies errors in the data and shrinks the region of convergence
\eqref{eq:prolate-radius}. The {contribution} of a term is set by its corresponding eigenvalue. By \eqref{eq:K1-singular}, the term $n$ has strength
$\sigma_n\propto\lambda_n^{1/2}$, and $\|L_1\|_{Y_\rho\to L^2(B_a)}\propto
\lambda_N^{-1/2}$. To choose $N$, we therefore need to know how the
eigenvalues are distributed.

By \eqref{eq:mercer}, the eigenvalues lie between $0$ and $1$ and sum
to $N_c$. The next lemma shows that most  are close to $0$ or
to $1$, and that about $N_c$ of them are close to $1$. The relevant quantity
is
\begin{equation*}
 N_c-\|\mathcal Q\|_{HS}^2=\sum_n\lambda_n(1-\lambda_n),
 \quad
 \|\mathcal Q\|_{HS}^2=\sum_n\lambda_n^2
 =\int_{B_a}\int_{B_a}q(x-y)^2\,dx\,dy ,
\end{equation*}
where $\|\mathcal Q\|_{HS}$ is the Hilbert--Schmidt norm. Each term
of the sum is small unless $\lambda_n$ is different from $0$ and $1$.

\begin{lemma}\label{lem:counting}
Let $N_{1/2}$ be the number of $n$ with $\lambda_n\geq\tfrac12$. Then
\begin{equation}
 \bigl|N_{1/2}-N_c\bigr|\leq2\bigl(N_c-\|\mathcal Q\|_{HS}^2\bigr),
 \label{eq:counting}
\end{equation}
and for $0<\varepsilon<\tfrac12$, the number of $n$ with
$\varepsilon\leq\lambda_n\leq1-\varepsilon$ is at most
$(N_c-\|\mathcal Q\|_{HS}^2)/(\varepsilon(1-\varepsilon))$.
\end{lemma}

\begin{proof}
If $\lambda_n\geq\tfrac12$, then $1-\lambda_n\leq2\lambda_n(1-\lambda_n)$,
and if $\lambda_n<\tfrac12$, then $\lambda_n\leq2\lambda_n(1-\lambda_n)$.
Since
\begin{equation*}
 N_{1/2}-N_c=\sum_{\lambda_n\geq1/2}(1-\lambda_n)
 -\sum_{\lambda_n<1/2}\lambda_n ,
\end{equation*}
this gives \eqref{eq:counting}. The second statement follows since
$\lambda_n(1-\lambda_n)\geq\varepsilon(1-\varepsilon)$ when
$\varepsilon\leq\lambda_n\leq1-\varepsilon$.
\end{proof}

\begin{figure}[htbp]
\centering
\includegraphics[width=\textwidth]{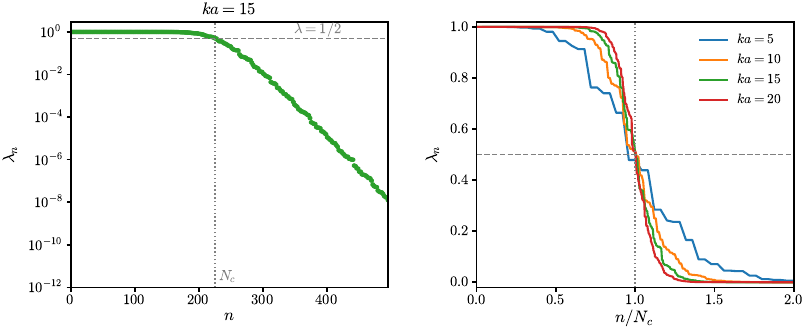}
\caption{Eigenvalues $\lambda_n$ of $\mathcal Q$ for the disk $B_a$ in
two dimensions, computed from the radial equation
\eqref{eq:radial-prolate}. Left: $ka=15$, for which $N_c=225$,
$N_{1/2}=224$ and $N_c-\|\mathcal Q\|_{HS}^2=16.5$; the dotted line
marks $N_c$ and the dashed line $\lambda=\tfrac12$. Right: $\lambda_n$
against $n/N_c$ for $ka=5$, $10$, $15$ and $20$. The transition from
$1$ to $0$ becomes sharper as $ka$ increases.}
\label{fig:prolate-eigenvalues}
\end{figure}

The bounds of Lemma~\ref{lem:counting} are useful when
$N_c-\|\mathcal Q\|_{HS}^2$ is small compared with $N_c$. This is the case for large $ka$: for each fixed $\gamma\in(0,1)$, the number of eigenvalues greater than $\gamma$ is $N_c+o(N_c)$ as $ka\to\infty$ \cite{Slepian1964}, or equivalently,
$N_c-\|\mathcal Q\|_{HS}^2=o(N_c)$. Figure~\ref{fig:prolate-eigenvalues}
shows the eigenvalues for a disk in two dimensions.
The distribution of the eigenvalues suggests keeping the terms with
$\lambda_n\geq\tfrac12$, that is, $N=N_{1/2}\approx N_c$. Keeping fewer
terms loses resolution but does not improve stability. For $N\leq
N_{1/2}$ we have $\tfrac12\leq\lambda_N<1$. Thus by
Proposition~\ref{prop:prolate-L1}(b), $\|L_1\|_{Y_\rho\to L^2(B_a)}$
changes by less than a factor of $\sqrt2$. Keeping more terms gains
little resolution at a large cost. If the smallest retained eigenvalue
is $\varepsilon<\tfrac12$, then by Lemma~\ref{lem:counting} at most
$(N_c-\|\mathcal Q\|_{HS}^2)/(\varepsilon(1-\varepsilon))$ terms are
added, while by Proposition~\ref{prop:prolate-L1}
$\|L_1\|_{Y_\rho\to L^2(B_a)}$ grows like $\varepsilon^{-1/2}$ and the
right-hand side of \eqref{eq:prolate-radius}, which is approximately
$\varepsilon/(4\mu N_c)$ for small $\varepsilon$, decreases in
proportion to $\varepsilon$.
With this choice, the
projection $P_N$ is close to $\mathcal Q$.  

\begin{lemma}\label{lem:PN-Q}
If $N=N_{1/2}$, then
\begin{equation}
 \|P_N-\mathcal Q\|_{HS}^2\leq N_c-\|\mathcal Q\|_{HS}^2 .
 \label{eq:PN-Q}
\end{equation}
\end{lemma}

\begin{proof}
Since $P_N$ and $\mathcal Q$ have the same eigenfunctions,
$\|P_N-\mathcal Q\|_{HS}^2=\sum_{n\leq N}(1-\lambda_n)^2
+\sum_{n>N}\lambda_n^2$. Each term is at most
$\lambda_n(1-\lambda_n)$, as in the proof of
Lemma~\ref{lem:counting}.
\end{proof}

\begin{figure}[htbp]
\centering
\includegraphics[width=\textwidth]{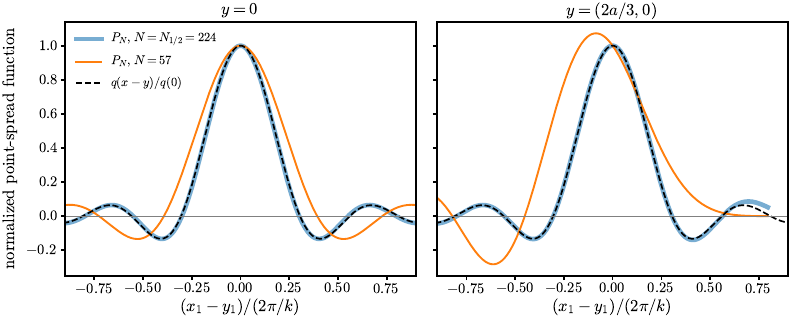}
\caption{The point-spread function $P_N(x,y)$, divided by $P_N(y,y)$,
along the line through $y$ parallel to the $x_1$-axis, for $ka=15$ in
two dimensions. Left: $y$ at the center of $B_a$. Right:
$y=(2a/3,0)$. With $N=N_{1/2}=224$ terms (thick line), $P_N$ agrees
with $q(x-y)/q(0)$ (dashed). With $N=57\approx N_c/4$ terms, the peak
is wider, and away from the center it is also shifted and
asymmetric.}
\label{fig:prolate-psf}
\end{figure}

The operator $\mathcal Q$ has a clear meaning, namely it removes from $\eta$ the spatial frequencies above $2k$. By Lemma~\ref{lem:PN-Q}, the
point-spread function $P_N(x,y)$ is close to $q(x-y)$ for large $ka$,
and by Proposition~\ref{prop:ibs-resolution} the IBS reconstructs
$\eta$ with the resolution of $q$. Since
\begin{equation*}
 \frac{q(z)}{q(0)}=\Gamma\Bigl(\frac d2+1\Bigr)
 \Bigl(\frac u2\Bigr)^{-d/2}J_{d/2}(u),
 \quad u=2k|z|,
\end{equation*}
the resolution is related to the wavelength $2\pi/k$. For example with
$d=2$, $q(z)/q(0)=2J_1(u)/u$, which falls to one half at $u=2.215$ and
vanishes first at $u=3.832$, that is, at $|z|=0.176$ and $0.305$
wavelengths. For $d=3$, $q(z)/q(0)=3(\sin u-u\cos u)/u^3$, which falls
to one half at $u=2.498$ and vanishes first at $u=4.493$, that is, at
$|z|=0.199$ and $0.358$ wavelengths. Figure~\ref{fig:prolate-psf}
illustrates this for $ka=15$.

We summarize the above as follows. When $L_1$ retains the first $N_{1/2}\approx N_c$ terms with
$\lambda_n\geq\tfrac12$, the IBS reconstructs $\eta$ with a point-spread function close
to $q(x-y)$. This is the resolution of the Born approximation. 

\section{Numerical algorithms}
\label{sec:algorithms}

In this section we present the details of the numerical algorithms,
including both the forward and the inverse solvers. 

\subsection{Forward solver}
\label{sec:forward-solver}
Following standard procedures \cite{vandenBergEtAl1999}, we
introduce the auxiliary field
\[
 \sigma(x,\hat\theta)=k^2\eta(x)u(x,\hat\theta).
\]
By \eqref{eq:scattering-integral}, the scattered field can then be
represented as the convolution
\begin{equation}
 u_s(x,\hat\theta)=\int_{B_a}G(x-y)\sigma(y,\hat\theta)\,dy.
 \label{eq:contrast-source}
\end{equation}
Since $\eta$ is supported in $B_a$, $\sigma$ has the same
support. Substituting \eqref{eq:contrast-source} into the definition
of $\sigma$ yields the integral equation
\begin{equation}
 \sigma(x,\hat\theta)-k^2\eta(x)\int_{B_a}G(x-y)\sigma(y,\hat\theta)\,dy
 =k^2\eta(x)e^{ik\hat\theta\cdot x}.
 \label{eq:ls-ball}
\end{equation}
Once $\sigma$ is obtained, the scattered field is evaluated using
\eqref{eq:contrast-source}, and by \eqref{eq:scattering-amplitude}
the scattering amplitude is
\begin{equation}
\phi(\hat x,\hat\theta)=\gamma_2(k)\int_{B_a}
e^{-ik\hat x\cdot y}\sigma(y,\hat\theta)\,dy .
\end{equation}

Since $\eta$ is compactly supported, we restrict computations to the
box $\Omega=[-P/2,P/2)^2$ containing $B_a$ and discretize it by a
uniform Cartesian grid of $n\times n$ points with spacing $h=P/n$.
Let $\{x_p\}$ be the grid points, $\mathcal I_a=\{p:|x_p|\leq a\}$
index the points in $B_a$, and define $\sigma_p=\sigma(x_p,\hat\theta)$
and $\eta_p=\eta(x_p)$. Since $\sigma_p=0$ outside $B_a$,
discretization of \eqref{eq:ls-ball} leads to the linear system
\begin{equation}
 \sigma_p-k^2\eta_p\sum_{q\in\mathcal I_a}g_{p-q}\,\sigma_q
 =k^2\eta_p\,e^{ik\hat\theta\cdot x_p},
 \quad p\in\mathcal I_a,
 \label{eq:discrete-ls}
\end{equation}
and the trapezoidal rule gives the scattering amplitude
\begin{equation}
 \phi(\hat x,\hat\theta)
 =\gamma_2(k)h^2\sum_{p\in\mathcal I_a}e^{-ik\hat x\cdot x_p}
 \sigma_p.
 \label{eq:discrete-farfield}
\end{equation}
In \eqref{eq:discrete-ls}, the weight $g_{p-q}$ plays the role of
$h^2G(x_p-x_q)$. Since $G$ is singular at the origin, the weights
are computed from the Fourier transform of the kernel truncated to a
disk of radius $R>2a$ \cite{VicoGreengardFerrando2016}. The details
are given in Appendix~\ref{app:reference}.

The discrete integral operator in \eqref{eq:discrete-ls} has a
convolution structure. The associated matrix is block circulant
with circulant blocks. Therefore, matrix--vector products can be
evaluated efficiently using FFT-based convolution. The linear system
\eqref{eq:discrete-ls} is then solved using GMRES for each incident
direction, with restart length $200$, relative residual tolerance
$10^{-12}$, and the Born approximation
$k^2\eta_pe^{ik\hat\theta\cdot x_p}$ as initial guess.

\subsection{Inverse solver}
\label{sec:inverse-solver}

\subsubsection{Efficient computation of the operators $K_m$}
Recall that the operator $K_m$ is defined by
\eqref{eq:scattering-born}. On the grid, we write
\[
 (\mathcal Gf)_p=k^2\sum_{q\in\mathcal I_a}g_{p-q}f_q,
 \quad
 (\mathcal Ff)(\hat x,\hat\theta)
 =\gamma_2(k)k^2h^2\sum_{p\in\mathcal I_a}
 e^{-ik\hat x\cdot x_p}f_p(\hat\theta)
\]
for the convolution and the far-field transform of
Section~\ref{sec:forward-solver}. {Recall} that  $u=u^{(0)}+\mathcal G(\eta u)$
and $\phi=\mathcal F(\eta u)$, where
$u^{(0)}_p(\hat\theta)=e^{ik\hat\theta\cdot x_p}$. Products of grid functions
are taken pointwise. The operator $K_m$ is evaluated from the incident
end outward, according to
\begin{equation}
 s^{(m)}=\eta_m\,u^{(0)},\quad
 s^{(r)}=\eta_r\,\mathcal Gs^{(r+1)},\quad r=m-1,\ldots,1,
 \label{eq:discrete-born}
\end{equation}
and $K_m(\eta_1,\ldots,\eta_m)=\mathcal Fs^{(1)}$. Each application of
$K_m$ therefore requires $m-1$ convolutions per incident direction.

Theorem~\ref{thm:propagation} takes the following discrete form.
Write $\eta^{(j)}=L_j(\phi,\ldots,\phi)$ and let $u^{(j)}$ be the
coefficient of degree $j$ of the field. Set
$\eta^{(1)}=L_1\phi$ and $u^{(1)}=\mathcal G(\eta^{(1)}u^{(0)})$, and
for $j=2,\ldots,N$ compute, with the sum $s^{(j)}$ formed once and
used in both updates,
\begin{align}
 s^{(j)}&=\sum_{\ell=1}^{j-1}\eta^{(\ell)}u^{(j-\ell)},
 \nonumber\\
 \eta^{(j)}&=-L_1\mathcal Fs^{(j)},
 \label{eq:discrete-propagation}\\
 u^{(j)}&=\mathcal G\bigl(s^{(j)}+\eta^{(j)}u^{(0)}\bigr).
 \nonumber
\end{align}

Computing the first $N$ coefficients requires $N-1$ convolutions and
$N-1$ far-field transforms per incident direction, $N$ applications
of $L_1$ and $(N-1)(N+2)/2$ pointwise products, whereas direct
evaluation of \eqref{eq:ibs-rec} with \eqref{eq:discrete-born}
requires $(N-2)2^{N-1}+1$ convolutions
(Proposition~\ref{prop:cost}). For comparison in Section~\ref{sec:numerics},
we also implemented direct evaluation of the IBS.

\subsubsection{Regularized linear inverse}
Replacing $\sigma_p$ in \eqref{eq:discrete-farfield} by its Born
approximation $k^2\eta_pe^{ik\hat\theta\cdot x_p}$ gives the discrete
first Born operator
\begin{equation}
 (K_1\eta)(\hat x_i,\hat\theta_l)
 =\gamma_2(k)k^2h^2\sum_{p\in\mathcal I_a}
 e^{ik(\hat\theta_l-\hat x_i)\cdot x_p}\,\eta_p.
 \label{eq:discrete-K1}
\end{equation}
We assemble the above as a dense matrix whose rows are indexed by the
direction pairs $(\hat x_i,\hat\theta_l)$ and whose columns are
indexed by $\mathcal I_a$, and compute its singular value
decomposition $K_1=\sum_is_iu_iv_i^*$, $s_1\geq s_2\geq\cdots$. We
also construct the Tikhonov inverse
\begin{equation}
 L_1=\sum_i\frac{s_i}{s_i^2+\alpha}\,v_iu_i^*,
 \label{eq:tikhonov}
\end{equation}
where $\alpha$ is the regularization parameter.
{We take $\alpha=(\varepsilon s_1)^2$ with $\varepsilon=0.03$.}
On the grid of
Section~\ref{sec:numerics}, $K_1$ has $4\,096$ rows and $2\,817$
columns. The singular values decay slowly up to an index of a few
hundred and rapidly beyond: $s_{200}=0.28\,s_1$ and
$s_{400}=1.3\times10^{-3}s_1$, and $272$ and $313$ singular values
exceed $0.1\,s_1$ and $0.03\,s_1$, respectively. These numbers are
comparable with $(ka)^2=225$, the approximate number of degrees of
freedom of a function supported in $B_a$ whose Fourier transform is
known in the disk of radius $2k$, which is the set sampled by $K_1$.
The matrix of $L_1$ is computed once for each grid and stored.  The projection
$$L_1K_1=\sum_i s_i^2(s_i^2+\alpha)^{-1}v_iv_i^*$$ is formed from the
same decomposition.
With the Tikhonov inverse, $L_1K_1$ is not a projection in the strict
sense. We nevertheless refer to $L_1K_1\eta$ as the projection of
$\eta$.

An alternative approach to computing $L_1$ is to employ the explicit generalized inverse described in Section \ref{sec:explicit-inverse}. However, for simplicity, we have employed the numerical method described above. We have found that there is little difference in the reconstructions obtained by either method.

\subsubsection{Reconstruction procedure}
\label{sec:comparison-algorithms}
In Section~\ref{sec:numerics}, the data are generated by the
forward solver of Section~\ref{sec:forward-solver} or by the
reference solutions of Appendix~\ref{app:reference}, and the
reconstruction uses only the operators $\mathcal G$, $\mathcal F$
and $L_1$. The asymptotic rate of the IBS is estimated from the
growth of its coefficients as
$(\|\eta^{(2M)}\|_\infty/\|\eta^{(M)}\|_\infty)^{1/M}$ with $M=30$,
which requires $60$ coefficients. The rate estimates
the reciprocal of the radius
of convergence of the series $\eta(t)$ in \eqref{eq:generating}, and
the IBS converges when the rate is less than one. By
\eqref{eq:full-coefficient-bound} and
Proposition~\ref{prop:majorant-trees}, Theorem~\ref{thm:ibs} bounds
it by $\|L_1\phi\|_\infty/t_-$, where $t_-$ is the right-hand side of
\eqref{eq:majorant-radius}. The rate of the forward Born
series is the spectral radius of the operator
\begin{equation}
 (V u)(x)=k^2\int_{B_a}G(x-y)\eta(y)u(y)\,dy,
 \quad x\in B_a{.}
 \label{eq:volume-operator}
\end{equation}
The spectral radius is computed by the implicitly restarted Arnoldi
method with tolerance $10^{-8}$. Convergence thresholds are
obtained by linear interpolation of the rates on a grid of
contrasts. When the rate of the IBS is below one, its limit is
approximated by the partial sum of $60$ terms. The complete
procedure is summarized in Algorithm~\ref{alg:ibs}.

\subsubsection{Comparative costs}
We now compare the cost of the fast IBS with that of other methods.
We consider $n_s$ incident directions and $n_r$ observation
directions, so that the data consist of $m=n_sn_r$ measurements. The
unknown is represented on a grid of $n^d$ points, of which $n_a$ lie
in its support. With an FFT-based solver, one application of the
volume potential of the reference medium to one field costs
$O(n^d\log n)$. A forward solve in the unknown medium requires
$n_{\rm it}$ such applications for each incident direction, where
$n_{\rm it}$ is the number of iterations of the solver. The leading
costs are listed in Table~\ref{tab:intro-cost}.

\begin{table}[htbp]
\centering
\small
\renewcommand{\arraystretch}{1.2}
\begin{tabular}{lll}
\hline
Method & Volume potential & Measurements\\
\hline
IBS, direct evaluation & $N2^{N-1}n_s$ & $Nmn_a$\\
IBS, fast algorithm & $Nn_s$ & $Nmn_a$\\
Gradient methods & $2N_{\rm it}n_{\rm it}n_s$ & $N_{\rm it}mn_a$\\
Newton-type methods & $N_{\rm it}n_{\rm it}(n_s+n_r)$ &
 $N_{\rm it}mn_a\min(m,n_a)$\\
Qualitative methods & $0$ & $m\min(n_s,n_r)+n_zn_r\min(n_s,n_r)$\\
\hline
\end{tabular}
\bigskip
\caption{Leading costs of the reconstruction, up to constant factors,
for $n_s$ incident directions, $n_r$ observation directions and
$m=n_sn_r$ measurements. The second column gives the number of
applications of the volume potential to one field, each of which
costs $O(n^d\log n)$, and the third column gives the remaining cost.
Here $N$ is the number of terms of the IBS, $N_{\rm it}$ the number of
iterations of an iterative method, $n_{\rm it}$ the number of
iterations of the forward solver, $n_a$ the number of grid points in
the support of the unknown and $n_z$ the number of sampling points.
The fast algorithm for the IBS also requires $O(N^2n_sn_a)$ pointwise products. Both forms of the IBS require $L_1$, which is
computed once for all data sets at cost $O(mn_a\min(m,n_a))$.}
\label{tab:intro-cost}
\end{table}

The first $N$ terms of the fast IBS require $N-1$ applications of the
volume potential for each incident direction, together with $N-1$
far-field transforms and $N$ applications of $L_1$
(Proposition~\ref{prop:cost}). The measurements enter only through
the far-field transforms and $L_1$, each of which costs $O(mn_a)$.
The operator $L_1$ is computed once, from the singular value
decomposition of $K_1$, at cost $O(mn_a\min(m,n_a))$. It does not
depend on the data and can be reused for every data set. Thus the
cost of the fast IBS is linear in $N$, in $n_s$ and in $m$. The price
is the storage of $N$ fields, which requires $O(Nn_sn_a)$ memory.

Iterative methods require forward solves in the current medium at
each iteration. Indeed, a gradient method requires a forward and an
adjoint solve for each incident direction, that is, $2n_{\rm it}$
applications of the volume potential per direction. The first $N$
terms of the fast IBS thus cost about as much as $N/(2n_{\rm it})$
gradient iterations. In the examples of Section~\ref{sec:numerics},
$n_{\rm it}$ is between $10$ and $21$
(Appendix~\ref{app:reference}), and sixty terms of the IBS cost about
as much as one to three gradient iterations. A Newton-type method
also requires the Fr\'echet derivative of the forward map. This is an
$m\times n_a$ matrix, which is obtained from $n_s+n_r$ forward solves
and changes at every iteration. If the regularized linear system is
solved by factorization, each iteration costs $O(mn_a\min(m,n_a))$,
which grows quadratically in $m$ when $m\leq n_a$; otherwise each
inner iteration requires further forward and adjoint solves. For the
matrices of Section~\ref{sec:numerics}, the factorization takes about
one minute, while sixty terms of the IBS take five seconds.  For
all iterative methods, the total cost is the cost of one iteration
multiplied by the number of iterations $N_{\rm it}$. Finally,
qualitative methods require only the decomposition of the
$n_r\times n_s$ far-field matrix and the evaluation of an indicator at
$n_z$ sampling points. They are the least expensive, but they do not
recover the values of the scattering coefficient.

\begin{algorithm}[htbp]
\caption{Fast inverse Born series}
\label{alg:ibs}
\begin{algorithmic}[1]
\Require scattering amplitude $\phi(\hat x_i,\hat\theta_l)$, number
of terms $N$
\Ensure partial sum $\eta^{(1)}+\cdots+\eta^{(N)}$
\State Compute $K_1$ by \eqref{eq:discrete-K1}, compute its singular
value decomposition, and form $L_1$ by \eqref{eq:tikhonov}
\State $\eta^{(1)}\gets L_1\phi$
\State $u^{(1)}\gets\mathcal G\bigl(\eta^{(1)}u^{(0)}\bigr)$
\For{$j=2,\ldots,N$}
 \State $s^{(j)}\gets\sum_{\ell=1}^{j-1}\eta^{(\ell)}u^{(j-\ell)}$
 \State $\eta^{(j)}\gets-L_1\mathcal Fs^{(j)}$
 \If{$j<N$}
 \State $u^{(j)}\gets\mathcal G\bigl(s^{(j)}+\eta^{(j)}u^{(0)}\bigr)$
 \EndIf
\EndFor
\State \Return $\eta^{(1)}+\cdots+\eta^{(N)}$
\end{algorithmic}
\end{algorithm}

\section{Numerical results}
\label{sec:numerics}

In this section, we present numerical results obtained with Algorithm~\ref{alg:ibs}. The computational domain
is $\Omega=[-6.4,6.4]^2$, with a $128\times128$ grid and mesh size
$h=0.1$. The coefficient is supported in $B_a$ with $a=3$, which
contains $2\,817$ grid points. The wavenumber is $k=5$, so that
$ka=15$, the wavelength is $1.26$, and there are about $12.6$ grid
points per wavelength. We use $64$ incident directions and $64$
observation directions, equally spaced on the unit circle. The data
therefore consist of $4\,096$ complex amplitudes. In order to avoid
an inverse crime, data that are computed with the forward solver
are generated on a grid of half the spacing ($256\times256$
points).

We put $\eta=Jp$, where the profile $p$ satisfies
$\|p\|_\infty=1$ and $J=\|\eta\|_\infty$ is the contrast. We
consider three profiles. Let
$S(t)=e^{-1/t}/(e^{-1/t}+e^{-1/(1-t)})$ for $0<t<1$, with $S=0$ for
$t\leq0$ and $S=1$ for $t\geq1$, and let
$b(x;c,r)=\exp\bigl(1-r^2/(r^2-|x-c|^2)\bigr)$ for $|x-c|<r$ and
$b(x;c,r)=0$ otherwise.
\begin{enumerate}
\item[(A)] \emph{Smooth disk:} $p(x)=1-S(|x|-1.5)$, so that $p=1$
 for $|x|\leq1.5$ and $p=0$ for $|x|\geq2.5$. The data are computed from the reference solution
 \eqref{eq:partial-wave-amplitude}, \eqref{eq:radial-coefficients}
 with $r_1=1.5$ and $r_2=2.5$ (Appendix~\ref{app:reference}).
\item[(B)] \emph{Two inhomogeneities:}
 $p(x)=b\bigl(x;(-0.8,0.7),1.3\bigr)
 +0.7\,b\bigl(x;(1.0,-0.9),1.0\bigr)$. The data are computed using the
 forward solver on the finer grid.
\item[(C)] \emph{Sharp disk:} the indicator function of the disk of
 radius $1.6$ centered at $c=(0.3,-0.2)$. The value at each grid
 point is the fraction of the surrounding cell covered by the disk.
 The data are computed from
 \eqref{eq:partial-wave-amplitude}, \eqref{eq:disk-coefficients}
 with $R_0=1.6$.
\end{enumerate}

The relative errors reported in the tables are computed as
\begin{equation*}
 \frac{\|\eta_N-\eta\|_2}{\|\eta\|_2},
\end{equation*}
where $\eta_N$ is the sum of the first $N$ terms of the IBS and the
norm is the discrete $L^2$ norm over $B_a$. As a baseline we also
compute the projection $L_1K_1\eta$ and its error. This is the
reconstruction obtained by applying $L_1$ to the linearized data,
and $(I-L_1K_1)\eta$ is the regularization error that appears in
\eqref{eq:ibs-error}. Table~\ref{tab:constants} lists the
constants that enter the estimates.

\begin{table}[t]
\centering
\begin{tabular}{lrlr}
\hline
$\mu$ & $48.37$ & $\nu$ & $63.06$\\
$\|L_1\|$ & $44.1$ & $\nu\|L_1\|$ & $2\,781$\\
Right side of \eqref{eq:majorant-radius} & $1.86\times10^{-6}$ &
$1/\mu$ & $0.0207$\\
Bound on $\|\eta\|_\infty$ in \eqref{eq:ibs-error-condition} &
$3.72\times10^{-6}$ & & \\
\hline
\end{tabular}
\bigskip
\caption{Constants for the estimates with $k=5$, $a=3$ and the
Tikhonov inverse \eqref{eq:tikhonov}. {Here $\|L_1\|$ is the operator
norm between the discrete supremum norms.}}
\label{tab:constants}
\end{table}

None of the data satisfy the sufficient conditions of
Theorems~\ref{thm:ibs} and \ref{thm:ibs-error}. At $J=0.04$, for
example, $\|L_1\phi\|_\infty\approx0.04$ is about $2\times10^4$
times the right side of \eqref{eq:majorant-radius}. Most also
violate $\mu\|\eta\|_\infty<1$. The forward problem, however, is
solved directly, and its Born series converges at every contrast
for which we computed its rate (Section~\ref{sec:numerics-domains}).
The experiments thus demonstrate the \emph{conservative nature of the estimates}.

\subsection{Computational cost}
\label{sec:numerics-cost}

\begin{figure}[htbp]
\centering
\includegraphics[width=0.75\textwidth]{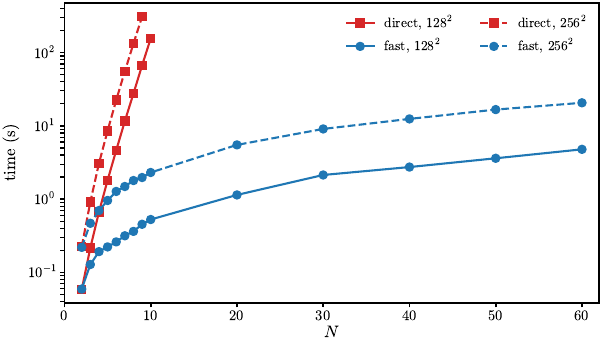}
\caption{Computing time of the first $N$ coefficients against $N$
for the two inhomogeneities at $J=0.02$: direct evaluation of
\eqref{eq:ibs-rec} (squares) and coefficient propagation (circles),
on the $128\times128$ grid (solid) and the $256\times256$ grid
(dashed).}
\label{fig:num-cost}
\end{figure}

All computations were performed on a 2-core 2.3 GHz Intel Xeon virtual machine. An Apple M4 Max processor with 16 cores is {about} 5--10 times faster. Table~\ref{tab:num-cost} and Figure~\ref{fig:num-cost} compare the cost of direct evaluation of \eqref{eq:ibs-rec} and the fast algorithm
 \eqref{eq:discrete-propagation} for the two
inhomogeneities at $J=0.02$, on the grid
described above and on a grid with half the spacing
($256\times256$ points, $11\,285$ pixels in $B_a$).  On the coarser grid,
one convolution takes 35\,ms, one far-field transform
2.4\,ms, one application of $L_1$ 15\,ms and one pointwise
product 0.34\,ms; on the finer grid these are 144, 10.0,
60 and 2.48\,ms. On the finer grid, $L_1$ is a dense matrix
of the same {shape ($11\,285\times4\,096$)} as the Tikhonov inverse, which leaves every
operation count unchanged. The coefficients computed by the two
methods differ by at most $1.3\times10^{-15}$ in relative norm, through
$N=10$ on the coarser grid and $N=9$ on the finer one.

\begin{table}[htbp]
\centering
\small
\setlength{\tabcolsep}{4pt}
\begin{tabular}{rrrrrrr}
\hline
 & & & \multicolumn{4}{c}{Time (s)}\\
 & \multicolumn{2}{c}{Convolutions} & \multicolumn{2}{c}{$128\times128$} &
\multicolumn{2}{c}{$256\times256$}\\
$N$ & Direct & fast & Direct & fast & Direct & fast\\
\hline
$2$ & $1$ & $1$ & 0.06 & 0.06 & 0.22 & 0.22\\
$3$ & $5$ & $2$ & 0.22 & 0.13 & 0.91 & 0.47\\
$4$ & $17$ & $3$ & 0.67 & 0.19 & 3.08 & 0.70\\
$5$ & $49$ & $4$ & 1.81 & 0.22 & 8.55 & 0.96\\
$6$ & $129$ & $5$ & 4.63 & 0.26 & 22.43 & 1.27\\
$7$ & $321$ & $6$ & 11.58 & 0.32 & 55.28 & 1.49\\
$8$ & $769$ & $7$ & 27.61 & 0.36 & 132.29 & 1.79\\
$9$ & $1\,793$ & $8$ & 66.70 & 0.45 & 308.84 & 1.97\\
$10$ & $4\,097$ & $9$ & 155.64 & 0.53 & -- & 2.31\\
$20$ & $9\,437\,185$ & $19$ & -- & 1.14 & -- & 5.50\\
$40$ & $2.1\times10^{13}$ & $39$ & -- & 2.74 & -- & 12.44\\
$60$ & $3.3\times10^{19}$ & $59$ & -- & 4.78 & -- & 20.62\\
\hline
\end{tabular}
\bigskip
\caption{Cost of the first $N$ coefficients for the two inhomogeneities at
$J=0.02$: convolutions per incident direction and computing times
for direct evaluation of \eqref{eq:ibs-rec} and coefficient propagation
\eqref{eq:discrete-propagation}, with all $64$ incident directions. Times are the best of three runs on a two-core
machine, except for direct evaluation (one run); ``--'' denotes runs
not performed.}
\label{tab:num-cost}
\end{table}

The computing times grow {in proportion to the number of
convolutions}, consistent with
\eqref{eq:direct-count}. 
At $N=10$ direct evaluation
takes 156\,s against 0.53\,s for the fast algorithm, a ratio of
{294}. Twenty terms would require $9\,437\,185$ convolutions per
direction, about 4 days at the measured cost, whereas
the fast algorithm computes them in 1.1\,s. The time per term
increases slowly with $N$, because the number of products in
$s^{(j)}$ grows linearly with $j$; sixty terms take 4.8\,s on
the coarser grid and 21\,s on the finer one. Storing
$u^{(0)},\ldots,u^{(59)}$ and the coefficients for
$60$ terms takes 168\,MiB on the coarser grid and
672\,MiB on the finer one.

\subsection{Reconstructions}
\label{sec:numerics-reconstructions}

\begin{figure}[tbp]
\centering
\subfloat[Reconstruction of $\eta$ using the IBS]{\includegraphics[width=0.96\textwidth]{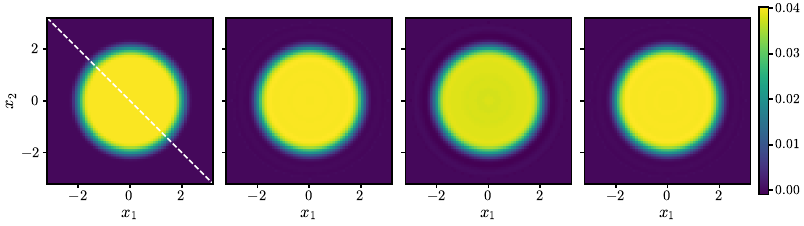}}\\[-3pt]
\subfloat[Anti-diagonal cross section]{\includegraphics[width=0.56\textwidth]{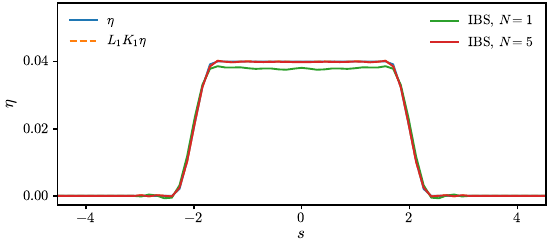}}
\caption{Reconstructions of the low-contrast smooth disk ($J=0.04$).
In (a), from left to right: $\eta$, the projection $L_1K_1\eta$,
the first term $L_1\phi$, and the sum of the first five terms of
the IBS; (b) is the cross section along the dashed line
$x_2=-x_1$, with $s$ the signed distance from the origin.}
\label{fig:recon-A-low}
\par\vspace{6pt}
{\small
\begin{tabular}{ccccccc}
\hline
Projection & $N=1$ & $N=2$ & $N=3$ & $N=4$ & $N=5$ & Limit\\
\hline
0.0084 & 0.1914 & 0.0490 & 0.0161 & 0.0100 & 0.0087 & 0.0083\\
\hline
\end{tabular}}
\captionof{table}{Relative reconstruction errors corresponding to
Figure~\ref{fig:recon-A-low}, after $N$ terms.}
\label{tab:recon-A-low}
\end{figure}

\begin{figure}[tbp]
\centering
\subfloat[Reconstruction of $\eta$ using the IBS]{\includegraphics[width=\textwidth]{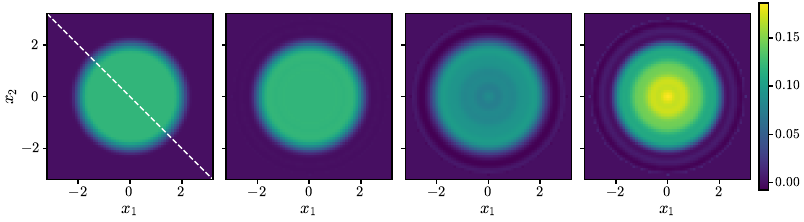}}\\[-1pt]
\subfloat[Anti-diagonal cross section]{\includegraphics[width=0.56\textwidth]{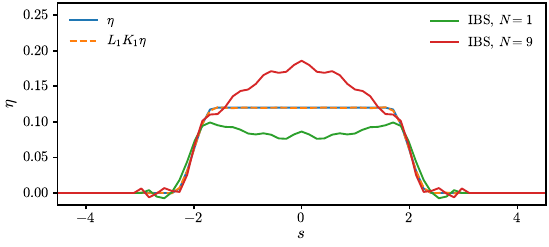}}
\caption{Reconstructions of the high-contrast smooth disk
($J=0.12$). Panels as in Figure~\ref{fig:recon-A-low}, with the sum
of the first nine terms. The series diverges at this contrast.}
\label{fig:recon-A-high}
\par\vspace{6pt}
{\small
\begin{tabular}{ccccccc}
\hline
Projection & $N=1$ & {$N=3$} & {$N=5$} & {$N=7$} & {$N=9$} & Limit\\
\hline
0.0084 & 0.5485 & 0.3488 & 0.2968 & 0.2689 & 0.2521 & --\\
\hline
\end{tabular}}
\captionof{table}{Relative reconstruction errors corresponding to
Figure~\ref{fig:recon-A-high}, after $N$ terms.}
\label{tab:recon-A-high}
\end{figure}

\begin{figure}[tbp]
\centering
\subfloat[Reconstruction of $\eta$ using the IBS]{\includegraphics[width=\textwidth]{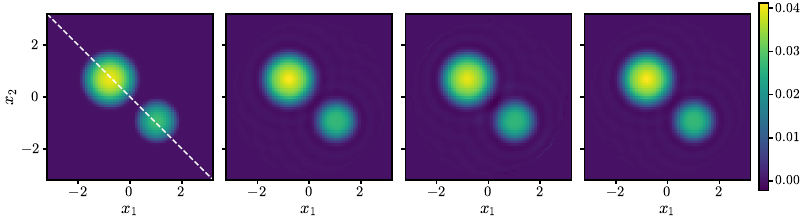}}\\[-1pt]
\subfloat[Anti-diagonal cross section]{\includegraphics[width=0.56\textwidth]{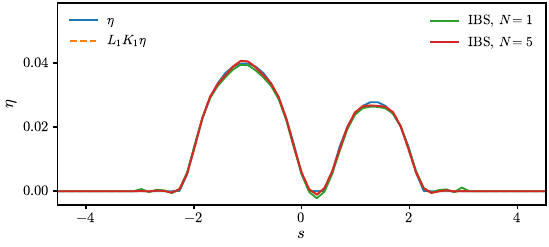}}
\caption{Reconstructions of the low-contrast two inhomogeneities ($J=0.04$).
Panels as in Figure~\ref{fig:recon-A-low}, with the sum of the
first five terms.}
\label{fig:recon-B-low}
\par\vspace{6pt}
{\small
\begin{tabular}{ccccccc}
\hline
Projection & $N=1$ & $N=2$ & $N=3$ & $N=4$ & $N=5$ & Limit\\
\hline
0.0349 & 0.0974 & 0.0355 & 0.0348 & 0.0348 & 0.0348 & 0.0348\\
\hline
\end{tabular}}
\captionof{table}{Relative reconstruction errors corresponding to
Figure~\ref{fig:recon-B-low}, after $N$ terms.}
\label{tab:recon-B-low}
\end{figure}

\begin{figure}[tbp]
\centering
\subfloat[Reconstruction of $\eta$ using the IBS]{\includegraphics[width=\textwidth]{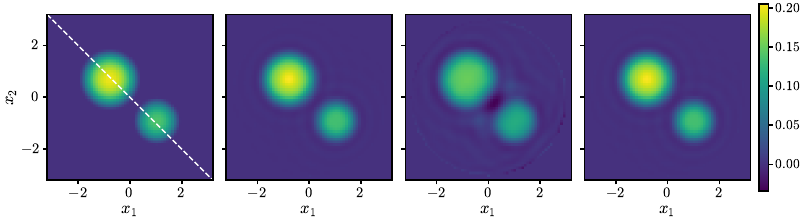}}\\[-1pt]
\subfloat[Anti-diagonal cross section]{\includegraphics[width=0.56\textwidth]{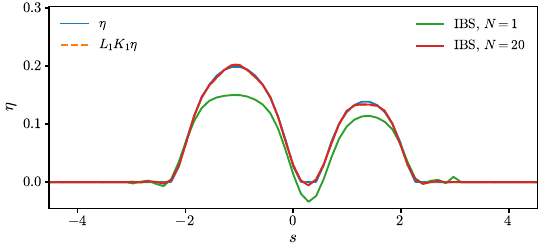}}
\caption{Reconstructions of the high-contrast two inhomogeneities ($J=0.2$).
Panels as in Figure~\ref{fig:recon-A-low}, with the sum of the
first twenty terms, which direct evaluation would compute with
$9\,437\,185$ convolutions per incident direction and coefficient
propagation with $19$.}
\label{fig:recon-B-high}
\par\vspace{6pt}
{\small
\begin{tabular}{ccccccc}
\hline
Projection & $N=1$ & $N=5$ & $N=10$ & $N=15$ & $N=20$ & Limit\\
\hline
0.0349 & 0.4364 & 0.0904 & 0.0386 & 0.0349 & 0.0348 & 0.0348\\
\hline
\end{tabular}}
\captionof{table}{Relative reconstruction errors corresponding to
Figure~\ref{fig:recon-B-high}, after $N$ terms.}
\label{tab:recon-B-high}
\end{figure}

\begin{figure}[tbp]
\centering
\subfloat[Reconstruction of $\eta$ using the IBS]{\includegraphics[width=\textwidth]{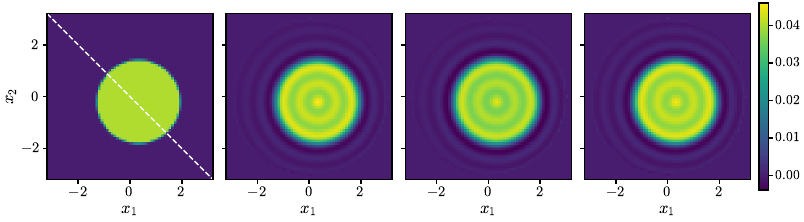}}\\[-1pt]
\subfloat[Anti-diagonal cross section]{\includegraphics[width=0.56\textwidth]{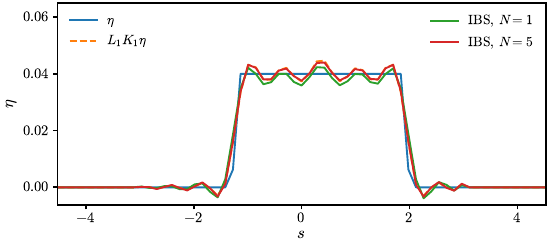}}
\caption{Reconstructions of the sharp disk ($J=0.04$). Panels as in
Figure~\ref{fig:recon-A-low}, with the sum of the first five
terms.}
\label{fig:recon-C}
\par\vspace{6pt}
{\small
\begin{tabular}{ccccccc}
\hline
Projection & $N=1$ & $N=2$ & $N=3$ & $N=4$ & $N=5$ & Limit\\
\hline
0.1419 & 0.2153 & 0.1465 & 0.1413 & 0.1413 & 0.1414 & 0.1413\\
\hline
\end{tabular}}
\captionof{table}{Relative reconstruction errors corresponding to
Figure~\ref{fig:recon-C}, after $N$ terms.}
\label{tab:recon-C}
\end{figure}

In Figures~\ref{fig:recon-A-low} and \ref{fig:recon-A-high}, we
present reconstructions of the low- and high-contrast smooth disk,
with $J=0.04$ and $J=0.12$, respectively. In
Figures~\ref{fig:recon-B-low} and \ref{fig:recon-B-high}, we present
reconstructions of the low- and high-contrast two inhomogeneities, with
$J=0.04$ and $J=0.2$. Figure~\ref{fig:recon-C} shows the sharp disk
with $J=0.04$. Each figure shows the coefficient, the projection,
the first term $L_1\phi$, and the sum of the first five terms (low
contrast), nine terms (the smooth disk at $J=0.12$) or twenty terms
(the two inhomogeneities at $J=0.2$), together with a cross section along the
anti-diagonal. The relative errors are reported in
Tables~\ref{tab:recon-A-low}--\ref{tab:recon-C}. The figures show
real parts of $\eta$. The first term $L_1\phi$ has a sizeable imaginary part
($0.24J$ in the supremum norm for the smooth disk at $J=0.04$),
which the nonlinear terms largely remove: for the sums shown, the
imaginary part is at most 0.004$J$, except for the divergent
series for the smooth disk at $J=0.12$, where it is 0.39$J$.

At low contrast, the series converges rapidly. For the two inhomogeneities
(Figure~\ref{fig:recon-B-low}), the asymptotic rate is 0.16 per
term, and the partial sums reach the error of the projection,
$0.0349$, within three terms. The nonlinear terms thus remove the
linearization error, and what remains is the regularization error.
For the sharp disk (Figure~\ref{fig:recon-C}) this error is large:
the relative error of the sum is $0.141$, and its supremum error is
0.32$J$, close to $\|(I-L_1K_1)\eta\|_\infty=0.33J$. For the
smooth disk (Figure~\ref{fig:recon-A-low}), the limit has error
$0.0083$, against $0.0084$ for the projection. In all three cases
the error of the limit is within $1\%$ of the error of the
projection.

The two inhomogeneities at $J=0.2$ (Figure~\ref{fig:recon-B-high}) show what the fast algorithm makes possible. The series converges at the
rate 0.76 per term. Its error is 0.0904 after five terms,
0.0386 after ten and 0.0349 after fifteen, which is the
error of the projection. Direct evaluation of these twenty terms
would take about 4 days; the fast algorithm takes 1.1\,s. For the
smooth disk at $J=0.12$ (Figure~\ref{fig:recon-A-high}), the
coefficients grow at the rate 1.08 per term and the series
diverges. Its error decreases to 0.2521 after nine terms and to
0.2443 after 12, and then increases
(Section~\ref{sec:numerics-truncation}).

\subsection{Truncation}
\label{sec:numerics-truncation}

\begin{figure}[htbp]
\centering
\includegraphics[width=0.92\textwidth]{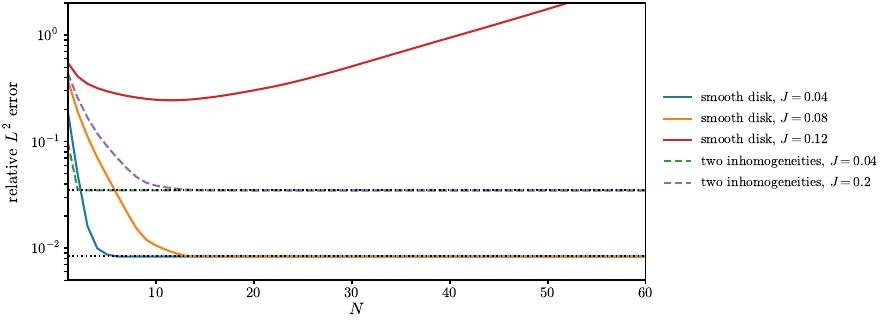}
\caption{Relative $L^2$ error of the sum of the first $N$ terms of
the IBS against $N$. The dotted lines mark the errors of the
projection, $0.0084$ for the smooth disk and $0.0349$ for the two
inhomogeneities.}
\label{fig:num-truncation}
\end{figure}

Figure~\ref{fig:num-truncation} shows the error of the partial sums
versus the number of terms, up to $N=60$, for three contrasts of
the smooth disk and two of the two inhomogeneities. In the convergent cases,
the error decreases geometrically at the asymptotic rate until it
reaches the regularization error, which is the error of the
projection (dotted lines). The number of terms needed to be within $1\%$ of the limit grows
as the rate approaches one: 6 terms for the smooth disk at $J=0.04$ (rate 0.38), 14 terms for the smooth disk at $J=0.08$ (rate 0.75), 3 terms for the two inhomogeneities at $J=0.04$ (rate 0.16) and 14 terms for the two inhomogeneities at $J=0.2$ (rate 0.76). For the smooth disk at $J=0.12$, the
partial sums first approach the coefficient, as the low-order terms
reduce the linearization error, and then diverge; the most accurate
partial sum, with 12 terms, has error 0.2443. Such
counts of terms are far beyond direct evaluation and cost about a
second with coefficient propagation.

\subsection{Domain of convergence}
\label{sec:numerics-domains}

\begin{figure}[h]
\centering
\includegraphics[width=\textwidth]{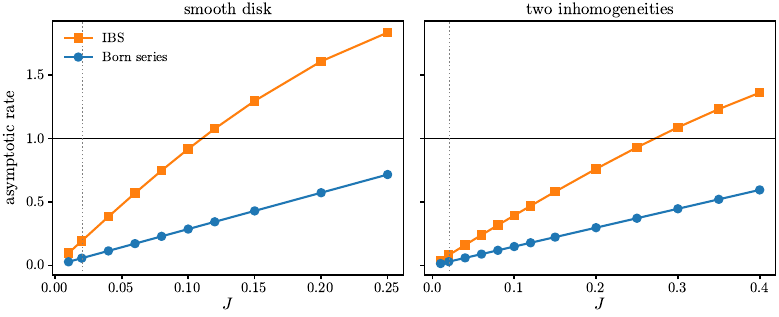}
\caption{Asymptotic rates per term against $J$ for the smooth disk
(left) and the two inhomogeneities (right): the IBS, estimated from its
$30$th and $60$th coefficients, and the forward Born series, given
by $\rho(V)$. A series converges when its rate is less than
one. The dotted vertical line denotes $J=1/\mu$. Condition
\eqref{eq:majorant-radius} holds only for $\|L_1\phi\|_\infty$ below
$1.9\times10^{-6}$, far to the left of every point shown.}
\label{fig:num-rates}
\end{figure}

Figure~\ref{fig:num-rates} shows the asymptotic rate of the IBS,
estimated from its $30$th and $60$th coefficients, and the rate of
the forward Born series, given by $\rho(V)$, as functions of
{the contrast $J$.}

For
the smooth disk, the IBS diverges for $J>0.110$, where
$\|L_1\phi\|_\infty=0.103$, about $5.6\times10^{4}$ times the right side of
\eqref{eq:majorant-radius}; for the two inhomogeneities, the threshold is
$J=0.272$, where the ratio is $1.2\times10^{5}$. The sufficient radius thus
does not determine the actual domain of convergence.
The forward Born series
converges for all the coefficients shown; for the smooth disk at
$J=0.25$ its rate is 0.72, although $\mu\|\eta\|_\infty=12.1$.

\begin{remark}\label{rem:composite-constant}
The proofs of Theorems~\ref{thm:ibs} and \ref{thm:ibs-error} use
the product $\nu\|L_1\|$ only through the bounds
$\|L_1K_m\|\leq\nu\|L_1\|\mu^{m-1}$, ${m\geq2}$. The convergence and
error estimates therefore remain valid with $\nu\|L_1\|$ replaced
throughout by any constant $\widetilde\nu$ such that
\begin{equation}
 \|L_1K_m\|\leq\widetilde\nu\mu^{m-1},\quad {m\geq2},
 \label{eq:composite-constant}
\end{equation}
while \eqref{eq:born-bound} is still used for the forward series.
{In the present example, $\nu\|L_1\|=2\,781$.} Fixing the arguments after the first at
the constant function $1$ gives the lower bounds
$\|L_1K_2\|/\mu\geq1.84$ and $\|L_1K_3\|/\mu^2\geq0.36$. We
have not computed the smallest admissible $\widetilde\nu$, but
these values indicate that \eqref{eq:composite-constant} can
improve the constants substantially.
\end{remark}

\subsection{Noise}
\label{sec:numerics-noise}

To test the sensitivity to noise, we added complex Gaussian noise
to the data for the two inhomogeneities at $J=0.02$, scaled so that its
supremum is $\delta\|\phi\|_\infty$.
Table~\ref{tab:num-noise} lists the results. For $\delta\leq10^{-3}$
the error of the sum remains $0.035$. It increases to $0.038$ for
$\delta=10^{-2}$ and to $0.056$ for $\delta=3\times10^{-2}$, still
below the error $0.072$ of $L_1\phi$.

\begin{table}[htbp]
\centering
\begin{tabular}{ccc}
\hline
Noise level $\delta$ & $L_1\phi$ & IBS\\
\hline
$0$ & $0.0574$ & $0.0348$\\
$10^{-4}$ & $0.0574$ & $0.0348$\\
$10^{-3}$ & $0.0574$ & $0.0349$\\
$10^{-2}$ & $0.0592$ & $0.0379$\\
$3\times10^{-2}$ & $0.0722$ & $0.0563$\\
\hline
\end{tabular}
\bigskip
\caption{Relative $L^2$ errors with noisy data (two inhomogeneities,
$J=0.02$, $\varepsilon=0.03$). The IBS is summed to $20$ terms.}
\label{tab:num-noise}
\end{table}

\section{Discussion}
\label{sec:discussion}

The inverse Born series (IBS) expresses the solution of an inverse scattering problem as a power series in the data. Its
term of order $j$ is a sum over all ways of composing the forward operators of orders $2,\ldots,j$ with the terms
of lower order. The number of summands grows exponentially with $j$. In this paper, we have shown that the cost of computing {the term of order $j$ is reduced from $(j-1)2^{j-2}$ applications of $V$ to one}, provided that the forward operators are obtained from an integral equation of Lippmann--Schwinger type.
We have also {described} the combinatorial and algebraic structures that underlie this exponential speedup. In particular, since the IBS is the inverse of the Born series under composition of power series, its recursion has the form of a Hopf algebra of trees. 

The framework we have introduced is applicable to a broad range of inverse problems for linear and certain nonlinear PDEs, including those of electrical impedance tomography, optical tomography, ultrasound imaging, near-field imaging, and nonlinear optical imaging. We plan to explore these problems in future work.

\section*{Acknowledgements}

Shari Moskow was partially supported by NSF Grant DMS-2308200.
John Schotland was partially supported by the Simons Foundation grant SFI-MPS-TSRG-00023182-04. He is grateful to Academia Sinica for their hospitality and support. He thanks Anna Gilbert for valuable discussions. Jenn-Nan Wang was partially supported by NSTC grant 115-2123-M-002-013.

Generative AI (Claude and ChatGPT) was used to assist with the development and verification of mathematical arguments, drafting and revision of the text, and preparation of the figures. It was also used for code development and numerical computations. The authors take full responsibility for the results of this study and the final form of the manuscript.

\section*{Data availability statement}
The codes used to perform the numerical simulations are available from the authors upon reasonable request.

\appendix

\section{Combinatorial structure}
\label{app:trees}

This appendix proves the statements about tree diagrams made in
{Section}~\ref{sec:combinatorics} and
relates them to the majorant used in the proof of
Theorem~\ref{thm:ibs}.

\subsection{The tree expansion}

A plane tree is a rooted tree in which the children of every vertex
are ordered. Let $\mathcal T_j$ be the set of plane trees with $j$
leaves in which every internal vertex has at least two children;
$\mathcal T_1$ consists of a single vertex. For $T\in\mathcal T_j$ we
write $I(T)$ for the number of internal vertices of $T$ and $n_v$ for
the number of children of an internal vertex $v$. Given $\phi\in Y$,
we define $\eta_T\in X$ recursively: if $T$ is a single leaf, then
$\eta_T=L_1\phi$, and if the subtrees of the root of $T$ are
$T_1,\ldots,T_n$, from left to right, then
\begin{equation}
 \eta_T=-L_1K_n(\eta_{T_1},\ldots,\eta_{T_n}).
 \label{eq:tree-value}
\end{equation}

\begin{lemma}\label{lem:tree-expansion}
For every $j\geq1$,
\begin{equation*}
 L_j(\phi,\ldots,\phi)=\sum_{T\in\mathcal T_j}\eta_T.
\end{equation*}
\end{lemma}

\begin{proof}
For $j=1$ both sides equal $L_1\phi$. Let $j\geq2$ and suppose the
assertion holds for all degrees below $j$. A tree in $\mathcal T_j$
is determined uniquely by the number $n\geq2$ of children of its
root and by the ordered subtrees $T_1,\ldots,T_n$, where
$T_k\in\mathcal T_{i_k}$ and $(i_1,\ldots,i_n)$ is a composition of
$j$. By \eqref{eq:ibs-rec}, the induction hypothesis and the
multilinearity of $K_n$,
\begin{equation*}
 L_j(\phi,\ldots,\phi)
 =-\sum_{n=2}^{j}\sum_{i_1+\cdots+i_n=j}
 \sum_{T_1\in\mathcal T_{i_1}}\cdots\sum_{T_n\in\mathcal T_{i_n}}
 L_1K_n(\eta_{T_1},\ldots,\eta_{T_n})
 =\sum_{T\in\mathcal T_j}\eta_T.
 \qedhere
\end{equation*}
\end{proof}

\begin{lemma}\label{lem:tree-vertices}
Let $T\in\mathcal T_j$. Then
\begin{equation}
 \sum_{v}(n_v-1)=j-1,
 \label{eq:vertex-identity}
\end{equation}
where the sum runs over the internal vertices of $T$. In particular
$I(T)\leq j-1$, with equality if and only if every internal vertex
has two children. Moreover,
\begin{equation}
 \|\eta_T\|_X\leq(\nu\|L_1\|)^{I(T)}\mu^{j-1}\|L_1\phi\|_X^j,
 \label{eq:tree-bound}
\end{equation}
and if the operators $K_n$ are given by \eqref{eq:ls-born}, the
evaluation of $\eta_T$ by \eqref{eq:tree-value} and
\eqref{eq:ls-born}, with $L_1\phi$ computed once, requires $j-1$
applications of $V$ and $I(T)$ applications each of $A$ and $L_1$.
\end{lemma}

\begin{proof}
The tree $T$ has $I(T)+j$ vertices and therefore $I(T)+j-1$ edges.
Each edge joins a vertex to its parent, so $\sum_vn_v=I(T)+j-1$,
which is \eqref{eq:vertex-identity}. Since $n_v-1\geq1$, it follows
that $I(T)\leq j-1$, with equality exactly when $n_v=2$ for every
$v$. By \eqref{eq:born-bound},
$\|L_1K_n(x_1,\ldots,x_n)\|_X\leq\nu\|L_1\|\mu^{n-1}
\prod_k\|x_k\|_X$, and induction over the subtrees gives
$\|\eta_T\|_X\leq\prod_v\bigl(\nu\|L_1\|\mu^{n_v-1}\bigr)
\|L_1\phi\|_X^j$. By \eqref{eq:vertex-identity}, the product equals
$(\nu\|L_1\|)^{I(T)}\mu^{j-1}$. Finally, by \eqref{eq:ls-born}, the
vertex $v$ requires $n_v-1$ applications of $V$ and one application
each of $A$ and $L_1$, and \eqref{eq:vertex-identity} gives the
total.
\end{proof}

It follows that the exponent of $\mu$ in \eqref{eq:tree-bound} is the number of
applications of $V$ needed to evaluate $\eta_T$. By
Lemmas~\ref{lem:tree-expansion} and \ref{lem:tree-vertices},
evaluating $L_j(\phi,\ldots,\phi)$ as a sum over trees requires
$(j-1)r_j$ applications of $V$, where $r_j$ is the number of trees in
$\mathcal T_j$.

\subsection{Counting trees}

Let $N(j,I)$ be the number of trees in $\mathcal T_j$ with $I$
internal vertices, and set
\begin{equation*}
 P_j(y)=\sum_{I}N(j,I)\,y^I,
 \quad
 r_j=P_j(1),
 \quad
 F(x,y)=\sum_{j=1}^{\infty}P_j(y)\,x^j.
\end{equation*}
The variable $y$ denotes the internal vertices, so that $r_j$ is the
number of trees in $\mathcal T_j$.

\begin{proposition}\label{prop:tree-counting}
\begin{enumerate}
\item[(a)] The series $F$ satisfies $F=x+yF^2/(1-F)$, and
\begin{equation}
 F(x,y)=\frac{1+x-\sqrt{(1+x)^2-4(1+y)x}}{2(1+y)}.
 \label{eq:tree-generating}
\end{equation}
\item[(b)] For $j\geq2$ and $1\leq I\leq j-1$,
\begin{equation}
 N(j,I)=\frac1I\binom{j-2}{I-1}\binom{j+I-1}{I-1}.
 \label{eq:tree-count-vertices}
\end{equation}
\item[(c)] $r_1=r_2=1$ and
$jr_j=3(2j-3)r_{j-1}-(j-3)r_{j-2}$ for $j\geq3$. In particular,
$r_1,\ldots,r_{10}=1,1,3,11,45,197,903,4\,279,20\,793,103\,049$.
\item[(d)] For fixed $y>0$, let
$x_\pm(y)=\bigl(\sqrt{1+y}\pm\sqrt y\bigr)^2$. Then, as $j\to\infty$,
\begin{equation}
 P_j(y)=\omega(y)\,j^{-3/2}x_-(y)^{-j}
 \bigl(1+O(j^{-1})\bigr),
 \quad
 \omega(y)=\frac{\bigl(y(1+y)\bigr)^{1/4}
 \bigl(\sqrt{1+y}-\sqrt y\bigr)}{2(1+y)\sqrt\pi}.
 \label{eq:tree-asymptotics}
\end{equation}
In particular, $x_-(1)=3-2\sqrt2$ and
\begin{equation*}
 r_j\sim\frac{2^{1/4}(\sqrt2-1)}{4\sqrt\pi}\,
 j^{-3/2}\bigl(3+2\sqrt2\bigr)^j.
\end{equation*}
\end{enumerate}
\end{proposition}

\begin{proof}
(a) A tree in $\bigcup_j\mathcal T_j$ is either a single leaf or a
root with an ordered sequence of $n\geq2$ subtrees, so
$F=x+y\sum_{n\geq2}F^n=x+yF^2/(1-F)$. Equivalently,
$(1+y)F^2-(1+x)F+x=0$, and \eqref{eq:tree-generating} is the root
that vanishes at $x=0$.

(b) With $H(w)=w^2/(1-w)$, part (a) reads $F=x+yH(F)$. By
Lagrange's inversion formula \cite{FlajoletSedgewick2009}, the
coefficient of $y^I$ in $F$ is
$(I!)^{-1}\partial_x^{I-1}\bigl[H(x)^I\bigr]$ for $I\geq1$. Since
$H(x)^I=\sum_{m\geq0}\binom{I+m-1}{m}x^{2I+m}$ and
\begin{equation*}
 \frac{1}{I!}\,\partial_x^{I-1}x^{2I+m}
 =\frac{(2I+m)!}{I!\,(I+m+1)!}\,x^{I+m+1},
\end{equation*}
the coefficient of $x^jy^I$ comes from $m=j-I-1$ and equals
$\binom{j-2}{I-1}(j+I-1)!/(I!\,j!)$, which is
\eqref{eq:tree-count-vertices}.

(c) At $y=1$, \eqref{eq:tree-generating} gives
$F(x,1)=(1+x-g(x))/4$ with $g(x)=\sqrt{1-6x+x^2}=\sum_ng_nx^n$. The
function $g$ satisfies $(1-6x+x^2)g'=(x-3)g$, and comparing the
coefficients of $x^n$ gives
$(n+1)g_{n+1}=3(2n-1)g_n-(n-2)g_{n-1}$ for $n\geq1$. Since
$r_j=-g_j/4$ for $j\geq2$, and the coefficient of $g_{n-1}$ vanishes
for $n=2$, this is the stated recurrence with $j=n+1$.

(d) The discriminant in \eqref{eq:tree-generating} factors as
$(1+x)^2-4(1+y)x=(1-x/x_-)(1-x/x_+)$, since $x_-x_+=1$ and
$x_-+x_+=2(1+2y)$. Hence, for $j\geq2$,
\begin{equation*}
 P_j(y)=-\frac{1}{2(1+y)}\,[x^j]\Bigl(1-\frac{x}{x_-}\Bigr)^{1/2}h(x),
 \quad h(x)=\Bigl(1-\frac{x}{x_+}\Bigr)^{1/2}.
\end{equation*}
Since $0<x_-<1<x_+$, the function $h$ is analytic in the disk $|x|<x_+$,
and $h(x)=h(x_-)+(1-x/x_-)k(x)$ with $k$ analytic there. Thus
\begin{equation*}
 \Bigl(1-\frac{x}{x_-}\Bigr)^{1/2}h(x)
 =h(x_-)\Bigl(1-\frac{x}{x_-}\Bigr)^{1/2}
 +\Bigl(1-\frac{x}{x_-}\Bigr)^{3/2}k(x).
\end{equation*}
The coefficients of the first term are known exactly, and Stirling's
formula gives their size:
\begin{equation*}
 [x^j]\Bigl(1-\frac{x}{x_-}\Bigr)^{1/2}
 =-\frac{x_-^{-j}}{2j-1}\binom{2j}{j}4^{-j}
 =-\frac{x_-^{-j}j^{-3/2}}{2\sqrt\pi}\bigl(1+O(j^{-1})\bigr).
\end{equation*}
The second term is analytic in the disk $|x|<x_+$ cut along
$[x_-,x_+)$, and it is of order $(1-x/x_-)^{3/2}$ as $x\to x_-$. The
transfer theorem of singularity analysis
\cite[Ch.~VI]{FlajoletSedgewick2009} converts such a bound near the
singularity into a bound on the coefficients: those of the second
term are $O(x_-^{-j}j^{-5/2})$. Hence
\begin{equation*}
 P_j(y)=\frac{h(x_-)}{4(1+y)\sqrt\pi}\,j^{-3/2}x_-^{-j}
 \bigl(1+O(j^{-1})\bigr).
\end{equation*}
Since $h(x_-)^2=(x_+-x_-)x_-$, $x_+-x_-=4\sqrt{y(1+y)}$ and
$\sqrt{x_-}=\sqrt{1+y}-\sqrt y$, we have
$h(x_-)=2\bigl(y(1+y)\bigr)^{1/4}(\sqrt{1+y}-\sqrt y)$, which gives
\eqref{eq:tree-asymptotics}.
\end{proof}

\begin{remark}
The numbers $r_j$ are known as the little Schr\"oder numbers. They count
the ways of bracketing a word of $j$ letters in which every pair of
brackets encloses at least two items, and the
dissections of a convex $(j+1)$-gon by non-crossing diagonals. Using
the second correspondence, $N(j,I)$ counts the dissections with
$I-1$ diagonals. The trees with $I(T)=j-1$ are the binary trees,
whose number is the Catalan number
$N(j,j-1)=\frac1j\binom{2j-2}{j-1}$; they are the only trees that
occur when $K_n=0$ for $n\geq3$. See Figure \ref{fig:trees}.
\begin{figure}
\begin{tikzpicture}
\draw[line width=1.4pt] (0.000,0.420) -- (0.000,0.700);
\draw[line width=0.5pt] (0.000,0.420) -- (-0.510,0.000);
\node[below=2pt,inner sep=0pt] at (-0.510,0.000) {$\scriptstyle a$};
\draw[line width=0.5pt] (0.000,0.420) -- (-0.170,0.000);
\node[below=2pt,inner sep=0pt] at (-0.170,0.000) {$\scriptstyle b$};
\draw[line width=0.5pt] (0.000,0.420) -- (0.170,0.000);
\node[below=2pt,inner sep=0pt] at (0.170,0.000) {$\scriptstyle c$};
\draw[line width=0.5pt] (0.000,0.420) -- (0.510,0.000);
\node[below=2pt,inner sep=0pt] at (0.510,0.000) {$\scriptstyle d$};
\fill[black] (0.000,0.420) circle (1.8pt);
\node[anchor=base] at (0.000,-0.780) {$(abcd)$};
\draw[line width=0.5pt] (-0.329,-1.327) -- (-0.533,-1.953);
\node[inner sep=0pt] at (-0.569,-1.595) {$\scriptstyle a$};
\draw[line width=0.5pt] (-0.533,-1.953) -- (-0.000,-2.340);
\node[inner sep=0pt] at (-0.352,-2.264) {$\scriptstyle b$};
\draw[line width=0.5pt] (-0.000,-2.340) -- (0.533,-1.953);
\node[inner sep=0pt] at (0.352,-2.264) {$\scriptstyle c$};
\draw[line width=0.5pt] (0.533,-1.953) -- (0.329,-1.327);
\node[inner sep=0pt] at (0.569,-1.595) {$\scriptstyle d$};
\draw[line width=1.4pt] (0.329,-1.327) -- (-0.329,-1.327);
\draw[line width=1.4pt] (2.563,0.840) -- (2.563,1.120);
\draw[draw=cA,line width=0.9pt] (2.563,0.840) -- (2.110,0.420);
\draw[line width=0.5pt] (2.110,0.420) -- (1.940,0.000);
\node[below=2pt,inner sep=0pt] at (1.940,0.000) {$\scriptstyle a$};
\draw[line width=0.5pt] (2.110,0.420) -- (2.280,0.000);
\node[below=2pt,inner sep=0pt] at (2.280,0.000) {$\scriptstyle b$};
\fill[cA] (2.110,0.420) circle (1.8pt);
\draw[line width=0.5pt] (2.563,0.840) -- (2.620,0.000);
\node[below=2pt,inner sep=0pt] at (2.620,0.000) {$\scriptstyle c$};
\draw[line width=0.5pt] (2.563,0.840) -- (2.960,0.000);
\node[below=2pt,inner sep=0pt] at (2.960,0.000) {$\scriptstyle d$};
\fill[black] (2.563,0.840) circle (1.8pt);
\node[anchor=base] at (2.450,-0.780) {$(\textcolor{cA}{(}ab\textcolor{cA}{)}cd)$};
\draw[line width=0.5pt] (2.121,-1.327) -- (1.917,-1.953);
\node[inner sep=0pt] at (1.881,-1.595) {$\scriptstyle a$};
\draw[line width=0.5pt] (1.917,-1.953) -- (2.450,-2.340);
\node[inner sep=0pt] at (2.098,-2.264) {$\scriptstyle b$};
\draw[line width=0.5pt] (2.450,-2.340) -- (2.983,-1.953);
\node[inner sep=0pt] at (2.802,-2.264) {$\scriptstyle c$};
\draw[line width=0.5pt] (2.983,-1.953) -- (2.779,-1.327);
\node[inner sep=0pt] at (3.019,-1.595) {$\scriptstyle d$};
\draw[line width=1.4pt] (2.779,-1.327) -- (2.121,-1.327);
\draw[cA,line width=0.9pt] (2.121,-1.327) -- (2.450,-2.340);
\draw[line width=1.4pt] (4.900,0.840) -- (4.900,1.120);
\draw[line width=0.5pt] (4.900,0.840) -- (4.390,0.000);
\node[below=2pt,inner sep=0pt] at (4.390,0.000) {$\scriptstyle a$};
\draw[draw=cA,line width=0.9pt] (4.900,0.840) -- (4.900,0.420);
\draw[line width=0.5pt] (4.900,0.420) -- (4.730,0.000);
\node[below=2pt,inner sep=0pt] at (4.730,0.000) {$\scriptstyle b$};
\draw[line width=0.5pt] (4.900,0.420) -- (5.070,0.000);
\node[below=2pt,inner sep=0pt] at (5.070,0.000) {$\scriptstyle c$};
\fill[cA] (4.900,0.420) circle (1.8pt);
\draw[line width=0.5pt] (4.900,0.840) -- (5.410,0.000);
\node[below=2pt,inner sep=0pt] at (5.410,0.000) {$\scriptstyle d$};
\fill[black] (4.900,0.840) circle (1.8pt);
\node[anchor=base] at (4.900,-0.780) {$(a\textcolor{cA}{(}bc\textcolor{cA}{)}d)$};
\draw[line width=0.5pt] (4.571,-1.327) -- (4.367,-1.953);
\node[inner sep=0pt] at (4.331,-1.595) {$\scriptstyle a$};
\draw[line width=0.5pt] (4.367,-1.953) -- (4.900,-2.340);
\node[inner sep=0pt] at (4.548,-2.264) {$\scriptstyle b$};
\draw[line width=0.5pt] (4.900,-2.340) -- (5.433,-1.953);
\node[inner sep=0pt] at (5.252,-2.264) {$\scriptstyle c$};
\draw[line width=0.5pt] (5.433,-1.953) -- (5.229,-1.327);
\node[inner sep=0pt] at (5.469,-1.595) {$\scriptstyle d$};
\draw[line width=1.4pt] (5.229,-1.327) -- (4.571,-1.327);
\draw[cA,line width=0.9pt] (4.367,-1.953) -- (5.433,-1.953);
\draw[line width=1.4pt] (7.237,0.840) -- (7.237,1.120);
\draw[line width=0.5pt] (7.237,0.840) -- (6.840,0.000);
\node[below=2pt,inner sep=0pt] at (6.840,0.000) {$\scriptstyle a$};
\draw[line width=0.5pt] (7.237,0.840) -- (7.180,0.000);
\node[below=2pt,inner sep=0pt] at (7.180,0.000) {$\scriptstyle b$};
\draw[draw=cA,line width=0.9pt] (7.237,0.840) -- (7.690,0.420);
\draw[line width=0.5pt] (7.690,0.420) -- (7.520,0.000);
\node[below=2pt,inner sep=0pt] at (7.520,0.000) {$\scriptstyle c$};
\draw[line width=0.5pt] (7.690,0.420) -- (7.860,0.000);
\node[below=2pt,inner sep=0pt] at (7.860,0.000) {$\scriptstyle d$};
\fill[cA] (7.690,0.420) circle (1.8pt);
\fill[black] (7.237,0.840) circle (1.8pt);
\node[anchor=base] at (7.350,-0.780) {$(ab\textcolor{cA}{(}cd\textcolor{cA}{)})$};
\draw[line width=0.5pt] (7.021,-1.327) -- (6.817,-1.953);
\node[inner sep=0pt] at (6.781,-1.595) {$\scriptstyle a$};
\draw[line width=0.5pt] (6.817,-1.953) -- (7.350,-2.340);
\node[inner sep=0pt] at (6.998,-2.264) {$\scriptstyle b$};
\draw[line width=0.5pt] (7.350,-2.340) -- (7.883,-1.953);
\node[inner sep=0pt] at (7.702,-2.264) {$\scriptstyle c$};
\draw[line width=0.5pt] (7.883,-1.953) -- (7.679,-1.327);
\node[inner sep=0pt] at (7.919,-1.595) {$\scriptstyle d$};
\draw[line width=1.4pt] (7.679,-1.327) -- (7.021,-1.327);
\draw[cA,line width=0.9pt] (7.350,-2.340) -- (7.679,-1.327);
\draw[line width=1.4pt] (9.970,0.840) -- (9.970,1.120);
\draw[draw=cA,line width=0.9pt] (9.970,0.840) -- (9.630,0.420);
\draw[line width=0.5pt] (9.630,0.420) -- (9.290,0.000);
\node[below=2pt,inner sep=0pt] at (9.290,0.000) {$\scriptstyle a$};
\draw[line width=0.5pt] (9.630,0.420) -- (9.630,0.000);
\node[below=2pt,inner sep=0pt] at (9.630,0.000) {$\scriptstyle b$};
\draw[line width=0.5pt] (9.630,0.420) -- (9.970,0.000);
\node[below=2pt,inner sep=0pt] at (9.970,0.000) {$\scriptstyle c$};
\fill[cA] (9.630,0.420) circle (1.8pt);
\draw[line width=0.5pt] (9.970,0.840) -- (10.310,0.000);
\node[below=2pt,inner sep=0pt] at (10.310,0.000) {$\scriptstyle d$};
\fill[black] (9.970,0.840) circle (1.8pt);
\node[anchor=base] at (9.800,-0.780) {$(\textcolor{cA}{(}abc\textcolor{cA}{)}d)$};
\draw[line width=0.5pt] (9.471,-1.327) -- (9.267,-1.953);
\node[inner sep=0pt] at (9.231,-1.595) {$\scriptstyle a$};
\draw[line width=0.5pt] (9.267,-1.953) -- (9.800,-2.340);
\node[inner sep=0pt] at (9.448,-2.264) {$\scriptstyle b$};
\draw[line width=0.5pt] (9.800,-2.340) -- (10.333,-1.953);
\node[inner sep=0pt] at (10.152,-2.264) {$\scriptstyle c$};
\draw[line width=0.5pt] (10.333,-1.953) -- (10.129,-1.327);
\node[inner sep=0pt] at (10.369,-1.595) {$\scriptstyle d$};
\draw[line width=1.4pt] (10.129,-1.327) -- (9.471,-1.327);
\draw[cA,line width=0.9pt] (9.471,-1.327) -- (10.333,-1.953);
\draw[line width=1.4pt] (12.080,0.840) -- (12.080,1.120);
\draw[line width=0.5pt] (12.080,0.840) -- (11.740,0.000);
\node[below=2pt,inner sep=0pt] at (11.740,0.000) {$\scriptstyle a$};
\draw[draw=cA,line width=0.9pt] (12.080,0.840) -- (12.420,0.420);
\draw[line width=0.5pt] (12.420,0.420) -- (12.080,0.000);
\node[below=2pt,inner sep=0pt] at (12.080,0.000) {$\scriptstyle b$};
\draw[line width=0.5pt] (12.420,0.420) -- (12.420,0.000);
\node[below=2pt,inner sep=0pt] at (12.420,0.000) {$\scriptstyle c$};
\draw[line width=0.5pt] (12.420,0.420) -- (12.760,0.000);
\node[below=2pt,inner sep=0pt] at (12.760,0.000) {$\scriptstyle d$};
\fill[cA] (12.420,0.420) circle (1.8pt);
\fill[black] (12.080,0.840) circle (1.8pt);
\node[anchor=base] at (12.250,-0.780) {$(a\textcolor{cA}{(}bcd\textcolor{cA}{)})$};
\draw[line width=0.5pt] (11.921,-1.327) -- (11.717,-1.953);
\node[inner sep=0pt] at (11.681,-1.595) {$\scriptstyle a$};
\draw[line width=0.5pt] (11.717,-1.953) -- (12.250,-2.340);
\node[inner sep=0pt] at (11.898,-2.264) {$\scriptstyle b$};
\draw[line width=0.5pt] (12.250,-2.340) -- (12.783,-1.953);
\node[inner sep=0pt] at (12.602,-2.264) {$\scriptstyle c$};
\draw[line width=0.5pt] (12.783,-1.953) -- (12.579,-1.327);
\node[inner sep=0pt] at (12.819,-1.595) {$\scriptstyle d$};
\draw[line width=1.4pt] (12.579,-1.327) -- (11.921,-1.327);
\draw[cA,line width=0.9pt] (11.717,-1.953) -- (12.579,-1.327);
\draw[line width=1.4pt] (1.438,-3.590) -- (1.438,-3.310);
\draw[draw=cA,line width=0.9pt] (1.438,-3.590) -- (1.140,-4.010);
\draw[draw=cB,line width=0.9pt] (1.140,-4.010) -- (0.885,-4.430);
\draw[line width=0.5pt] (0.885,-4.430) -- (0.715,-4.850);
\node[below=2pt,inner sep=0pt] at (0.715,-4.850) {$\scriptstyle a$};
\draw[line width=0.5pt] (0.885,-4.430) -- (1.055,-4.850);
\node[below=2pt,inner sep=0pt] at (1.055,-4.850) {$\scriptstyle b$};
\fill[cB] (0.885,-4.430) circle (1.8pt);
\draw[line width=0.5pt] (1.140,-4.010) -- (1.395,-4.850);
\node[below=2pt,inner sep=0pt] at (1.395,-4.850) {$\scriptstyle c$};
\fill[cA] (1.140,-4.010) circle (1.8pt);
\draw[line width=0.5pt] (1.438,-3.590) -- (1.735,-4.850);
\node[below=2pt,inner sep=0pt] at (1.735,-4.850) {$\scriptstyle d$};
\fill[black] (1.438,-3.590) circle (1.8pt);
\node[anchor=base] at (1.225,-5.630) {$(\textcolor{cA}{(}\textcolor{cB}{(}ab\textcolor{cB}{)}c\textcolor{cA}{)}d)$};
\draw[line width=0.5pt] (0.896,-6.177) -- (0.692,-6.803);
\node[inner sep=0pt] at (0.656,-6.445) {$\scriptstyle a$};
\draw[line width=0.5pt] (0.692,-6.803) -- (1.225,-7.190);
\node[inner sep=0pt] at (0.873,-7.114) {$\scriptstyle b$};
\draw[line width=0.5pt] (1.225,-7.190) -- (1.758,-6.803);
\node[inner sep=0pt] at (1.577,-7.114) {$\scriptstyle c$};
\draw[line width=0.5pt] (1.758,-6.803) -- (1.554,-6.177);
\node[inner sep=0pt] at (1.794,-6.445) {$\scriptstyle d$};
\draw[line width=1.4pt] (1.554,-6.177) -- (0.896,-6.177);
\draw[cA,line width=0.9pt] (0.896,-6.177) -- (1.758,-6.803);
\draw[cB,line width=0.9pt] (0.896,-6.177) -- (1.225,-7.190);
\draw[line width=1.4pt] (3.803,-3.590) -- (3.803,-3.310);
\draw[draw=cA,line width=0.9pt] (3.803,-3.590) -- (3.420,-4.010);
\draw[line width=0.5pt] (3.420,-4.010) -- (3.165,-4.850);
\node[below=2pt,inner sep=0pt] at (3.165,-4.850) {$\scriptstyle a$};
\draw[draw=cB,line width=0.9pt] (3.420,-4.010) -- (3.675,-4.430);
\draw[line width=0.5pt] (3.675,-4.430) -- (3.505,-4.850);
\node[below=2pt,inner sep=0pt] at (3.505,-4.850) {$\scriptstyle b$};
\draw[line width=0.5pt] (3.675,-4.430) -- (3.845,-4.850);
\node[below=2pt,inner sep=0pt] at (3.845,-4.850) {$\scriptstyle c$};
\fill[cB] (3.675,-4.430) circle (1.8pt);
\fill[cA] (3.420,-4.010) circle (1.8pt);
\draw[line width=0.5pt] (3.803,-3.590) -- (4.185,-4.850);
\node[below=2pt,inner sep=0pt] at (4.185,-4.850) {$\scriptstyle d$};
\fill[black] (3.803,-3.590) circle (1.8pt);
\node[anchor=base] at (3.675,-5.630) {$(\textcolor{cA}{(}a\textcolor{cB}{(}bc\textcolor{cB}{)}\textcolor{cA}{)}d)$};
\draw[line width=0.5pt] (3.346,-6.177) -- (3.142,-6.803);
\node[inner sep=0pt] at (3.106,-6.445) {$\scriptstyle a$};
\draw[line width=0.5pt] (3.142,-6.803) -- (3.675,-7.190);
\node[inner sep=0pt] at (3.323,-7.114) {$\scriptstyle b$};
\draw[line width=0.5pt] (3.675,-7.190) -- (4.208,-6.803);
\node[inner sep=0pt] at (4.027,-7.114) {$\scriptstyle c$};
\draw[line width=0.5pt] (4.208,-6.803) -- (4.004,-6.177);
\node[inner sep=0pt] at (4.244,-6.445) {$\scriptstyle d$};
\draw[line width=1.4pt] (4.004,-6.177) -- (3.346,-6.177);
\draw[cA,line width=0.9pt] (3.346,-6.177) -- (4.208,-6.803);
\draw[cB,line width=0.9pt] (3.142,-6.803) -- (4.208,-6.803);
\draw[line width=1.4pt] (6.125,-4.010) -- (6.125,-3.730);
\draw[draw=cA,line width=0.9pt] (6.125,-4.010) -- (5.785,-4.430);
\draw[line width=0.5pt] (5.785,-4.430) -- (5.615,-4.850);
\node[below=2pt,inner sep=0pt] at (5.615,-4.850) {$\scriptstyle a$};
\draw[line width=0.5pt] (5.785,-4.430) -- (5.955,-4.850);
\node[below=2pt,inner sep=0pt] at (5.955,-4.850) {$\scriptstyle b$};
\fill[cA] (5.785,-4.430) circle (1.8pt);
\draw[draw=cB,line width=0.9pt] (6.125,-4.010) -- (6.465,-4.430);
\draw[line width=0.5pt] (6.465,-4.430) -- (6.295,-4.850);
\node[below=2pt,inner sep=0pt] at (6.295,-4.850) {$\scriptstyle c$};
\draw[line width=0.5pt] (6.465,-4.430) -- (6.635,-4.850);
\node[below=2pt,inner sep=0pt] at (6.635,-4.850) {$\scriptstyle d$};
\fill[cB] (6.465,-4.430) circle (1.8pt);
\fill[black] (6.125,-4.010) circle (1.8pt);
\node[anchor=base] at (6.125,-5.630) {$(\textcolor{cA}{(}ab\textcolor{cA}{)}\textcolor{cB}{(}cd\textcolor{cB}{)})$};
\draw[line width=0.5pt] (5.796,-6.177) -- (5.592,-6.803);
\node[inner sep=0pt] at (5.556,-6.445) {$\scriptstyle a$};
\draw[line width=0.5pt] (5.592,-6.803) -- (6.125,-7.190);
\node[inner sep=0pt] at (5.773,-7.114) {$\scriptstyle b$};
\draw[line width=0.5pt] (6.125,-7.190) -- (6.658,-6.803);
\node[inner sep=0pt] at (6.477,-7.114) {$\scriptstyle c$};
\draw[line width=0.5pt] (6.658,-6.803) -- (6.454,-6.177);
\node[inner sep=0pt] at (6.694,-6.445) {$\scriptstyle d$};
\draw[line width=1.4pt] (6.454,-6.177) -- (5.796,-6.177);
\draw[cA,line width=0.9pt] (5.796,-6.177) -- (6.125,-7.190);
\draw[cB,line width=0.9pt] (6.125,-7.190) -- (6.454,-6.177);
\draw[line width=1.4pt] (8.448,-3.590) -- (8.448,-3.310);
\draw[line width=0.5pt] (8.448,-3.590) -- (8.065,-4.850);
\node[below=2pt,inner sep=0pt] at (8.065,-4.850) {$\scriptstyle a$};
\draw[draw=cA,line width=0.9pt] (8.448,-3.590) -- (8.830,-4.010);
\draw[draw=cB,line width=0.9pt] (8.830,-4.010) -- (8.575,-4.430);
\draw[line width=0.5pt] (8.575,-4.430) -- (8.405,-4.850);
\node[below=2pt,inner sep=0pt] at (8.405,-4.850) {$\scriptstyle b$};
\draw[line width=0.5pt] (8.575,-4.430) -- (8.745,-4.850);
\node[below=2pt,inner sep=0pt] at (8.745,-4.850) {$\scriptstyle c$};
\fill[cB] (8.575,-4.430) circle (1.8pt);
\draw[line width=0.5pt] (8.830,-4.010) -- (9.085,-4.850);
\node[below=2pt,inner sep=0pt] at (9.085,-4.850) {$\scriptstyle d$};
\fill[cA] (8.830,-4.010) circle (1.8pt);
\fill[black] (8.448,-3.590) circle (1.8pt);
\node[anchor=base] at (8.575,-5.630) {$(a\textcolor{cA}{(}\textcolor{cB}{(}bc\textcolor{cB}{)}d\textcolor{cA}{)})$};
\draw[line width=0.5pt] (8.246,-6.177) -- (8.042,-6.803);
\node[inner sep=0pt] at (8.006,-6.445) {$\scriptstyle a$};
\draw[line width=0.5pt] (8.042,-6.803) -- (8.575,-7.190);
\node[inner sep=0pt] at (8.223,-7.114) {$\scriptstyle b$};
\draw[line width=0.5pt] (8.575,-7.190) -- (9.108,-6.803);
\node[inner sep=0pt] at (8.927,-7.114) {$\scriptstyle c$};
\draw[line width=0.5pt] (9.108,-6.803) -- (8.904,-6.177);
\node[inner sep=0pt] at (9.144,-6.445) {$\scriptstyle d$};
\draw[line width=1.4pt] (8.904,-6.177) -- (8.246,-6.177);
\draw[cA,line width=0.9pt] (8.042,-6.803) -- (8.904,-6.177);
\draw[cB,line width=0.9pt] (8.042,-6.803) -- (9.108,-6.803);
\draw[line width=1.4pt] (10.812,-3.590) -- (10.812,-3.310);
\draw[line width=0.5pt] (10.812,-3.590) -- (10.515,-4.850);
\node[below=2pt,inner sep=0pt] at (10.515,-4.850) {$\scriptstyle a$};
\draw[draw=cA,line width=0.9pt] (10.812,-3.590) -- (11.110,-4.010);
\draw[line width=0.5pt] (11.110,-4.010) -- (10.855,-4.850);
\node[below=2pt,inner sep=0pt] at (10.855,-4.850) {$\scriptstyle b$};
\draw[draw=cB,line width=0.9pt] (11.110,-4.010) -- (11.365,-4.430);
\draw[line width=0.5pt] (11.365,-4.430) -- (11.195,-4.850);
\node[below=2pt,inner sep=0pt] at (11.195,-4.850) {$\scriptstyle c$};
\draw[line width=0.5pt] (11.365,-4.430) -- (11.535,-4.850);
\node[below=2pt,inner sep=0pt] at (11.535,-4.850) {$\scriptstyle d$};
\fill[cB] (11.365,-4.430) circle (1.8pt);
\fill[cA] (11.110,-4.010) circle (1.8pt);
\fill[black] (10.812,-3.590) circle (1.8pt);
\node[anchor=base] at (11.025,-5.630) {$(a\textcolor{cA}{(}b\textcolor{cB}{(}cd\textcolor{cB}{)}\textcolor{cA}{)})$};
\draw[line width=0.5pt] (10.696,-6.177) -- (10.492,-6.803);
\node[inner sep=0pt] at (10.456,-6.445) {$\scriptstyle a$};
\draw[line width=0.5pt] (10.492,-6.803) -- (11.025,-7.190);
\node[inner sep=0pt] at (10.673,-7.114) {$\scriptstyle b$};
\draw[line width=0.5pt] (11.025,-7.190) -- (11.558,-6.803);
\node[inner sep=0pt] at (11.377,-7.114) {$\scriptstyle c$};
\draw[line width=0.5pt] (11.558,-6.803) -- (11.354,-6.177);
\node[inner sep=0pt] at (11.594,-6.445) {$\scriptstyle d$};
\draw[line width=1.4pt] (11.354,-6.177) -- (10.696,-6.177);
\draw[cA,line width=0.9pt] (10.492,-6.803) -- (11.354,-6.177);
\draw[cB,line width=0.9pt] (11.025,-7.190) -- (11.354,-6.177);
\node[anchor=base] at (0.000,1.870) {\small $I=1$};
\draw[line width=0.4pt] (-0.850,1.750) -- (0.850,1.750);
\node[anchor=base] at (7.350,1.870) {\small $I=2$};
\draw[line width=0.4pt] (1.600,1.750) -- (13.100,1.750);
\node[anchor=base] at (6.125,-2.980) {\small $I=3$ (binary trees)};
\draw[line width=0.4pt] (0.375,-3.100) -- (11.875,-3.100);
\end{tikzpicture}
\caption{The $r_4=11$ trees in $\mathcal T_4$, grouped by the number
$I$ of internal vertices, with the corresponding bracketings of the
word $abcd$ and dissections of a pentagon. The leaves correspond to
the letters and to the thin sides of the pentagon. An internal vertex
with $n$ children corresponds to a pair of brackets enclosing $n$
items and to a cell of the dissection with $n+1$ sides. The root
(black) corresponds to the outer pair of brackets and to the cell
bounded by the thick side. Each other internal vertex has its own
color (blue or red), which also marks the edge to its parent, its
pair of brackets and its diagonal; a tree with $I$ internal vertices
therefore gives a dissection with $I-1$ diagonals. By
\eqref{eq:tree-value}, the bracketing $((ab)cd)$, for example, stands
for $\eta_T={-}L_1K_3\bigl({-}L_1K_2(\eta_1,\eta_1),\eta_1,\eta_1\bigr)$
with $\eta_1=L_1\phi$.}
\label{fig:trees}
\end{figure}
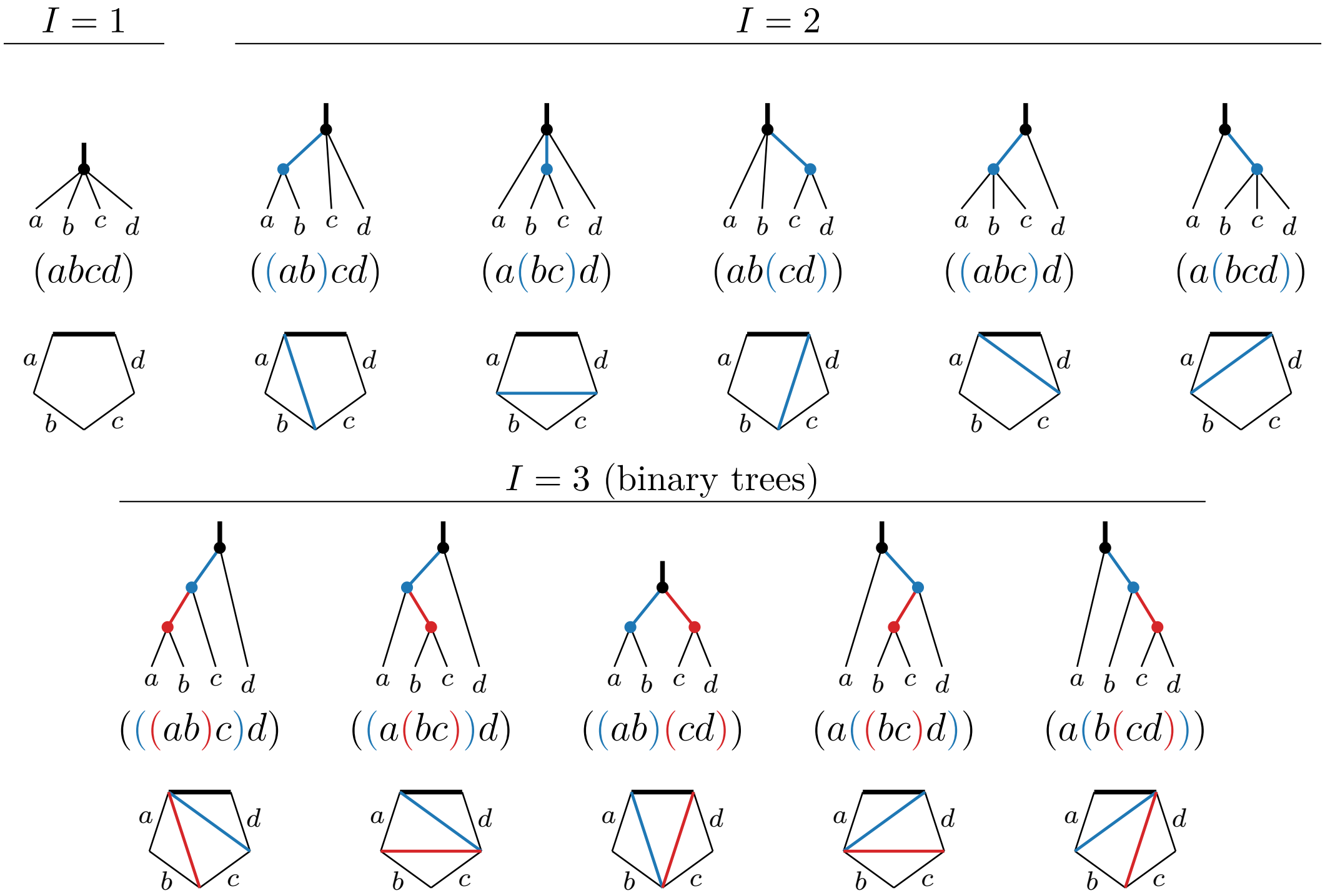
\end{remark}

\subsection{The majorant}
In the proof of Theorem~\ref{thm:ibs}
(Section~\ref{sec:ibs-convergence}), the norms of the terms of the
IBS are bounded by the coefficients $c_j$ of the majorant $\tau$,
defined by the recursion \eqref{eq:majorant-coefficients}. These
coefficients have a simple meaning in terms of trees:
$c_j\|L_1\phi\|_X^j$ is the sum, over all trees in $\mathcal T_j$, of
the bounds \eqref{eq:tree-bound} on the individual terms $\eta_T$.
The bound of Theorem~\ref{thm:ibs} is therefore what one obtains by
bounding each tree separately and adding the results, and the radius
\eqref{eq:majorant-radius} is the largest that such an argument can
give. {The following} result makes this precise by
expressing $\tau$ through the generating function $F$ of the trees.

\begin{proposition}\label{prop:majorant-trees}
Let $y=\nu\|L_1\|>0$. The coefficients \eqref{eq:majorant-coefficients}
are
\begin{equation}
 c_j=\mu^{j-1}P_j(y),
 \label{eq:majorant-trees}
\end{equation}
and the majorant satisfies $\mu\tau(t)=F(\mu t,y)$. Consequently, the
radius of convergence of $\tau$ is $x_-(y)/\mu$, which is the
right-hand side of \eqref{eq:majorant-radius}. {The bound $R$ in}
\eqref{eq:tau-endpoint} is the value $F(x_-,y)=1-\sqrt{y/(1+y)}$ at
the branch point; and
\begin{equation*}
 c_j=\frac{\omega(y)}{\mu}\,j^{-3/2}
 \left(\frac{\mu}{x_-(y)}\right)^{j}\bigl(1+O(j^{-1})\bigr),
 \quad
 \frac{\mu}{x_-(y)}=\mu\bigl(\sqrt{1+y}+\sqrt y\bigr)^2.
\end{equation*}
\end{proposition}

\begin{proof}
Multiplying \eqref{eq:tau-equation} by $\mu$ shows that
$S(t)=\mu\tau(t)$ satisfies $S=\mu t+yS^2/(1-S)$. By
Proposition~\ref{prop:tree-counting}(a), $F(\mu t,y)$ satisfies the
same equation, and both series vanish at $t=0$. The equation
determines the coefficients of such a series recursively, so
$\mu\tau(t)=F(\mu t,y)$, and comparing the coefficients of $t^j$
gives $\mu c_j=\mu^jP_j(y)$. The radius of convergence of $F(\cdot,y)$
is $x_-(y)$, and $x_-(y)/\mu$ is the right-hand side of
\eqref{eq:majorant-radius}. At $x=x_-$ the square root in
\eqref{eq:tree-generating} vanishes, and
$F(x_-,y)=(1+x_-)/(2(1+y))=1-\sqrt{y/(1+y)}$. The asymptotics follow
from \eqref{eq:tree-asymptotics} and $x_-x_+=1$.
\end{proof}

\begin{remark}\label{rem:majorant-trees}
By Lemmas~\ref{lem:tree-expansion} and \ref{lem:tree-vertices} and
Proposition~\ref{prop:majorant-trees},
\begin{equation*}
 \|L_j(\phi,\ldots,\phi)\|_X
 \leq\sum_{T\in\mathcal T_j}\|\eta_T\|_X
 \leq\sum_{T\in\mathcal T_j}(\nu\|L_1\|)^{I(T)}\mu^{j-1}
 \|L_1\phi\|_X^j
 =c_j\|L_1\phi\|_X^j .
\end{equation*}
The coefficient bound \eqref{eq:full-coefficient-bound} is therefore
the triangle inequality applied to the tree expansion, with each
vertex bounded by the norm of $L_1K_n$. The radius in
\eqref{eq:majorant-radius} is the radius of convergence of the sum
of these bounds over all trees, so it is the largest radius that
\eqref{eq:tree-bound} alone can give. A larger radius requires
cancellation between trees or better bounds for individual trees;
the constant $\widetilde\nu$ of Remark~\ref{rem:composite-constant},
for example, replaces the weight $\nu\|L_1\|$ of each vertex. When
$\mu=\nu\|L_1\|=1$, the majorant is the generating function of the
little Schr\"oder numbers, and the growth rate $3+2\sqrt2$ of the
number of trees is the growth rate of the bound. In the examples of
Section~\ref{sec:numerics-domains}, the observed thresholds exceed
the radius by factors of $5.6\times10^4$ and $1.2\times10^5$, which indicates how much is lost by
bounding every tree separately by operator norms.
\end{remark}

\section{Algebraic structure}
\label{app:algebra}

This appendix explains the algebraic structures discussed in
Section~\ref{sec:algebra}. It is written for readers without a
background in algebra. None of these structures is needed for the
algorithm or for the proof of Theorem~\ref{thm:propagation}. They place the construction in a standard framework
and explain, from a different point of view, why the exponential
number of terms in \eqref{eq:ibs-rec} does not lead to an exponential
cost. Throughout, $R$ denotes the algebra of bounded linear operators in which the product is the composition of operators.

\subsection{Triangular matrices and sums over paths}
\label{app:algebra-paths}

We return to the sum over paths introduced in Section \ref{sec:propagation}. Let $\mathbb L_N$ be the set of block lower triangular matrices
$F=(F_{km})_{k,m=0}^{N}$ with blocks $F_{km}\in R$ and $F_{km}=0$ for
$k<m$. Sums and products of such matrices are again block lower
triangular. Thus $\mathbb L_N$ is an algebra. The matrix $W$ of
\eqref{eq:triangular-system} belongs to $\mathbb L_N$ and is strictly
lower triangular: $W_{kk}=0$. Then $W^{N+1}=0$, and
\begin{equation}
 (I-W)^{-1}=I+W+W^2+\cdots+W^N.
 \label{eq:neumann-finite}
\end{equation}
Writing out the products of blocks gives, for $k>m$,
\begin{equation}
 \bigl[(I-W)^{-1}\bigr]_{km}
 =\sum_{r=1}^{k-m}\ \sum_{m=p_0<p_1<\cdots<p_r=k}
 W_{kp_{r-1}}\cdots W_{p_2p_1}W_{p_1p_0}.
 \label{eq:path-sum}
\end{equation}
The inner sum runs over the increasing sequences from $m$ to $k$,
which we call chains; they are the paths from $m$ to $k$ in the graph
of Figure~\ref{fig:algebra}. There are $2^{k-m-1}$ of them, one for
each subset of the intermediate integers $m+1,\ldots,k-1$. For $m=0$
and $W$ given by \eqref{eq:triangular-system}, the chains from $0$ to
$k$ are the compositions of $k$, and \eqref{eq:path-sum} applied to
$u_0$ is the expansion of $u_k$ in Lemma~\ref{lem:field}.

The same inverse can be computed without enumerating the chains. The
matrix $G=(I-W)^{-1}$ satisfies $G=I+WG$, that is,
\begin{equation}
 G_{mm}=I,\quad
 G_{km}=\sum_{p=m}^{k-1}W_{kp}\,G_{pm},\quad k=m+1,\ldots,N,
 \label{eq:forward-substitution}
\end{equation}
and the blocks of each column can be computed in the order
$k=m+1,m+2,\ldots$ (forward substitution). Each block $W_{kp}$ is used
once per column, so the work is proportional to the number of blocks,
about $N^2/2$, and not to the number of chains. For the first column
applied to $u_0$, \eqref{eq:forward-substitution} is
\eqref{eq:field-triangular}. Only the fields $G_{k0}u_0=u_k$ are
computed, never the operators $G_{k0}$ themselves.

\emph{Incidence algebras.} The algebra $\mathbb L_N$ is the simplest
example of an incidence algebra, a notion introduced by Rota in his
theory of M\"obius functions \cite{Rota1964}; see also
\cite[Ch.~3]{StanleyEC1}. For a partially ordered set $P$, the
incidence algebra consists of the functions $f(x,y)$ defined for the
pairs $x\leq y$ in $P$, with the product
\begin{equation*}
 (fg)(x,y)=\sum_{x\leq z\leq y}f(x,z)\,g(z,y).
\end{equation*}
When $P$ is the chain $0<1<\cdots<N$, the functions $f$ are
triangular matrices and this product is matrix multiplication. Up to
reversing the order of the chain, which exchanges upper and lower
triangular matrices, $\mathbb L_N$ is the incidence algebra of the
chain, with values in $R$ instead of numbers.
The function $\zeta(x,y)=1$, $x\leq y$, is called the zeta function of
$P$. It is invertible in the incidence algebra, and its inverse is the
M\"obius function $\mu_P$ of $P$. It
is computed by the recursion
\begin{equation*}
 \mu_P(x,x)=1,\quad
 \mu_P(x,y)=-\sum_{x\leq z<y}\mu_P(x,z),\quad x<y,
\end{equation*}
which is the analog of \eqref{eq:forward-substitution}. Writing
$\zeta=\delta+\kappa$, where $\delta$ is the identity of the algebra
and $\kappa(x,y)=1$ for $x<y$, the analog of
\eqref{eq:neumann-finite} gives the formula
$\mu_P(x,y)=\sum_{r}(-1)^rc_r(x,y)$, where $c_r(x,y)$ is the number of
chains $x=z_0<z_1<\cdots<z_r=y$ \cite{Rota1964,StanleyEC1}. The number of chains
can grow exponentially, while the recursion requires one term for each
pair $x\leq z$. The relation between \eqref{eq:path-sum} and
\eqref{eq:forward-substitution} is the same, with operators in place
of numbers. Three familiar examples are the chain itself, for which
$\mu_P(k,k+1)=-1$ and inverting $\zeta$ amounts to undoing a summation
by taking differences; the subsets of a finite set, ordered by
inclusion, for which M\"obius inversion is the inclusion--exclusion
principle; and the divisors of an integer, ordered by divisibility,
for which $\mu_P$ is the M\"obius function of number theory. 

\subsection{Translation invariance and power series}
\label{app:algebra-series}

A matrix $F\in\mathbb L_N$ is block Toeplitz if $F_{km}=f_{k-m}$
depends only on $k-m$. Let $\mathbb T_N\subset\mathbb L_N$ be the set
of such matrices. For $F,G\in\mathbb T_N$ with blocks $f_\ell$ and
$g_\ell$,
\begin{equation*}
 (FG)_{km}=\sum_{p=m}^{k}f_{k-p}\,g_{p-m}
 =\sum_{a+b=k-m}f_a\,g_b,
\end{equation*}
which again depends only on $k-m$. Hence $\mathbb T_N$ is an algebra,
and the map
\begin{equation}
 \Theta:\mathbb T_N\to R[t]/(t^{N+1}),\quad
 \Theta(F)=\sum_{\ell=0}^{N}t^\ell f_\ell,
 \label{eq:toeplitz-series}
\end{equation}
is an isomorphism of algebras. Here $R[t]/(t^{N+1})$ denotes the
polynomials of degree at most $N$ in a variable $t$ with coefficients
in $R$, multiplied as polynomials with the powers $t^\ell$, $\ell>N$,
discarded. The product of the coefficient sequences is the Cauchy
product. The matrix $W$ belongs to $\mathbb T_N$, with
$\Theta(W)=T(t)$ and $\Theta\bigl((I-W)^{-1}\bigr)=(I-T(t))^{-1}$.
The recursion \eqref{eq:forward-substitution} for the first column computes the coefficients of
$(I-T(t))^{-1}$, here applied to $u_0$.

In the language of incidence algebras, $\mathbb T_N$ is the reduced
incidence algebra of the chain. It consists of the functions that
take the same value on intervals of the same type, and for a chain
the type of the interval $\{m,\ldots,k\}$ is its length $k-m$.
Doubilet, Rota and Stanley \cite{DoubiletRotaStanley1972} showed that
the familiar kinds of generating function all arise in this way:
ordinary power series from chains, as here, exponential generating
functions from the subsets of a set, and Dirichlet series from the
divisors of an integer. From \eqref{eq:toeplitz-series}, the zeta
function of the chain becomes $1/(1-t)$, and its M\"obius function
becomes $1-t$.

The two ways of computing $u_k$, by summing over compositions and by
forward substitution, can be compared as follows. Let
$\mathbb C_N$ be the algebra of polynomials in
$x_1,\ldots,x_N$ that do not commute, in which $x_\ell$ is given the
degree $\ell$ and all products of total degree greater than $N$ are
set to zero. A product $x_{\ell_1}x_{\ell_2}\cdots x_{\ell_m}$, called
a word, has degree $\ell_1+\cdots+\ell_m$. Since the symbols do not
commute, the words of degree $k$ correspond one to one to the
compositions $(\ell_1,\ldots,\ell_m)$ of $k$, and they are linearly
independent: no two of them can be combined. With
$X=x_1+\cdots+x_N$, the element $1-X$ is invertible, and
\begin{equation*}
 (1-X)^{-1}=\sum_{m=0}^{N}X^m
 =1+\sum_{k=1}^{N}\ \sum_{\ell_1+\cdots+\ell_m=k}
 x_{\ell_1}\cdots x_{\ell_m}
\end{equation*}
is the sum of all the words, each of the $2^{k-1}$ words of degree $k$
appearing once.

Define $\Psi:\mathbb C_N\to\mathbb T_N$ by letting $\Psi(x_\ell)$ be
the matrix with the block $T_\ell$ in the positions $(k,k-\ell)$,
$k=\ell,\ldots,N$, and zeros elsewhere, and define
$\Lambda:\mathbb C_N\to R[t]/(t^{N+1})$ by $\Lambda(x_\ell)=t^\ell
T_\ell$. Both are extended to sums and products of the symbols so
that they are homomorphisms. Then $\Theta\circ\Psi=\Lambda$, which means that the diagram
\begin{equation}
 \begin{tikzpicture}[baseline=(c.base),
   every node/.style={inner sep=3pt},
   lab/.style={font=\footnotesize, inner sep=2pt}]
   \node (c) at (0,0) {$\mathbb C_N$};
   \node (t) at (4,0) {$\mathbb T_N$};
   \node (l) at (7,0) {$\mathbb L_N$};
   \node (p) at (4,-2.1) {$R[t]/(t^{N+1})$};
   \draw[-{Stealth[length=4pt]}] (c) -- node[lab, above]
     {$\Psi$} (t);
   \draw[{Hooks[right]}-{Stealth[length=4pt]}] (t) -- node[lab, above]
     {} (l);
   \draw[-{Stealth[length=4pt]}] (t) -- node[lab, right]
     {$\Theta$ } (p);
   \draw[-{Stealth[length=4pt]}] (c) -- node[lab, below left]
     {$\Lambda$} (p);
 \end{tikzpicture}
 \label{eq:commutative-diagram}
\end{equation}
commutes. The
inclusion places the diagram inside the incidence algebra
$\mathbb L_N$ of the chain. Since homomorphisms map inverses to
inverses, $\Psi(X)=W$ and $\Lambda(X)=T(t)$ give
\begin{equation}
 (1-X)^{-1}\ \longmapsto\ (I-W)^{-1}\ \longmapsto\
 \bigl(I-T(t)\bigr)^{-1}.
 \label{eq:element-chase}
\end{equation}
The image of a word $x_{\ell_1}\cdots x_{\ell_m}$ of degree $k$ under
$\Lambda$ is $t^kT_{\ell_1}\cdots T_{\ell_m}$, and
\begin{equation*}
 T_{\ell_1}\cdots T_{\ell_m}u_0
 =V\bigl(\eta_{\ell_1}V\bigl(\eta_{\ell_2}\cdots
 V(\eta_{\ell_m}u_0)\cdots\bigr)\bigr)
\end{equation*}
is the term of \eqref{eq:field-compositions} for the composition
$(\ell_1,\ldots,\ell_m)$.

The diagram illustrates the main idea of this paper, namely direct evaluation of the IBS versus the fast algorithm. Direct evaluation expands
$(1-X)^{-1}$ in $\mathbb C_N$, where the words are independent and
none of them can be combined, and maps each word separately; its cost
is proportional to the number of words. {Here direct evaluation is the method of Proposition~\ref{prop:cost}(b), in which the coefficients are stored and each composition is evaluated separately.} Coefficient propagation maps
first, $X\mapsto W$, and inverts afterwards, by forward substitution
in $\mathbb T_N$. Its cost is proportional to the number of blocks.
Because the diagram commutes, both routes give the same result. The
map $\Psi$ is what makes the second route efficient: it sends all the
words of degree $k$ to the $k$th block subdiagonal, which corresponds
to the coefficient of $t^k$, so that they are added before all else is done. The map $\Psi$ exists because of the factorization
\eqref{eq:ls-born}, which expresses every term through the 
family $T_\ell=VM_{\eta_\ell}$. 

\subsection{The Fa\`a di Bruno Hopf
algebra}
\label{app:algebra-fdb}

Consider scalar power series $f(x)=x+a_1x^2+a_2x^3+\cdots$, that is,
series with $f(0)=0$ and $f'(0)=1$. Under composition they form a
group: composition is associative, the series $x$ is the neutral
element, and every such series $f$ has an inverse $f^{-1}$ with
$f(f^{-1}(x))=x$. The coefficients of a composition $f\circ g$ are
polynomials in the coefficients of $f$ and $g$ and the
coefficients of $f^{-1}$ are polynomials in those of $f$. For example,
\begin{equation*}
 f^{-1}(x)=x-a_1x^2+\bigl(2a_1^2-a_2\bigr)x^3+\cdots.
\end{equation*}

These polynomials are organized by the Fa\`a di Bruno Hopf algebra
\cite{JoniRota1979,FigueroaGraciaBondia2005}. Let $H$ be the algebra
of polynomials in the variables $a_1,a_2,\ldots$. Each $p\in H$ is a
function on the group, whose value $p(f)$ is obtained by substituting
the coefficients of $f$ for the variables; similarly, the elements of
$H\otimes H$ are functions of pairs $(f,g)$, with $p\otimes q$ the
function $(f,g)\mapsto p(f)q(g)$. The group operations are encoded by
two maps. The coproduct $\Delta\colon H\to H\otimes H$ is defined by
$(\Delta p)(f,g)=p(f\circ g)$. Expanding $f\circ g$ to third order
gives, for example,
\begin{equation*}
 \Delta a_1=a_1\otimes1+1\otimes a_1,\quad
 \Delta a_2=a_2\otimes1+2a_1\otimes a_1+1\otimes a_2 .
\end{equation*}
The antipode $S\colon H\to H$ is defined by $(Sp)(f)=p(f^{-1})$, so
that $Sa_1=-a_1$ and $Sa_2=2a_1^2-a_2$ by the expansion of $f^{-1}$
above. Setting $g=f^{-1}$ in $(\Delta a_n)(f,g)=a_n(f\circ g)$ and
using $a_n(\mathrm{id})=0$ expresses $Sa_n$ through
$Sa_1,\ldots,Sa_{n-1}$; for $n=2$ this reads
$a_2+2a_1Sa_1+Sa_2=0$. This recursion computes the coefficients of
$f^{-1}$ one order at a time.

The IBS is the analog of this construction, with
multilinear operators in place of numbers. Let
\begin{equation*}
 \Phi(\eta)=\eta+\sum_{m=2}^\infty L_1K_m(\eta,\ldots,\eta),
\end{equation*}
be a formal power series map on $X$ whose linear part is the identity.
Such maps form a group under composition and
\eqref{eq:ibs-rec} states that $\eta(t)=\Phi^{-1}(tL_1\phi)$, with
$\eta(t)$ the series \eqref{eq:generating}. The
coefficient $\eta_j$ is obtained from $\Phi\circ\Phi^{-1}=\mathrm{id}$
at order $j$, as in the recursion for the antipode. Expanding this
recursion gives the sum over trees of Appendix~\ref{app:trees}. For
scalar series, many of these trees give the same product of
coefficients and can be combined. In the
IBS, the operators $K_n$ act on different arguments and are not
symmetric, so the order of the factors matters and all $r_j$ trees
are distinct. For example, with $B_n=L_1K_n$ and $x=L_1\phi$,
\begin{equation*}
 \eta_3=B_2\bigl(B_2(x,x),x\bigr)+B_2\bigl(x,B_2(x,x)\bigr)-B_3(x,x,x),
\end{equation*}
whereas the corresponding scalar expression is $2a_1^2-a_2$. Thus the
Fa\`a di Bruno Hopf algebra itself does not describe the IBS. The
numbers $a_n$ cannot simply be replaced by the operators $B_{n+1}$.
The correct statement uses a Hopf algebra whose generators are the
trees, which we now construct. We note that a Hopf algebra for
one-variable series with noncommuting coefficients was constructed
in \cite{BrouderFrabettiKrattenthaler2006}. That setting differs from the
present one.

\subsection{A Hopf algebra of trees}

Let $\mathcal T=\bigcup_{j\ge1}\mathcal T_j$ be the plane trees of
Appendix~\ref{app:trees}, with $|$ the tree with one leaf, and let
$|T|$ be the number of leaves of $T$. For $T\in\mathcal T_n$ and
$S_1,\ldots,S_n\in\mathcal T$, let $T\circ(S_1,\ldots,S_n)$ be the tree
obtained by grafting the root of $S_i$ onto the $i$th leaf of $T$.

A \emph{tree series} is a formal sum $p=\sum_{T\in\mathcal T}p_T\,T$
with complex coefficients and $p_|=1$. The composition of two tree
series is
\begin{equation}
 p\circ q=\sum_{T\in\mathcal T}\ \sum_{S_1,\ldots,S_{|T|}\in\mathcal T}
 p_T\,q_{S_1}\cdots q_{S_{|T|}}\ T\circ(S_1,\ldots,S_{|T|}) .
 \label{eq:tree-composition}
\end{equation}
Each tree $U$ arises from finitely many terms, since
$|U|-1=(|T|-1)+\sum_i(|S_i|-1)$. Grafting is associative, so
composition is associative, and $|$ is the identity. The coefficient
of $U$ in $p\circ q$ is $p_U+q_U$ plus terms that involve only trees
with fewer leaves, so every tree series has an inverse, which is
computed one order at a time. The tree series therefore form a group
$G$.

Let $H=\mathbb C[x_T:\,T\in\mathcal T,\ T\ne|\,]$ be the polynomial
algebra on the coordinate functions $x_T(p)=p_T$, with $x_|=1$ and
$\deg x_T=|T|-1$. We define
\begin{equation*}
 (\Delta x_U)(p,q)=x_U(p\circ q),\quad
 \varepsilon(x_U)=x_U(|)=0,\quad
 (Sx_U)(p)=x_U(p^{-1}),\quad U\ne| .
\end{equation*}
By \eqref{eq:tree-composition},
\begin{equation}
 \Delta x_U=\sum_{T\subseteq U}
 x_T\otimes x_{U_1}\cdots \otimes x_{U_{|T|}} ,
 \label{eq:tree-coproduct}
\end{equation}
where the sum is over the subtrees $T$ of $U$ that contain the root
(including $T=|$ and $T=U$), and $U_1,\ldots,U_{|T|}$ are the subtrees
of $U$ attached to the leaves of $T$. Since $G$ is a group, these maps make $H$ a Hopf algebra: $\Delta$,
$\varepsilon$ and $S$ express the composition, the identity and the
inverse of $G$ in terms of the coordinates $x_T$. Since composition
adds the degrees, the antipode can be computed one degree at a time.

\begin{proposition}\label{prop:tree-hopf}
Let $\Phi_\ast=|+\sum_{n\ge2}C_n\in G$, where $C_n$ is the tree with
one internal vertex and $n$ leaves. Then
\begin{equation}
 (Sx_U)(\Phi_\ast)=(-1)^{I(U)},\quad U\in\mathcal T,
 \label{eq:antipode-trees}
\end{equation}
where $I(U)$ is the number of internal vertices of $U$.
\end{proposition}

\begin{proof}
Let $\psi=\Phi_\ast^{-1}$ and $U\ne|$. Applying
\eqref{eq:tree-coproduct} to $\Phi_\ast\circ\psi=|$ gives
$\sum_{T\subseteq U}x_T(\Phi_\ast)\,\psi_{U_1}\cdots\psi_{U_{|T|}}=0$.
The coefficient $x_T(\Phi_\ast)$ vanishes unless $T=|$ or $T$ is the
root of $U$ with its $n$ children. In the first case the term is
$\psi_U$. In the second, $U_1,\ldots,U_n$ are the subtrees of the root.
Hence
\begin{equation}
 \psi_U=-\psi_{U_1}\cdots\psi_{U_n},
 \label{eq:antipode-recursion}
\end{equation}
and \eqref{eq:antipode-trees} follows by induction, since
$I(U)=1+I(U_1)+\cdots+I(U_n)$.
\end{proof}

We now evaluate trees as operators. Let $B_n:X^n\to X$, $n\ge2$, be
$n$-linear. For $T\in\mathcal T_j$ we define the $j$-linear operator
$B_T$ by $B_|=I$ and
$B_T=B_n(B_{T_1},\ldots,B_{T_n})$ when the root of $T$ has the subtrees
$T_1,\ldots,T_n$. To a tree series $p$ we associate the formal map
$p_X(\eta)=\sum_Tp_T\,B_T(\eta,\ldots,\eta)$ on $X$. Then
$(p\circ q)_X=p_X\circ q_X$, since
$B_{T\circ(S_1,\ldots,S_n)}=B_T(B_{S_1},\ldots,B_{S_n})$. Thus
$p\mapsto p_X$ is a homomorphism from $G$ to the group of formal maps
on $X$ whose linear part is the identity.

With $B_n=L_1K_n$, the image of $\Phi_\ast$ is the map
$\Phi(\eta)=\eta+\sum_{m\ge2}L_1K_m(\eta,\ldots,\eta)$. By
Proposition~\ref{prop:tree-hopf},
\begin{equation}
 \Phi^{-1}(x)=\sum_{T\in\mathcal T}(Sx_T)(\Phi_\ast)\,B_T(x,\ldots,x)
 =\sum_{T\in\mathcal T}(-1)^{I(T)}B_T(x,\ldots,x),
\end{equation}
and with $x=L_1\phi$ the terms with $|T|=j$ sum to
$L_j(\phi,\ldots,\phi)$. This is Lemma~\ref{lem:tree-expansion}, with
$\eta_T=(-1)^{I(T)}B_T(L_1\phi,\ldots,L_1\phi)$. Moreover, summing
\eqref{eq:antipode-recursion} over the trees with $j$ leaves, grouped
by the numbers of leaves of the subtrees of the root, gives the
recurrence \eqref{eq:ibs-rec}. In this sense the IBS recurrence is the
antipode recursion of $H$, evaluated at $\Phi_\ast$.

\begin{remark}
Mapping every tree with $j$ leaves to $x^j$ is the case $X=\mathbb C$,
$B_n(x_1,\ldots,x_n)=x_1\cdots x_n$. It maps $G$ onto the group of
scalar series $x+a_1x^2+\cdots$, and it corresponds to the
homomorphism of Hopf algebras from the Fa\`a di Bruno Hopf algebra to
$H$ given by
\begin{equation*}
 a_n\mapsto\sum_{T\in\mathcal T_{n+1}}x_T .
\end{equation*}
For example, $a_1\mapsto x_{C_2}$ and
$a_2\mapsto x_{C_3}+x_{C_2\circ(C_2,|)}+x_{C_2\circ(|,C_2)}$. In $H$,
\begin{equation*}
 Sx_{C_3}=-x_{C_3},\quad
 Sx_{C_2\circ(C_2,|)}=x_{C_2}^2-x_{C_2\circ(C_2,|)},\quad
 Sx_{C_2\circ(|,C_2)}=x_{C_2}^2-x_{C_2\circ(|,C_2)} ,
\end{equation*}
whose sum is the image of $Sa_2=2a_1^2-a_2$. The two terms that are
combined in $2a_1^2$ belong to different trees in $H$. Under this map
$\Phi_\ast$ becomes $x/(1-x)$, with inverse $x/(1+x)$, which is the
identity $\sum_{T\in\mathcal T_j}(-1)^{I(T)}=(-1)^{j-1}$ of
Appendix~\ref{app:cluster}.
\end{remark}

\section{Associahedra and tree diagrams}
\label{app:cluster}

The trees of Appendix~\ref{app:trees} form the faces of a polytope, the
associahedron. The same polytope organizes {the planar tree
diagrams of quantum field theory. This appendix explains this connection.} As
in Appendix~\ref{app:algebra}, none of this is needed for the implementation of the fast algorithm.
We shall see that the connection with tree diagrams
gives a physical interpretation of Theorem~\ref{thm:propagation}.

\newcommand{\ibspent}[2]{%
 \begin{scope}[shift={(#1)}]
  \fill[white] (0,0) circle (0.56);
  \foreach \k/\a in {0/-54,1/18,2/90,3/162,4/234}
   \coordinate (Q\k) at (\a:0.42);
  \draw[thin] (Q0)--(Q1)--(Q2)--(Q3)--(Q4);
  \draw[very thick] (Q4)--(Q0);
  \foreach \u/\v in {#2} \draw[blue!70!black, thick] (Q\u)--(Q\v);
 \end{scope}}

\subsection{Trees, polygons and the associahedron}
\label{app:cluster-associahedron}

A tree in $\mathcal T_j$ can be written as a bracketing of a word of
$j$ letters, in which every pair of brackets encloses at least two
items and, {unlike in Figure~\ref{fig:trees},} the outermost pair is omitted. For $j=4$, the word $abcd$
corresponds to the tree with a single {internal} vertex, the bracketing $(ab)cd$
to the tree whose root has the subtree $(ab)$ and the leaves $c$ and
$d$, and $((ab)c)d$ to a binary tree. Replacing each letter by $\eta_1$
and each pair of brackets around $n$ items by $-L_1K_n$ gives the
corresponding term of $\eta_j$; for example, $(ab)cd$ gives
$-L_1K_3(\eta_2,\eta_1,\eta_1)$ with $\eta_2=-L_1K_2(\eta_1,\eta_1)$.

Bracketings can be drawn as dissections of a polygon. Consider a convex
polygon with $j+1$ sides, mark one side as the root, and label the
other sides by the letters, in order. A pair of brackets around the
letters from $a$ to $b$ corresponds to the diagonal that cuts off the
sides $a,\ldots,b$. Two pairs of brackets are nested or disjoint
when the diagonals do not cross. A tree with $I$ internal
vertices corresponds to a set of $I-1$ non-crossing diagonals. The
binary trees correspond to the triangulations, which have the maximum
number $j-2$ of diagonals.

\begin{figure}[t]
\centering
\begin{tikzpicture}[lab/.style={font=\footnotesize}]
 \def\R{3.3}
 \fill[gray!10] (90:{\R})--(162:{\R})--(234:{\R})--(306:{\R})--(18:{\R})--cycle;
 \draw[gray, thick] (90:{\R})--(162:{\R})--(234:{\R})--(306:{\R})--(18:{\R})--cycle;
 \ibspent{90:\R}{0/2,0/3}
 \ibspent{162:\R}{1/3,0/3}
 \ibspent{234:\R}{1/3,1/4}
 \ibspent{306:\R}{2/4,1/4}
 \ibspent{18:\R}{0/2,2/4}
 \node[lab] at (90:{\R+0.85}) {$((ab)c)d$};
 \node[lab] at (162:{\R+1.05}) {$(a(bc))d$};
 \node[lab] at (234:{\R+0.9}) {$a((bc)d)$};
 \node[lab] at (306:{\R+0.9}) {$a(b(cd))$};
 \node[lab] at (18:{\R+1.05}) {$(ab)(cd)$};
 \ibspent{126:{\R*0.809}}{0/3}
 \ibspent{198:{\R*0.809}}{1/3}
 \ibspent{270:{\R*0.809}}{1/4}
 \ibspent{342:{\R*0.809}}{2/4}
 \ibspent{54:{\R*0.809}}{0/2}
 \node[lab] at (126:{\R*0.809+0.95}) {$(abc)d$};
 \node[lab] at (198:{\R*0.809+0.95}) {$a(bc)d$};
 \node[lab] at (270:{\R*0.809+0.8}) {$a(bcd)$};
 \node[lab] at (342:{\R*0.809+0.95}) {$ab(cd)$};
 \node[lab] at (54:{\R*0.809+0.95}) {$(ab)cd$};
 \ibspent{0,0}{}
 \node[lab] at (0,-0.8) {$abcd$};
 \begin{scope}[shift={(6.6,0.2)}, scale=2.2]
  \foreach \k/\a in {0/-54,1/18,2/90,3/162,4/234}
   \coordinate (S\k) at (\a:0.42);
  \draw (S0)--(S1)--(S2)--(S3)--(S4);
  \draw[very thick] (S4)--(S0);
  \node[lab] at (-18:0.5) {$a$};
  \node[lab] at (54:0.5) {$b$};
  \node[lab] at (126:0.5) {$c$};
  \node[lab] at (198:0.5) {$d$};
  \node[lab] at (270:0.52) {root};
 \end{scope}
\end{tikzpicture}
\caption{The associahedron $\mathbb A_4$, a pentagon, with each face
labelled by its bracketing of $abcd$ and its dissection of a pentagon
whose sides are labelled as in the key on the right. The vertices are
the five triangulations (binary trees), the edges the five dissections
by one diagonal, and the shaded interior the pentagon without
diagonals (the tree with a single {internal} vertex). Along each edge, the two
adjacent triangulations differ by a flip of one diagonal. Each face
gives one of the $r_4=11$ terms of $\eta_4$; for example, the vertex
$((ab)c)d$ gives
$-L_1K_2\bigl(-L_1K_2(\eta_2,\eta_1),\eta_1\bigr)$ and the edge
$(ab)cd$ gives $-L_1K_3(\eta_2,\eta_1,\eta_1)$, with
$\eta_2=-L_1K_2(\eta_1,\eta_1)$.}
\label{fig:associahedron}
\end{figure}
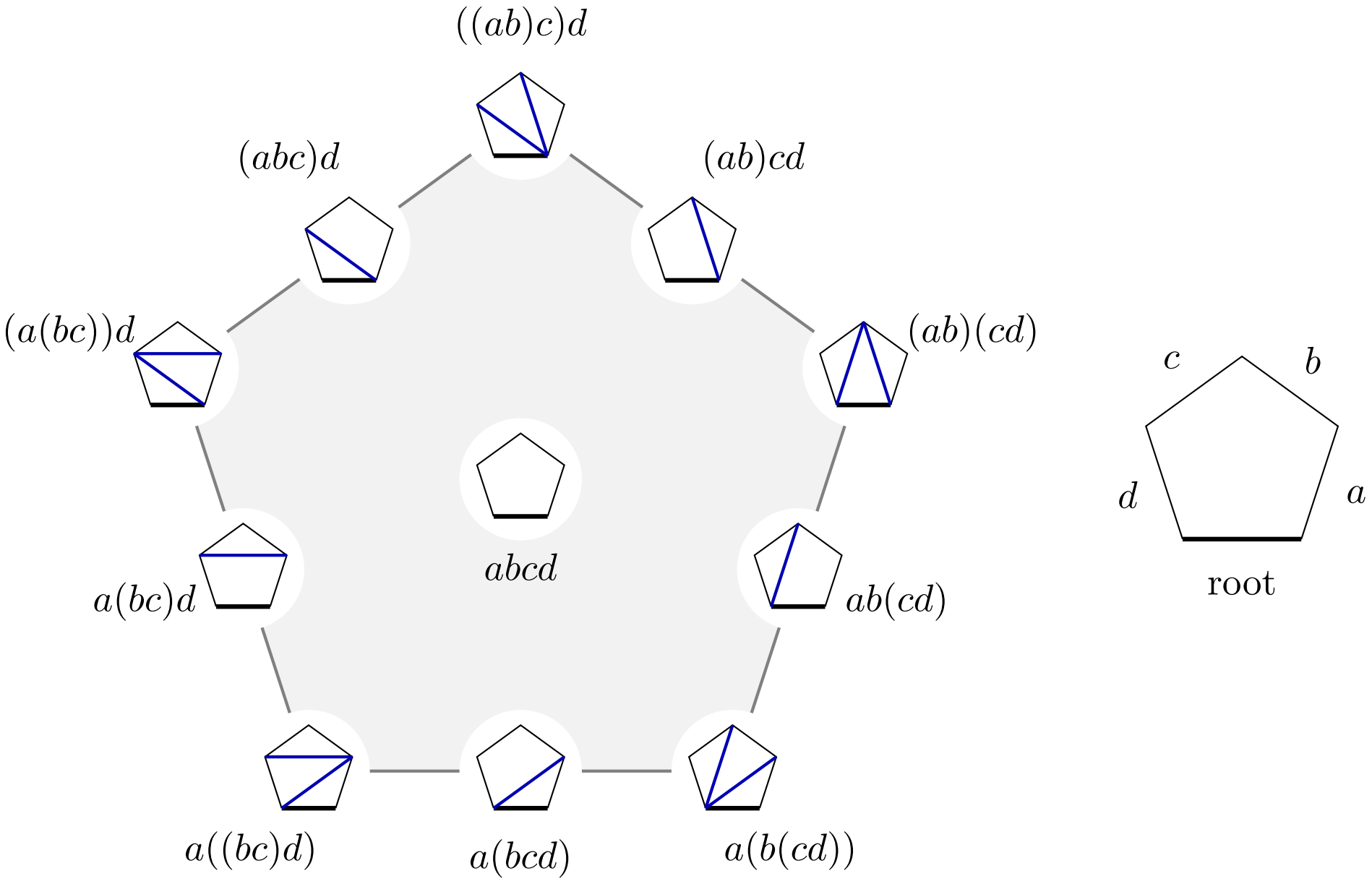

The associahedron $\mathbb A_j$ is a convex polytope of dimension $j-2$
whose faces correspond to the above dissections \cite{Stasheff1963}. The
whole polytope corresponds to the polygon without diagonals, its
vertices to the triangulations, and in general a face of dimension $d$
to a dissection with $j-2-d$ diagonals. One face lies in another if and
only if its dissection is obtained by adding diagonals.
Two vertices are joined by an edge if their triangulations differ by a
flip, which removes one diagonal and inserts the other diagonal of the
quadrilateral that it bisects. For $j=4$, $\mathbb A_4$ is the pentagon
of Figure~\ref{fig:associahedron}. For $j=5$, $\mathbb A_5$ is a
three-dimensional polytope with $14$ vertices, $21$ edges, and six
pentagonal and three square faces; these are the numbers
$N(5,I)=14,21,9,1$ of \eqref{eq:tree-count-vertices} for $I=4,3,2,1$.

By Lemma~\ref{lem:tree-expansion}, $\eta_j$ is therefore a sum over the
faces of $\mathbb A_j$. A face of dimension $d$ derives from a tree with
$I=j-1-d$ internal vertices. Its term carries the sign
$(-1)^I=(-1)^{j-1-d}$, and the polynomial $P_j(y)$ of
Appendix~\ref{app:trees} counts the faces of each dimension. This gives
a simple example of how the sum can cancel. If every vertex has weight
one, so that $\Phi(\eta)=\eta+\sum_{m\geq2}\eta^m=\eta/(1-\eta)$ for a
scalar $\eta$, the term of every tree is $\pm1$ and, {for $j\geq2$,}
\begin{equation*}
 \eta_j=\sum_{\text{faces }F}(-1)^{j-1-\dim F}
 =(-1)^{j-1}\chi(\mathbb A_j)=(-1)^{j-1},
\end{equation*}
since the Euler characteristic $\chi$ of a convex polytope (the
alternating count of its faces) equals one. The $r_j$ terms cancel to
a single $\pm1$, in agreement with the inverse function
$\Phi^{-1}(t)=t/(1+t)$. In the IBS the operators are not scalars and no
such cancellation is forced. The Born series has a description of the
same kind with a simpler polytope: the $2^{k-1}$ compositions of $k$
correspond to the subsets of $\{1,\ldots,k-1\}$, that is, to the faces
of a simplex with $k-1$ vertices, including the empty face.

\subsection{Tree diagrams in quantum field theory}
\label{app:cluster-trees}

\begin{figure}[t]
\centering
\begin{tikzpicture}[line width=1.pt]
\begin{scope}[yshift=0.000cm]
\node at (-0.95,0.55) {(a)};
\draw[fill=black!18] (0.000,0.000) circle (0.2);
\node at (0.000,0.000) {$\scriptstyle\widetilde\eta$};
\draw (0,0.2) -- (0,0.830);
\node at (0.620,0.550) {$=$};
\draw (1.570,0.110) -- (1.570,0.830);
\draw[fill=white] (1.570,0.000) circle (0.11);
\draw (1.492,-0.078) -- (1.648,0.078) (1.492,0.078) -- (1.648,-0.078);
\node[anchor=west] at (1.700,0) {$\scriptstyle\phi$};
\node[anchor=east] at (1.550,0.457) {$\scriptstyle L_1$};
\node at (2.370,0.550) {$+$};
\draw (3.500,0.620) -- (3.500,1.040);
\draw (3.220,0.200) -- (3.500,0.620);
\draw[fill=black!18] (3.220,0.000) circle (0.2);
\node at (3.220,0.000) {$\scriptstyle\widetilde\eta$};
\draw (3.780,0.200) -- (3.500,0.620);
\draw[fill=black!18] (3.780,0.000) circle (0.2);
\node at (3.780,0.000) {$\scriptstyle\widetilde\eta$};
\fill (3.500,0.620) circle (1.9pt);
\node[anchor=west] at (3.550,0.560) {$\scriptstyle K_2$};
\node[anchor=east] at (3.480,0.860) {$\scriptstyle -L_1$};
\node at (4.580,0.550) {$+$};
\draw (5.990,0.620) -- (5.990,1.040);
\draw (5.430,0.200) -- (5.990,0.620);
\draw[fill=black!18] (5.430,0.000) circle (0.2);
\node at (5.430,0.000) {$\scriptstyle\widetilde\eta$};
\draw (5.990,0.200) -- (5.990,0.620);
\draw[fill=black!18] (5.990,0.000) circle (0.2);
\node at (5.990,0.000) {$\scriptstyle\widetilde\eta$};
\draw (6.550,0.200) -- (5.990,0.620);
\draw[fill=black!18] (6.550,0.000) circle (0.2);
\node at (6.550,0.000) {$\scriptstyle\widetilde\eta$};
\fill (5.990,0.620) circle (1.9pt);
\node[anchor=west] at (6.040,0.560) {$\scriptstyle K_3$};
\node[anchor=east] at (5.970,0.860) {$\scriptstyle -L_1$};
\node at (7.350,0.550) {$+$};
\node at (7.800,0.550) {$\cdots$};
\end{scope}
\begin{scope}[yshift=-2.350cm]
\node at (-0.95,0.55) {(b)};
\draw[fill=black!18] (0.000,0.000) circle (0.2);
\node at (0.000,0.000) {$\scriptstyle\widetilde\eta$};
\draw (0,0.2) -- (0,0.830);
\node at (0.620,0.550) {$=$};
\draw (1.170,0.110) -- (1.170,0.830);
\draw[fill=white] (1.170,0.000) circle (0.11);
\draw (1.092,-0.078) -- (1.248,0.078) (1.092,0.078) -- (1.248,-0.078);
\node at (1.620,0.550) {$+$};
\draw (2.300,0.620) -- (2.300,1.040);
\draw (2.070,0.110) -- (2.300,0.620);
\draw[fill=white] (2.070,0.000) circle (0.11);
\draw (1.992,-0.078) -- (2.148,0.078) (1.992,0.078) -- (2.148,-0.078);
\draw (2.530,0.110) -- (2.300,0.620);
\draw[fill=white] (2.530,0.000) circle (0.11);
\draw (2.452,-0.078) -- (2.608,0.078) (2.452,0.078) -- (2.608,-0.078);
\fill (2.300,0.620) circle (1.9pt);
\node at (2.980,0.550) {$+$};
\draw (3.890,0.620) -- (3.890,1.040);
\draw (3.430,0.110) -- (3.890,0.620);
\draw[fill=white] (3.430,0.000) circle (0.11);
\draw (3.352,-0.078) -- (3.508,0.078) (3.352,0.078) -- (3.508,-0.078);
\draw (3.890,0.110) -- (3.890,0.620);
\draw[fill=white] (3.890,0.000) circle (0.11);
\draw (3.812,-0.078) -- (3.968,0.078) (3.812,0.078) -- (3.968,-0.078);
\draw (4.350,0.110) -- (3.890,0.620);
\draw[fill=white] (4.350,0.000) circle (0.11);
\draw (4.272,-0.078) -- (4.428,0.078) (4.272,0.078) -- (4.428,-0.078);
\fill (3.890,0.620) circle (1.9pt);
\node at (4.800,0.550) {$+$};
\draw (5.825,1.240) -- (5.825,1.660);
\draw (5.480,0.620) -- (5.825,1.240);
\draw (5.250,0.110) -- (5.480,0.620);
\draw[fill=white] (5.250,0.000) circle (0.11);
\draw (5.172,-0.078) -- (5.328,0.078) (5.172,0.078) -- (5.328,-0.078);
\draw (5.710,0.110) -- (5.480,0.620);
\draw[fill=white] (5.710,0.000) circle (0.11);
\draw (5.632,-0.078) -- (5.788,0.078) (5.632,0.078) -- (5.788,-0.078);
\fill (5.480,0.620) circle (1.9pt);
\draw (6.170,0.110) -- (5.825,1.240);
\draw[fill=white] (6.170,0.000) circle (0.11);
\draw (6.092,-0.078) -- (6.248,0.078) (6.092,0.078) -- (6.248,-0.078);
\fill (5.825,1.240) circle (1.9pt);
\node at (6.620,0.550) {$+$};
\draw (7.415,1.240) -- (7.415,1.660);
\draw (7.070,0.110) -- (7.415,1.240);
\draw[fill=white] (7.070,0.000) circle (0.11);
\draw (6.992,-0.078) -- (7.148,0.078) (6.992,0.078) -- (7.148,-0.078);
\draw (7.760,0.620) -- (7.415,1.240);
\draw (7.530,0.110) -- (7.760,0.620);
\draw[fill=white] (7.530,0.000) circle (0.11);
\draw (7.452,-0.078) -- (7.608,0.078) (7.452,0.078) -- (7.608,-0.078);
\draw (7.990,0.110) -- (7.760,0.620);
\draw[fill=white] (7.990,0.000) circle (0.11);
\draw (7.912,-0.078) -- (8.068,0.078) (7.912,0.078) -- (8.068,-0.078);
\fill (7.760,0.620) circle (1.9pt);
\fill (7.415,1.240) circle (1.9pt);
\node at (8.440,0.550) {$+$};
\node at (8.890,0.550) {$\cdots$};
\draw[decorate,decoration={brace,mirror,amplitude=4pt}] (0.990,-0.3) -- (1.350,-0.3);
\node at (1.170,-0.72) {$\scriptstyle \eta_1$};
\draw[decorate,decoration={brace,mirror,amplitude=4pt}] (1.890,-0.3) -- (2.710,-0.3);
\node at (2.300,-0.72) {$\scriptstyle \eta_2$};
\draw[decorate,decoration={brace,mirror,amplitude=4pt}] (3.250,-0.3) -- (8.170,-0.3);
\node at (5.710,-0.72) {$\scriptstyle \eta_3$};
\end{scope}
\end{tikzpicture}

\caption{(a) The equation for $\widetilde\eta$ can be viewed as a classical
field equation. The shaded circle is the field $\widetilde\eta$. A
crossed circle is the source $\phi$, and the line above it is $L_1$,
so that together they give $L_1\phi$. A vertex with $m$ incoming
lines is $K_m$, and the line leaving it is the propagator $-L_1$.
(b) The solution by iteration. Replacing each $\widetilde\eta$ in (a)
by the right-hand side, repeatedly, gives a sum of tree diagrams in
which every leaf is $\eta_1=L_1\phi$. The diagrams with $j$ leaves
sum to $\eta_j$; all of them are shown for $j\leq3$.}
\label{fig:field}
\end{figure}
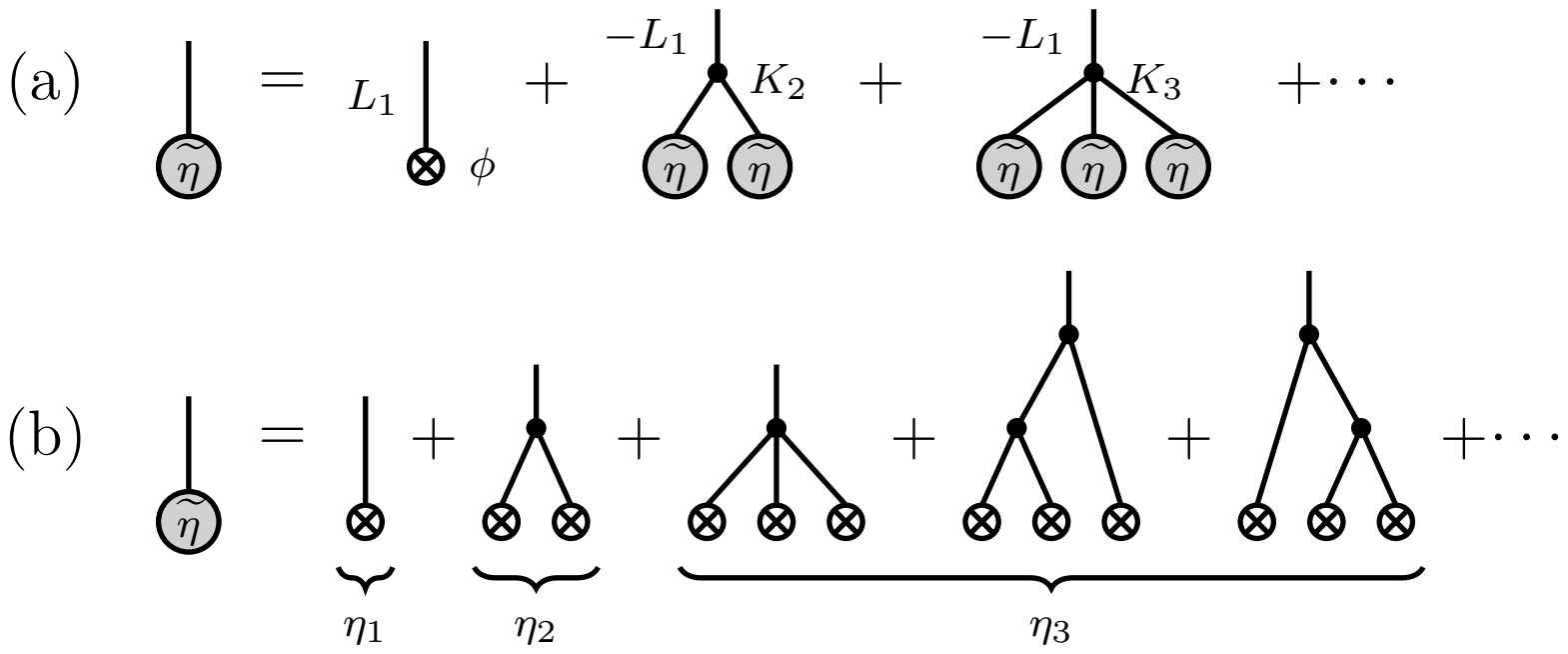

We now point out some connections between the IBS and tree diagrams in quantum field theory as illustrated in Figure \ref{fig:field}. {The sum of the IBS solves a nonlinear equation whose solution by iteration is a sum of tree diagrams.} By
\eqref{eq:full-equation}, its sum $\widetilde\eta$ satisfies
\begin{equation*}
 \widetilde\eta=L_1\phi-\sum_{m\geq2}L_1K_m(\widetilde\eta,\ldots,\widetilde\eta).
\end{equation*}
Read as a classical field equation, $\widetilde\eta$ is the field,
$L_1\phi$ is the field produced by the source $\phi$, the operators
$K_m$ are interaction vertices with $m$ incoming lines and one outgoing
line, and $-L_1$ is the propagator attached to the outgoing line of
each vertex. Solving the equation by iteration
produces the tree diagrams of Appendix~\ref{app:trees}, in which each
leaf is the source term $\eta_1=L_1\phi$. The fact that the perturbative
solution of a classical field equation is a sum over tree diagrams is described in \cite{BoulwareBrown1968}. Because the vertices
$K_m$ are not symmetric in their arguments, the diagrams are planar,
with a fixed order of the incoming lines, like the color-ordered
diagrams of gauge theories. In the $\phi^3$ theory of
\cite{ArkaniHamedEtAl2018}, only cubic vertices occur and the diagrams
correspond to the vertices of the associahedron, as do the binary trees
of the IBS when $K_m=0$ for $m\geq3$. In the IBS, vertices of every
order occur, and all faces of the associahedron contribute.

In this language, the constructions of
Section~\ref{sec:combinatorics} are familiar. The recurrence
\eqref{eq:ibs-rec} is the analog of the {Berends--Giele} recursion
\cite{BerendsGiele1988}, which computes color-ordered tree amplitudes
from off-shell currents. The coefficient $\eta_i$ plays the role of the
current of $i$ consecutive incoming lines, and \eqref{eq:ibs-rec}
obtains the current of $j$ lines by splitting them into consecutive
groups in all possible ways and joining the currents of the groups at
a vertex. This avoids the sum over diagrams. Since all incoming lines
carry the same field $\eta_1$, the current depends only on the number
of lines, which is why there is one coefficient for each degree.

Coefficient propagation corresponds to the  recursion of an
equivalent theory with an additional field. By \eqref{eq:ls-born}, each {$K_m$} is a chain in which the
internal field $u$ propagates with $V$ and interacts with $\eta$
through the product $\eta u$. The operators $K_m$ are what remains when
$u$ is eliminated, just as effective vertices are obtained in field
theory by integrating out an auxiliary field at tree level. If $u$ is
kept, the field equations are the system \eqref{eq:generating-system}
with $t=1$,
\begin{equation*}
 u=u_0+V(\eta u),\quad
 \eta=L_1\phi-L_1A\bigl(\eta\,(u-u_0)\bigr),
\end{equation*}
in which the only interaction is the product of two fields. The
recursion of this theory splits a group of lines into
two consecutive groups only, with currents $\eta_\ell$ and
$u_{j-\ell}$, which gives the products $\eta_\ell u_{j-\ell}$. The
propagators $-L_1A$ and $V$ then give
\begin{equation*}
 \eta_j=-L_1A\Bigl(\sum_{\ell=1}^{j-1}\eta_\ell u_{j-\ell}\Bigr),
 \quad
 u_j=V\Bigl(\sum_{\ell=1}^{j}\eta_\ell u_{j-\ell}\Bigr),
\end{equation*}
which is \eqref{eq:propagation}. With the auxiliary field restored, the
number of splittings at degree $j$ falls from $2^{j-1}-1$ to $j-1$, and
by linearity a single propagation with $V$ serves all of them.

\section{Details and validation of the forward solver}
\label{app:reference}

The weights in \eqref{eq:discrete-ls} are obtained as follows. For
$x,y\in B_a$ we have $|x-y|\leq2a$, and the kernel in
\eqref{eq:ls-ball} may be replaced by its truncation $G\chi_{B_R}$
to the disk of radius $R$, and we take $R=2a+0.2$. Integrating in
polar coordinates with the Lommel integral \cite[\S10.22]{DLMF} gives
\cite{VicoGreengardFerrando2016}
\begin{equation}
 \widehat{G\chi_{B_R}}(\xi)
 =\frac{1+\frac{i\pi R}{2}
 \bigl(|\xi|J_1(|\xi|R)H_0^{(1)}(kR)
 -kJ_0(|\xi|R)H_1^{(1)}(kR)\bigr)}{|\xi|^2-k^2},
 \label{eq:truncated-kernel}
\end{equation}
a smooth function of $\xi$ whose singularity at $|\xi|=k$ is
removable. The weights are
\begin{equation}
 g_p=\frac{1}{n^2}\sum_{m}\widehat{G\chi_{B_R}}(\xi_m)\,
 e^{i\xi_m\cdot hp},\quad \xi_m=\frac{2\pi m}{P},
 \label{eq:discrete-convolution}
\end{equation}
where $m$ and $p$ range over $\{-n/2,\ldots,n/2-1\}^2$ and indices are
taken modulo $n$. The sum in \eqref{eq:discrete-ls} is then the
convolution of the truncated kernel with the trigonometric
interpolant of $\sigma$, evaluated at $x_p$. Because $P>2a+R$, the
periodic images of $B_a$ lie at distance greater than $R$ from $B_a$,
so the periodization introduces no error in $B_a$, and the scheme is
spectrally accurate for smooth coefficients.

For radial coefficients the scattering amplitude can be computed
independently of the grid. We use these reference amplitudes to
generate the data for the smooth and sharp disks of
Section~\ref{sec:numerics} and to validate the solver of
Section~\ref{sec:forward-solver}. Expanding the incident wave as
$$e^{ik\hat\theta\cdot x}=\sum_mi^mJ_m(kr)e^{im(\varphi-\varphi_{\hat\theta})},$$
where $x=r(\cos\varphi,\sin\varphi)$ and
$\hat\theta=(\cos\varphi_{\hat\theta},\sin\varphi_{\hat\theta})$, the scattered field
outside the support is
$$u_s=\sum_mi^m\beta_mH_m^{(1)}(kr)e^{im(\varphi-\varphi_{\hat\theta})}.$$
The
large-argument form of $H_m^{(1)}$ and \eqref{eq:amplitude-definition}
give
\begin{equation}
 \phi(\hat x,\hat\theta)
 =\sqrt{\frac{2}{\pi k}}\,e^{-i\pi/4}
 \sum_{m}\beta_m\,e^{im(\varphi_{\hat x}-\varphi_{\hat\theta})},
 \label{eq:partial-wave-amplitude}
\end{equation}
which we truncate at $|m|\leq45$; the coefficients satisfy
$\beta_{-m}=\beta_m$. Let $k_J=k\sqrt{1+J}$ be the wavenumber in a
medium with $\eta=J$. For a homogeneous disk of radius $R_0$ with
$\eta=J$, continuity of the field and its normal derivative at
$r=R_0$ gives
\begin{equation}
 \beta_m=\frac{kJ_m'(kR_0)J_m(k_JR_0)-k_JJ_m(kR_0)J_m'(k_JR_0)}
 {k_JH_m^{(1)}(kR_0)J_m'(k_JR_0)-kH_m^{(1)\prime}(kR_0)J_m(k_JR_0)}.
 \label{eq:disk-coefficients}
\end{equation}
A disk centered at $c$ is handled by multiplying
\eqref{eq:partial-wave-amplitude} by $e^{ik(\hat\theta-\hat x)\cdot c}$.
For a coefficient that equals $J$ for $r\leq r_1$, varies smoothly
for $r_1<r<r_2$ and vanishes for $r\geq r_2$, the radial function
$f_m$ is equal to $J_m(k_Jr)$ for $r\leq r_1$ and is obtained for
$r_1<r<r_2$ by integrating
\begin{equation*}
 f''+\frac1rf'+\Bigl(k^2\bigl(1+\eta(r)\bigr)-\frac{m^2}{r^2}\Bigr)f=0
\end{equation*}
with an eighth-order Runge--Kutta method (relative tolerance
$10^{-13}$). Matching $f_m$ and $f_m'$ to
$J_m(kr)+\beta_mH_m^{(1)}(kr)$ at $r=r_2$ gives
\begin{equation}
 \beta_m=\frac{J_m(kr_2)f_m'(r_2)-kJ_m'(kr_2)f_m(r_2)}
 {kH_m^{(1)\prime}(kr_2)f_m(r_2)-H_m^{(1)}(kr_2)f_m'(r_2)}.
 \label{eq:radial-coefficients}
\end{equation}

The solver agrees with these reference amplitudes as follows. For
the smooth disk of Section~\ref{sec:numerics}, the maximum
difference, relative to the maximum of the amplitude, is
$2.0\times10^{-4}$, $1.7\times10^{-6}$ and $4.9\times10^{-9}$ for
$h=0.2$, $0.1$ and $0.05$ at $J=0.05$, and $2.1\times10^{-4}$,
$2.0\times10^{-6}$ and $5.0\times10^{-9}$ at $J=0.2$. For the
sharp disk it is $1.4\times10^{-3}$, $3.5\times10^{-4}$ and
$1.1\times10^{-4}$ for $h=0.1$, $0.05$ and $0.025$. The reciprocity
relation $\phi(\hat x,\hat\theta)=\phi(-\hat\theta,-\hat x)$ holds to
$1.4\times10^{-13}$, and the remainder of the Born series after three
terms decreases by a factor of $15.9\approx2^4$ when $J$ is halved. 
For the smooth disk, GMRES requires on average $10$ iterations per
incident direction at $J=0.05$ and $21$ at $J=0.2$, for each of the
three grids. On the grid of Section~\ref{sec:numerics}, the $64$
solves take $0.8$\,s and $1.6$\,s on a two-core machine.

\bibliographystyle{unsrtnat}
\bibliography{ibs_literature}

\end{document}